\documentclass[12pt,a4paper]{amsart}

\title{Weil--Deligne representations of curves via semistable reduction}
\author{Irene I.~Bouw, Giovanni Bruno, Stefan Wewers, Xiaodong Zhang}
\usepackage{def}

\newcommand{\ColourForFirstLevel}{purple}
\newcommand{\ColourForSecondLevel}{orange}
\newcommand{\ColourForThirdLevel}{teal}

\usepackage{graphicx}
\usepackage{tikz}
\usetikzlibrary{intersections}

\newcommand{\Xbar}{\overline{X}}
\newcommand{\Ybar}{\overline{Y}}

\newcommand{\CtenBranchLocusDiskoid}{
  \resizebox{\linewidth}{!}{
    {
      \begin{tikzpicture}[scale=1]
        \newcommand{\singradius}{1.5pt}
        \newcommand{\branchlength}{0.125}
        \draw[rounded corners , \ColourForFirstLevel] 
          (-0.4,2) node [anchor=north west] {\(D_{1}\)} rectangle (7,0);
        \draw[rounded corners , \ColourForSecondLevel]
          (0.6,1.8) node [anchor=north west] {\(D_{2}'\)} rectangle (3.6,0.2)
          (3.8,1.8) node [anchor=north west] {\(D_{2}''\)} rectangle (6.8,0.2);
        \draw[rounded corners , \ColourForThirdLevel] 
          (1.6,1.6) node [anchor=north west] {\(D_{3}'\)} rectangle (3.4,0.4)
          (4.8,1.6) node [anchor=north west] {\(D_{3}''\)} rectangle (6.6,0.4);
        \fill[black] 
          (-1.4,1) node [anchor=north] {\(\infty\)} circle (\singradius)
          (-0.9,1) node [anchor=north] {\(a_{1}\)} circle (\singradius)
          (1,1) node [anchor=north] {\(\beta_{1}\)} circle (\singradius)
          (4.2,1) node [anchor=north] {\(\beta_{2}\)} circle (\singradius)
          (2,1) node [anchor=north] {\(\alpha_{1}\)} circle (\singradius)
          (2.5,1) node [anchor=north] {\(a_{2}\)} circle (\singradius)
          (3,1) node [anchor=north] {\(a_{3}\)} circle (\singradius)
          (5.2,1) node [anchor=north] {\(\alpha_{2}\)} circle (\singradius)
          (5.7,1) node [anchor=north] {\(a_{4}\)} circle (\singradius)
          (6.2,1) node [anchor=north] {\(a_{5}\)} circle (\singradius);
      \end{tikzpicture}
    }
  }
}

\newcommand{\CtenXbar}{
  \resizebox{\linewidth}{!}{
    {
      \begin{tikzpicture}[scale=0.75]
        \newcommand{\singradius}{2.5pt}
        \newcommand{\branchlength}{0.125}
        \draw[\ColourForFirstLevel , name path = line 3] 
          (-1,-1) node [anchor=east] {\(\Xbar_{1}\)} to (6,-1);
        \draw[\ColourForSecondLevel , name path = line 1] 
          (1,-2) node [anchor=north] {\(\Xbar_{2}'\)} to (1,3)
          (4,-2) node [anchor=north] {\(\Xbar_{2}''\)} to (4,3);
        \draw[\ColourForThirdLevel , name path = line 2]
          (-1,4) node [anchor=south] {\(\Xbar_{3}'\)} to (2,1) 
          (6,4) node [anchor=south] {\(\Xbar_{3}''\)} to (3,1);

        \draw 
          (2.5-\branchlength,-1-2*\branchlength) to (2.5+\branchlength,-1+2*\branchlength)
          (2.5-\branchlength,-1+2*\branchlength) to (2.5+\branchlength,-1-2*\branchlength)
          (-2*\branchlength,3-\branchlength) to (2*\branchlength,3+\branchlength)
          (-2*\branchlength,3+\branchlength) to (2*\branchlength,3-\branchlength)
          (5-2*\branchlength,3-\branchlength) to (5+2*\branchlength,3+\branchlength)
          (5-2*\branchlength,3+\branchlength) to (5+2*\branchlength,3-\branchlength);

        \fill[black] 
          (1,0.5) node [anchor=east] {\(\beta_{1}\)} circle (\singradius)
          (4,0.5) node [anchor=west] {\(\beta_{2}\)} circle (\singradius)
          (0,3) circle (\singradius) (0-\branchlength,3) node [anchor=east] {\(\alpha_{1}\)}
          (5,3) circle (\singradius) (5+\branchlength,3) node [anchor=west] {\(\alpha_{2}\)};
      \end{tikzpicture}
    }
  }

}

\newcommand{\CtenYbar}{
  \resizebox{\linewidth}{!}{
    {
      \begin{tikzpicture}[scale=0.75]
        \newcommand{\singradius}{2.5pt}
        \newcommand{\branchlength}{0.125}
        \draw[\ColourForFirstLevel , name path = line 3] 
          (-1,-1) node [anchor=east] {\(\Ybar_{1}\)} to (6,-1);
        \draw[\ColourForSecondLevel , name path = line 1] 
          (1,-2) node [anchor=north] {\(\Ybar_{2}'\)} to (1,1) to[out=90,in=0] (-1,3) to (-2,3) 
          (4,-2) node [anchor=north] {\(\Ybar_{2}''\)} to (4,1) to[out=90,in=180] (6,3) to (7,3);
        \draw[\ColourForThirdLevel , name path = line 2]
          (-1,5) node [anchor=south] {\(\Ybar_{3}'\)} to (-1,3) to[out=-90,in=180] (1,1) to (2,1) 
          (6,5) node [anchor=south] {\(\Ybar_{3}''\)} to (6,3) to[out=-90,in=0] (4,1) to (3,1);

        \draw 
          (2.5-\branchlength,-1-2*\branchlength) to (2.5+\branchlength,-1+2*\branchlength)
          (2.5-\branchlength,-1+2*\branchlength) to (2.5+\branchlength,-1-2*\branchlength)
          (-1-2*\branchlength,4-\branchlength) to (-1+2*\branchlength,4+\branchlength)
          (-1-2*\branchlength,4+\branchlength) to (-1+2*\branchlength,4-\branchlength)
          (6-2*\branchlength,4-\branchlength) to (6+2*\branchlength,4+\branchlength)
          (6-2*\branchlength,4+\branchlength) to (6+2*\branchlength,4-\branchlength);

        \fill[black] 
          (1,0) circle (\singradius) (1,0.6) circle (\singradius)
          (4,0) circle (\singradius) (4,0.6) circle (\singradius)
          (-1,4) circle (\singradius)
          (6,4) circle (\singradius);
      \end{tikzpicture}
    }
  }
}

\newcommand{\GAeLPostYbar}{
  \resizebox{\linewidth}{!}{
    {
      \begin{tikzpicture}[scale=1]
        \draw[name path = line 1]
          (-1,-2) to (-1,2) node [anchor = south] {\(\Yb_2'\)}
          (1,-2) to (1,2) node [anchor = south] {\(\Yb_2''\)};
        \draw[name path = line 2] 
          (-2,1) to (2,1) node [anchor = west] {\(\Yb_1''\)}
          (-2,0) to (2,0) node [anchor = west] {\(\Yb_1'''\)}
          (-2,-1) to (2,-1) node [anchor = west] {\(\Yb_1'\)};
        \fill[black,name intersections={of=line 1 and line 2,total=\t}]
          \foreach \s in {1,...,\t}{(intersection-\s) circle (1.5pt) node [anchor=north east] {\(e_{\s}\)}};
        \draw[to-to] 
          (-2.25,0.875) to[out=-150,in=90] (-2.5,0.5) node [anchor=east] {\(\tau\)} to[out=-90,in=150] (-2.25,0.125);
        \draw[to-to]
          (-0.75,-2.25) to[out=-30,in=180] (0,-2.5) node [anchor=north] {\(\sigma\)} to[out=0,in=-150] (0.75,-2.25); 
      \end{tikzpicture}
    }
  }
}

\begin{document}

\raggedbottom

\begin{abstract}
We give a method for computing the Weil--Deligne representation of a smooth, projective, absolutely irreducible curve over a non-archimedean local field. The input for the general algorithm is a potentially semistable model and a resolving Galois extension. We explain how covers of the projective line can provide the required input.
We have implemented the method in SageMath and illustrate its use with examples.
\end{abstract}

\maketitle

\section*{Introduction}

Let $K$ be a non-archimedean local field, complete with respect to a
discrete valuation and with a finite residue field of characteristic $p>0$,
and let $Y/K$ be a smooth, projective, absolutely irreducible curve.
We give an explicit procedure for computing its full Weil--Deligne
representation using semistable reduction. Combined with known methods
for computing this reduction, the procedure gives, for instance, an algorithm for
superelliptic curves
\[
   Y:\quad y^n=f(x),\qquad f\in K[x],
\]
in either of the following cases:
\begin{enumerate}[(i)]
\item $n$ is prime to $p$;
\item $n=p$ and $\Char(K)=0$.
\end{enumerate}

\medskip
Fix an algebraic closure $\overline K$.
For each prime $\ell\neq p$, the first \'etale cohomology of $Y$ carries a
representation of $\Gamma_K:=\Gal(\overline K/K)$,
\[
  \rho_\ell:\Gamma_K\longrightarrow\GL(V_\ell),
  \qquad V_\ell:=H^1_\et(Y_{\overline K},\QQ_\ell).
\]
The Galois action on $V_\ell$ encodes arithmetic information, such as
the local Euler polynomial and conductor exponent. The associated
complex Weil--Deligne representation $\WD(V_\ell)$ admits a finite
description from which this information can be extracted effectively.
It determines the corresponding $\ell$-adic Galois representation for
every $\ell\neq p$, up to isomorphism. See \S\ref{sec:WDdef} and
Corollary~\ref{cor:ell-independence} for details.

In \cite{superell}, we showed how to compute the semistable reduction of
superelliptic curves of degree prime to the residue characteristic and to
extract their local Euler polynomials and conductor exponents. The
subsequent article \cite{WeilRep} computes the associated Weil
representation for these curves when their Jacobians have potentially good reduction.
In that case the dual graph of the special fiber of a semistable model
is a tree, and hence the Weil--Deligne representation is simply a Weil representation. These computations
use an explicit description of the semistable reduction and of the
induced Galois action on its special fiber, which we call the residual
action (see \S\ref{subsec:residual_action}).

\medskip
The present article extends the approach of \cite{WeilRep} in two directions.
First, we pass to general semistable reduction.
Corollary~\ref{cor:weight-monodromy} expresses the full
Weil--Deligne representation, including its monodromy operator,
in terms of two Weil representations: one represents the cohomology of the dual graph and the other the \'etale cohomology of the normalization of the special fiber. This extends the description in \cite[Proposition~1.5]{WeilRep} by including the contribution of the dual graph.
The analogous decomposition of the $\ell$-adic \'etale cohomology was
already established by Dokchitser--Dokchitser--Morgan
\cite[Corollary~1.6]{DokchitserDokchitserMorgan21}.

Second, we reconstruct these two Weil representations from reduction
data over a finite list of auxiliary extensions $M/K$, without
describing the residual action explicitly
(Proposition~\ref{prop:compute_Weil_representations}).
The input is a suitable \emph{potentially semistable model} $\Y$
of $Y$ and a finite Galois extension $L/K$ such that the normalized
base change $\Y_L$ is semistable; the auxiliary models are the
normalized base changes $\Y_M$.
We use the reconstruction result of Tim and Vladimir
Dokchitser~\cite{DokchitserDokchitser25}, which recovers a semisimple
Weil representation from Frobenius traces over such auxiliary extensions. We extend their method by first determining the
inertia types and their multiplicities. These determine which
Frobenius traces are needed, allowing us to tailor the auxiliary extensions $M/K$ to the inertia action.

\medskip
The reconstruction procedure applies to arbitrary curves, provided a
suitable potentially semistable model $\Y$ and a finite Galois extension
$L/K$ resolving it can be computed.
It can therefore be combined with any method that supplies these data.

To provide this input in the superelliptic cases stated at the beginning,
we use the cover method of \cite{superell,oberwolfach}. Starting from a finite cover
\[
   \varphi:Y\to\PP^1_K,
\]
this method constructs a semistable model of $Y$ from a suitable semistable model of the projective line.
All our computations are based on the valuation-theoretic methods developed in
Julian R\"uth's thesis~\cite{RuthModels} and implemented in the Sage
toolbox MCLF~\cite{MCLF}.
\emph{Admissible reduction} applies whenever the geometric Galois group
of the Galois closure of $\varphi$ has order prime to $p$
(Theorem~\ref{thm:admissible_reduction}). In particular, it provides the
geometric input in case (i). Note that, even in this case, wild inertia can act nontrivially, as illustrated in \cite[Example~3.1]{WeilRep}.

In case (ii), the required reduction methods are also available.
Lehr--Matignon~\cite{LehrMatignon} treat cyclic covers of degree $p$
with an equidistant branch locus. The extension to arbitrary branch
loci is implemented in MCLF~\cite{MCLF} and described in
\cite[\S3]{oberwolfach}; a full account of that construction remains
unpublished. For $p=2$, explicit semistable-reduction algorithms are
also given by Gehrunger--Pink~\cite{GPHyperell} and
Fiore--Yelton~\cite{FioreYelton}. Ossen's
thesis~\cite{OssenThesis} treats degree-$p$ covers which need not be
Galois. Examples of cases (i) and (ii) are given in
\S\ref{subsec:example1} and \S\ref{subsec:example2}, respectively.

A possible further application is to smooth plane quartics, for which
the semistable reduction method of \cite{SchwegeleSternWewers26} could also
supply the required input. We plan to incorporate this method into our
implementation in the near future.

Previous work computes local Galois representations for elliptic
curves~\cite{Rohrlich,Nirvana,CoppolaWildCyclic26} and hyperelliptic
curves in odd residue characteristic~\cite{DokchitserDokchitserMaistretMorgan23,DD,DokchitserDokchitser25},
with routines available in Magma~\cite{MagmaLocalGalois}.
Dokchitser~\cite{DokchitserModels21} also computes the full
Weil--Deligne representation for curves admitting a $\Delta_v$-regular
plane equation and acquiring semistable reduction over a tamely ramified extension.

\medskip
We have implemented our algorithm in
SageMath~\cite{WDcurvesCode} for $K=\QQ_p$, using Magma for the local
Galois computations. For superelliptic curves of degree prime to $p$,
the geometric input is computed directly from the equation for the curve.
For superelliptic curves of degree $p$, our algorithm takes as input
data determining a potentially semistable model. These data can be
generated by MCLF. We plan to connect its degree-$p$ reduction routines
with our implementation in the near future, so that the required input
is supplied automatically.

We have tried to make this article largely self-contained, which proved
useful when using AI to write the accompanying code. This, at least, is
our excuse for the length.

\bigskip
We fix the following notation throughout the paper. We write
$K^\nr\subset\overline K$ for the maximal unramified extension,
and $v_K$, $\OO_K$, and $\FF_K$ for the valuation, valuation ring,
and residue field of $K$, with $|\FF_K|=q=p^f$. We write $k$ for the
common residue field of $\overline K$ and $K^\nr$.
For valued extensions $L\subset\overline K$ of $K$, we use $\OO_L$
and $\FF_L$ for the valuation ring and residue field.
If $K$ has characteristic $0$, then we use the normalization $v_K(p)=1$.
If $K$ has characteristic $p$, we normalize $v_K(\pi_K)=1$ for a
uniformizer $\pi_K$ of $K$.

\medskip
Section~1 fixes our conventions for $\ell$-adic and Weil--Deligne
representations. Section~\ref{sec:stable_reduction} describes the
Weil--Deligne representation of a curve in terms of its semistable
reduction. Section~\ref{sec:computing_WD_representation} gives the
reconstruction algorithm, and Section~\ref{sec:covers_of_projective_line}
develops the cover method for obtaining its input.
Section~\ref{sec:examples} treats two examples and compares the explicit
calculations with the implementation.


\section{\texorpdfstring{$\ell$-adic and Weil--Deligne representations}{l-adic and Weil--Deligne representations}}

In this section we recall the basic facts about $\ell$-adic, Weil, and Weil--Deligne representations that will be used throughout the paper, and fix our conventions. For background on these representations, we refer to Tate~\cite[\S~4]{Tate} and Bushnell--Henniart~\cite[\S\S~28 and~32]{BH}. We conclude with Lemma~1.14, a useful decomposition result for Weil--Deligne representations with square-zero monodromy, which will play an important role in Section~2.

\subsection{\texorpdfstring{$\ell$-adic representations}{l-adic representations}} \label{sec:ell-adic_representations}

Let $\ell\neq p$ be a prime. We denote the absolute Galois group of $K$ by $\Gamma_K=\Gal(\overline{K}/K)$. We have a short exact sequence
\[
  1\longrightarrow I_K\longrightarrow\Gamma_K
  \longrightarrow\Gamma_{\FF_K}\longrightarrow 1,
\]
where $I_K:=\Gal(\overline{K}/K^\nr)$ and
$\Gamma_{\FF_K}:=\Gal(\overline{\FF}_K/\FF_K)$.
An \emph{(arithmetic) Frobenius element} is an element $\phi\in\Gamma_K$ which maps to $\Frob_q:x\mapsto x^q$ in $\Gamma_{\FF_K}$.\footnote{This is the convention from \cite{WeilRep}. In the literature, it is more common to work with a \emph{geometric Frobenius element}, i.e.\ an element $\Phi\in\Gamma_K$ which maps to $\Frob_q^{-1}$.}

\begin{defn}
  An $\ell$-\emph{adic representation} of $K$ is a continuous linear representation
  \[
    \rho_\ell:\Gamma_K\longrightarrow\GL(V_\ell),
  \]
  where $V_\ell$ is a finite-dimensional $\QQ_\ell$-vector space. For $m\in \ZZ_{\geq 0}$ the \emph{$m$-th Tate twist} of $V_\ell$ is
  \[
    V_\ell(m):=V_\ell\otimes_{\QQ_\ell}\QQ_\ell(1)^{\otimes m},
  \]
  where
  \[
    \ZZ_\ell(1):=\varprojlim_n\mu_{\ell^n},\qquad
    \QQ_\ell(1):=\ZZ_\ell(1)\otimes_{\ZZ_\ell}\QQ_\ell.
  \]
  For $m\geq0$, we put
  \[
    \QQ_\ell(-m):=\QQ_\ell(m)^\vee,\qquad
    V_\ell(-m):=V_\ell\otimes_{\QQ_\ell}\QQ_\ell(-m).
  \]
\end{defn}

The \emph{$\ell$-adic tame character} is the homomorphism
\[
  t_\ell:I_K\longrightarrow\ZZ_\ell(1)
\]
characterized as follows. If $\pi$ is a uniformizer of $\mathcal O_K$ and $(\pi^{1/\ell^n})_{n\geq 1}$ is a compatible system of $\ell$-power roots, then
\[
  t_\ell(\sigma)
  =\left(\frac{\sigma(\pi^{1/\ell^n})}{\pi^{1/\ell^n}}\right)_{n\geq 1}
  \in\ZZ_\ell(1).
\]
It is equivariant with respect to the action of $\Gamma_K$; in particular, for a Frobenius element $\phi\in\Gamma_K$ we have
\begin{equation} \label{eq:t_ell_is_equivariant}
  t_\ell(\phi\sigma\phi^{-1}) = q\cdot t_\ell(\sigma), \quad \sigma\in I_K.
\end{equation}

We recall Grothendieck's monodromy theorem in the form needed below; see \cite[\S~4.2, Corollary~4.2.2]{Tate}.

\begin{thm}[Grothendieck] \label{thm:monodromy}
  Let $\rho_\ell:\Gamma_K\to\GL(V_\ell)$ be an $\ell$-adic representation.
  \begin{enumerate}[(i)]
  \item There is an open subgroup $I'\subset I_K$ such that $\rho_\ell|_{I'}$ is unipotent. Equivalently, one may take $I'=I_L:=\Gal(\overline K/L)$ for a finite extension $L/K^\nr$ inside $\overline K$.
  \item There exists a unique nilpotent element
    \[
      N_\ell\in\End(V_\ell)(-1)
      =\End(V_\ell)\otimes_{\QQ_\ell}\QQ_\ell(-1)
    \]
    such that, after possibly shrinking $I'$, one has
    \begin{equation} \label{eq:unipotent_monodromy}
      \rho_\ell(\sigma)=\exp\bigl(t_\ell(\sigma)N_\ell\bigr),
      \qquad \sigma\in I'.
    \end{equation}
    
  \item The map $N_\ell:V_\ell\to V_\ell(-1)$ is
    $\Gamma_K$-equivariant.
  \end{enumerate}
\end{thm}

We note that $t_\ell(\sigma)N_\ell\in \End(V_\ell)$ is an endomorphism, as the Tate twists in $t_\ell(\sigma)$ and $N_\ell$ individually cancel out in the product.

\begin{defn}
  The element $N_\ell\in\End(V_\ell)(-1)$ is called the \emph{$\ell$-adic monodromy operator} of $V_\ell$. Equivalently, it may be viewed as a map $N_\ell:V_\ell\to V_\ell(-1)$.
\end{defn}

\begin{rem} \label{rem:unipotent_monodromy}
The exponential formula \eqref{eq:unipotent_monodromy} holds on all of \(I_K\) if and only if the restriction
\(\rho_\ell|_{I_K}\) is unipotent. Indeed, the forward implication is immediate.
Assume that \(\rho_\ell(\sigma)\) is unipotent for every
\(\sigma\in I_K\). Let $I'\subset I_K$ be a subgroup such that \eqref{eq:unipotent_monodromy} holds. For \(\sigma\in I_K\), choose \(m\geq 1\) such that
\(\sigma^m\in I'\). Then
\[
  \rho_\ell(\sigma)^m
  =\rho_\ell(\sigma^m)
  =\exp\bigl(t_\ell(\sigma^m)N_\ell\bigr)
  =\exp\bigl(m\,t_\ell(\sigma)N_\ell\bigr).
\]
Taking logarithms, which is possible since \(\rho_\ell(\sigma)\) is
unipotent, and dividing by \(m\), we obtain
\[
  \log\rho_\ell(\sigma)=t_\ell(\sigma)N_\ell,
\]
and hence
\[
  \rho_\ell(\sigma)
  =\exp\bigl(t_\ell(\sigma)N_\ell\bigr).
\]
\end{rem}

\subsection{Weil representations}\label{sec:WeilRep}

The \emph{Weil group} $W_K$ is the subgroup of $\Gamma_K$ consisting of the elements whose image in $\Gamma_{\FF_K}$ is an integral power of $\Frob_q$. It fits into the exact sequence
\[
  1\longrightarrow I_K\longrightarrow W_K
  \xrightarrow{\,\nu_K\,}\ZZ\longrightarrow 0,
\]
where $\nu_K(\sigma)$ is defined by requiring that the image of
$\sigma$ in $\Gamma_{\FF_K}$ is $\Frob_q^{-\nu_K(\sigma)}$.
 We define a topology on $W_K$ by endowing $I_K$ with the profinite topology and requiring that
 $I_K$ is open. The \emph{norm character}
is the unramified quasi-character
\[
  \norm{\sigma}:=q^{-\nu_K(\sigma)}.
\]
Thus, for every Frobenius element $\phi$ one has
\[
  \nu_K(\phi)=-1,\qquad \norm{\phi}=q.
\]
We call $-\nu_K(\sigma)$ the Frobenius degree of $\sigma\in W_K$.

\begin{defn}
  A \emph{Weil representation} is a finite-dimensional complex representation
  \[
    r:W_K\longrightarrow\GL_{\CC}(V)
  \]
  whose restriction to some open subgroup of $I_K$ is trivial, i.e.~the restriction $r|_{I_K}$ has finite image. It is called \emph{unramified} if $r|_{I_K}$ is trivial. An  \emph{Artin representation} is a Weil representation whose image is finite.
  A Weil representation $r$ is called \emph{pure of weight $w$} if for every Frobenius element $\phi$ the eigenvalues of $r(\phi)$ are $q$-Weil numbers of weight $-w$, that is, they are algebraic numbers all of whose complex conjugates have absolute value $q^{-w/2}$.
\end{defn}

Note that every Artin representation factors through $\Gal(L/K)$ for some finite Galois extension $L/K$.

\begin{exa}
  For  $m\in\ZZ$, $\CC(m)$ denotes the Weil representation corresponding to the (unramified) character $\norm{\cdot}^m$. If $r:W_K\to\GL_{\CC}(V)$ is a Weil representation, $V(m)$ denotes the Weil representation $V\otimes\CC(m)$.
\end{exa}

\begin{lem} \label{lem:Weil-semisimple}
  Let $r:W_K\to\GL(V)$ be a Weil representation. The following three conditions are equivalent:
  \begin{enumerate}[(a)]
  \item
    the representation $r$ is semisimple;
  \item
    the automorphism $r(\phi)\in\GL(V)$ is semisimple for some Frobenius element $\phi\in W_K$,
     \item
    the automorphism $r(\sigma)\in\GL(V)$ is semisimple for every element $\sigma\in W_K$. 
  \end{enumerate}
\end{lem}

\begin{proof}
See \cite[Lemma 28.7]{BH}.
\end{proof}

\begin{prop}
  Let $r:W_K\to\GL(V)$ be an irreducible Weil representation.
  Then the following conditions are equivalent:
  \begin{enumerate}
  \item[(a)] $r$ is an Artin representation;
  \item[(b)] the character $\det(r)$ has finite order.
  \end{enumerate}
  Moreover, for every irreducible Weil representation $r$ there exists an unramified character
  $\chi:W_K\to\CC^\times$ such that $\chi\otimes r$ satisfies the equivalent
  conditions \textup{(a)} and \textup{(b)}.
\end{prop}

\begin{proof}
See \cite[Proposition 28.6]{BH}.
\end{proof}

\subsection{Weil--Deligne representations}\label{sec:WDdef}

Let $\rho_\ell:\Gamma_K\to \GL(V_\ell)$ be an $\ell$-adic representation. Restricting to the Weil group $W_K\subset \Gamma_K$, we obtain a map
$W_K\to \GL(V)$, where $V:=V_\ell \otimes_{\iota} \CC$ for some choice of $\iota:\QQ_\ell\hookrightarrow \CC.$
This representation need not be a Weil representation, since the image of
$I_K\subset W_K$ may be infinite. Grothendieck's monodromy theorem (Theorem \ref{thm:monodromy}) shows that this
``failure'' is measured by a nilpotent monodromy operator; separating off the
corresponding unipotent part leads to the associated Weil--Deligne
representation.

\begin{defn}
  A \emph{Weil--Deligne representation} is a pair $(r,N)$, where $r$ is a
  Weil representation and $N\in\End_{\CC}(V)$ is nilpotent and
  satisfies
  \begin{equation}\label{eq:Nprop}
    r(\sigma)Nr(\sigma)^{-1}=\norm{\sigma}N,
    \qquad \sigma\in W_K.
  \end{equation}
  Equivalently, $N$ is $W_K$-equivariant when regarded as a map $V\to V(-1)$.
  A Weil--Deligne representation with $N=0$ is simply a Weil
  representation. We say that a Weil--Deligne representation is
  \emph{Frobenius semisimple} if its Weil part $r$ is a semisimple
  representation (see Lemma~\ref{lem:Weil-semisimple}).
\end{defn}

\begin{exa}
  The \emph{special representation of dimension $n$}, denoted by ${\rm sp}_n$, has a basis $b_0,\ldots,b_{n-1}$ on which
  \[
    r(\sigma)b_j=\norm{\sigma}^{-j}b_j,
    \qquad
    Nb_0=0,\qquad Nb_j=b_{j-1}\quad(1\leq j\leq n-1).
  \]
  Indeed, for $j\geq 1$,
  \[
    r(\sigma)Nr(\sigma)^{-1}b_j=\norm{\sigma}b_{j-1}
    =\norm{\sigma}Nb_j,
  \]
  and the same identity is clear on $b_0$. The underlying Weil representation of ${\rm sp}_n$ is
  \[
    1\oplus\norm{\mathord\cdot}^{-1}\oplus\cdots
    \oplus\norm{\mathord\cdot}^{1-n}.
  \]
  For an arithmetic Frobenius element $\phi$, one has
  $r(\phi)b_j=q^{-j}b_j$. By our convention for weights, the line $\CC b_j$
  is therefore pure of weight $2j$. In particular, the underlying Weil
  representation of ${\rm sp}_2$ has weights $0$ and $2$, and $Nb_1=b_0$.
  We follow the normalization of \cite[Notation after Corollary~1.3]{DokchitserDokchitser25}.
  Our ${\rm sp}_n$ is the twist by $\norm{\mathord\cdot}^{1-n}$ of the
  special representation defined in \cite[\S~4.1.4]{Tate}.
\end{exa}

\begin{prop}\label{prop:WD-decomposition}
  Every Frobenius-semisimple Weil--Deligne representation has a decomposition, unique up to isomorphism and ordering,
  \begin{equation}\label{eq:decomposition_WD_rep}
    (r,N)\cong\bigoplus_j\pi_j\otimes{\rm sp}_{n_j},
  \end{equation}
  where the $\pi_j$ are irreducible Weil representations and $n_j\geq 1$.
\end{prop}

\begin{proof}
See \cite[\S~5, Corollary~2]{Rohrlich}.
\end{proof}

We now associate a Weil--Deligne representation $\WD(V_\ell)$ with an $\ell$-adic representation $\rho_\ell:\Gamma_K\to\GL(V_\ell)$. For this we make three choices:
\begin{itemize}
\item a Frobenius element $\phi\in W_K$,
\item an integral trivialization $\tau:\ZZ_\ell(1)\iso\ZZ_\ell$, and
\item an embedding $\iota:\QQ_\ell\hookrightarrow\CC$.
\end{itemize}

Every $\sigma\in W_K$ can be written uniquely as
$\sigma=\phi^m g$, with $m\in\ZZ$ and $g\in I_K$. With the convention above we have
$\nu_K(\sigma)=-m$. Define
\begin{equation}\label{eq:ell-adic_to_WD}
  r_\ell(\sigma):=\rho_\ell(\sigma)
  \exp\bigl(-t_\ell(g)N_\ell\bigr),
  \qquad \text{ for }\sigma=\phi^m g,
\end{equation}
where the Tate factors in $t_\ell(g)\in\ZZ_\ell(1)$ and
$N_\ell\in\End(V_\ell)(-1)$ are contracted. One checks, using
Theorem~\ref{thm:monodromy}\textup{(iii)} and
equation~\eqref{eq:t_ell_is_equivariant}, that $r_\ell$ is multiplicative.
Moreover, on a sufficiently small open subgroup of inertia, the two factors
on the right cancel by Theorem~\ref{thm:monodromy}\textup{(ii)}; hence
$r_\ell$ is an $\ell$-adic Weil representation, i.e.\ a finite-dimensional $\QQ_\ell$-representation of $W_K$ whose restriction to $I_K$ has finite image. Note that $\rho_\ell$ is uniquely determined by $(r_\ell,N_\ell)$: for an element $\sigma=\phi^m g\in W_K$ we have
\begin{equation}\label{eq:WD_to_ell-adic}
  \rho_\ell(\sigma)
  =r_\ell(\sigma)\exp\bigl(t_\ell(g)N_\ell\bigr).
\end{equation}
Since $W_K$ is a dense subgroup of $\Gamma_K$ and $\rho_\ell$ is continuous,
this determines $\rho_\ell$ uniquely. We call $(r_\ell,N_\ell)$ the
\emph{$\ell$-adic Weil--Deligne datum} associated with $V_\ell$ and the chosen
Frobenius element $\phi$.

Using the trivialization $\tau$, we may regard the tame character as a homomorphism
$t_\ell:I_K\to\ZZ_\ell$. After extending scalars to $\QQ_\ell$, we may also regard
$N_\ell$ as an element of $\End_{\QQ_\ell}(V_\ell)$. Finally, using the embedding $\iota$, we define
\[
   \WD(V_\ell) = (r,N) := (r_\ell\otimes_\iota\CC, N_\ell\otimes_\iota\CC)
\]
as the base extension of $(r_\ell,N_\ell)$ to $\CC$.
For fixed $\iota$, the isomorphism class of $\WD(V_\ell)$ determines that
of $V_\ell$. Indeed, it determines the representation
$V_\ell\otimes_{\QQ_\ell}\overline{\QQ}_\ell$ up to isomorphism
by \cite[\S~32.6]{BH}. The Noether--Deuring theorem
\cite[Theorem~19.25]{LamNoncommutativeRings} then implies that the
original $\QQ_\ell$-representation $V_\ell$ is determined up to isomorphism
by this scalar extension.

\begin{prop}
  The pair $\WD(V_\ell)=(r,N)$ is a Weil--Deligne representation that depends functorially on $V_\ell$.
  Up to isomorphism, $\WD(V_\ell)=(r,N)$
  does not depend on the choice of the Frobenius element $\phi$ or the
  integral trivialization $\tau$.
\end{prop}

\begin{proof}
See \cite[Theorem 32.6]{BH}.
\end{proof}

In general, $\WD(V_\ell)$ does depend on the choice of the embedding
$\iota:\QQ_\ell\hookrightarrow\CC$: changing $\iota$ may change the images
of the $\ell$-adic Frobenius eigenvalues.

\begin{defn}
  An $\ell$-adic representation $V_\ell$ is called \emph{Frobenius semisimple} if its associated Weil--Deligne representation $\WD(V_\ell)$ is Frobenius semisimple.
\end{defn}

Weil--Deligne representations with square-zero monodromy, as in the following
lemma, play a crucial role throughout this article. 

\begin{lem}\label{lem:WD-splitting}
  Let $(r,N)$ be a Weil--Deligne representation with $N^2=0$.
  Set
  \begin{equation}\label{eq:monodromy_filtration}
    M_{-2}:=0\subset M_{-1}:=\operatorname{Im}(N)
    \subset M_0:=\ker(N)\subset M_1:=V.
  \end{equation}
  \begin{enumerate}[(i)]
  \item If $(r,N)$ is Frobenius semisimple, there exists an isomorphism of
    Weil--Deligne representations
    \[
      V\cong\Gr_0^M\oplus
      \bigl(\Gr_{-1}^M\otimes{\rm sp}_2\bigr).
    \]
    In general, this isomorphism is noncanonical.
  \item Suppose that, among the graded pieces $\Gr_i^M$ for $-1\leq i\leq 1$,
    those that are nonzero are semisimple and pure of pairwise distinct weights. Then $(r,N)$ is Frobenius
    semisimple and the decomposition in \textup{(i)} is canonical.
  \end{enumerate}
\end{lem}

\begin{proof}
  Assume first that $(r,N)$ is Frobenius semisimple.
  By definition, the underlying Weil representation is semisimple. We may
  therefore choose $W_K$-stable complements $A$ and $B$ such that
  \[
    M_0=M_{-1}\oplus A,\qquad V=M_0\oplus B.
  \]
  The quotient map identifies $A$ with $M_0/M_{-1}=\Gr_0^M$. Moreover,
  \[
    N|_B:B\longrightarrow M_{-1}
  \]
  is an isomorphism of vector spaces. Indeed, it is injective because
  $B\cap M_0=0$, and it is surjective because $N(V)=M_{-1}$ and $N(M_0)=0$.
  The covariance relation \eqref{eq:Nprop} gives
  \[
    N\bigl(r(\sigma)b\bigr)=\norm{\sigma}^{-1}r(\sigma)N(b),
    \qquad \sigma\in W_K,\quad b\in B.
  \]
  Thus $N|_B$ identifies the Weil representation on $B$ with
  $M_{-1}\otimes\norm{\mathord\cdot}^{-1}$. If $b_0,b_1$ is the standard
  basis of ${\rm sp}_2$, the map
  \[
    M_{-1}\otimes{\rm sp}_2\longrightarrow M_{-1}\oplus B,\qquad
    x\otimes b_0\longmapsto x,\quad
    x\otimes b_1\longmapsto (N|_B)^{-1}(x),
  \]
  is an isomorphism of Weil--Deligne representations. Since
  $M_{-1}=\Gr_{-1}^M$, this proves \textup{(i)}. The choices of $A$ and $B$
  are not unique in general, so the decomposition need not be canonical. 

  Suppose now that the hypotheses of \textup{(ii)} hold. For any Frobenius element $\phi$, the operator $r(\phi)$ preserves $M_\bullet$. The action of each $r(\phi)$ on the nonzero graded pieces is semisimple, by hypothesis. Since the graded pieces are pure of distinct weights by assumption, the spectra of $r(\phi)$ on the nonzero graded pieces are disjoint. Hence the corresponding  minimal polynomials $p_i$ are pairwise coprime. The semisimplicity of the action on the graded pieces implies that the $p_i$ are  also squarefree.

  Put $p_i=1$ whenever $\Gr_i^M=0$.
  Note that $p_1(r(\phi))$ maps $V$ into $M_0$, $p_0(r(\phi))$ maps $M_0$ into
  $M_{-1}$, and $p_{-1}(r(\phi))$ annihilates $M_{-1}$. It follows that
  \[
    p_{-1}(r(\phi))p_0(r(\phi))p_1(r(\phi))=0.
  \]
  The minimal polynomial of $r(\phi)$ therefore divides a squarefree
  polynomial, so $r(\phi)$ is semisimple. Now
  Lemma~\ref{lem:Weil-semisimple} shows that $r$ is semisimple; hence $(r,N)$
  is Frobenius semisimple.

  We may now apply part \textup{(i)}. To prove canonicity, consider the two
  exact sequences of Weil representations
  \[
    0\longrightarrow\Gr_{-1}^M\longrightarrow M_0
    \longrightarrow\Gr_0^M\longrightarrow 0
  \]
  and
  \[
    0\longrightarrow M_0\longrightarrow V
    \longrightarrow\Gr_1^M\longrightarrow 0.
  \]
  Semisimplicity gives splittings of both sequences. Any two splittings of
  the first differ by a Weil morphism
  $\Gr_0^M\to\Gr_{-1}^M$, which is zero because its source and target are
  pure of distinct weights. Thus the first splitting is unique and identifies
  $M_0$ with $\Gr_{-1}^M\oplus\Gr_0^M$. Any two splittings of the second
  sequence differ by a Weil morphism $\Gr_1^M\to M_0$, which is again zero
  by the pairwise distinct weights. Hence both $A$ and $B$ are uniquely
  determined, and the construction in \textup{(i)} gives the canonical
  decomposition.
\end{proof}

\begin{rem}
  Under the hypotheses of Lemma~\ref{lem:WD-splitting} (ii), the Weil--Deligne representation is canonically determined by its graded Weil representations. Consequently, if the complex realizations of these graded representations are independent of the coefficient prime \(\ell\) and of the embedding \(\iota:\QQ_\ell\hookrightarrow\CC\), then the same is true of the full Weil--Deligne representation.
\end{rem}

For a Weil--Deligne representation $(r,N)$ on $V$, its local Euler
polynomial is
\[
  P_{(r,N)}(T)
  =
  \det\!\left(
    1-r(\phi^{-1})T
    \,\middle|\,
    (\ker N)^{I_K}
  \right),
\]
where $\phi\in W_K$ is a lift of the arithmetic Frobenius of $\FF_K$.
Its conductor exponent is
\[
  a(r,N)
  =
  \dim V-\dim(\ker N)^{I_K}+\operatorname{Sw}(r),
\]
and its Swan conductor is the Swan conductor $\operatorname{Sw}(r)$
of the underlying Weil representation.
See \cite[\S~4.1.6]{Tate} for the local factor and conductor formulas.


\section{Semistable reduction and the Weil--Deligne representation of a curve}
\label{sec:stable_reduction}

In this section, we fix a smooth, projective, and absolutely irreducible curve $Y$ of genus $g$ over $K$, and let $\ell\neq p$. We consider the $\ell$-adic Galois representation
\[
  \rho_\ell:\Gamma_K\to \GL(V_\ell), \quad V_\ell:=H^1_\et(Y_{\Kb},\QQ_\ell).
\]
Our goal is to describe its associated Weil--Deligne representation $\WD(V_\ell)$ explicitly in terms of a semistable model of $Y$ equipped with a residual action (Remark \ref{rem:resaction}).
The residual action enters the theoretical description here;
\S\ref{sec:computing_WD_representation} explains how to compute the
Weil--Deligne representation without determining this action explicitly.

In \S\ref{subsec:setup} we consider extensions $L$ finite over $K$ or
finite over $K^\nr$, with residue field $\FF_L$ finite or equal to $k$,
respectively. From \S\ref{subsec:residual_action} onward, we assume that
$L/K^\nr$ is finite and $L/K$ is Galois, unless explicitly stated otherwise.

In \cite{WeilRep} we treated the compact-type case, i.e.~the case that the dual graph of the stable reduction is a tree. Here the first homology vanishes, and hence the monodromy operator $N$ as well. In \cite[Proposition~1.5]{WeilRep} it is shown that, in the compact-type case, the associated Weil representation is determined by, and can be computed from the residual action of $\Gamma_K$ on the normalization $\Yb$ of the special fiber $\Y_s$ of the stable model of $Y$.

In this section we treat the general case. We prove (Corollary \ref{cor:weight-monodromy}) that we have a canonical decomposition
\[
  \WD(V_\ell)
  \simeq
  H^1_W(\Yb)
  \oplus
  \bigl(H^1_W(\Delta)\otimes{\rm sp}_2\bigr),
\]
where $\Delta$ is the dual graph of the special fiber $\Y_s$ of the semistable model introduced below, and $H^1_W(\Yb)$ resp.\ $H^1_W(\Delta)$ denote the Weil representations associated with $H^1_\et(\Yb,\QQ_\ell)$ resp.\ $H^1(\Delta,\QQ_\ell)$. This is the concrete form of the decomposition from Lemma \ref{lem:WD-splitting}. The proof also shows  that $\WD(V_\ell)$ is Frobenius semisimple and independent of $\ell$ (Corollary~\ref{cor:ell-independence}).

\subsection{Stably marked curves and stable reduction}\label{subsec:setup}

Before turning to the cohomology of a semistable model, we recall how to obtain such a model together with a canonical residual Galois action.
We begin by recalling stable reduction for marked curves. Markings will play an important role later (in the construction of resolving extensions in Section~\ref{sec:covers_of_projective_line}), and it is convenient to introduce the relevant terminology here.

\begin{defn}\label{def:marked_semistable_curve}
Let $T$ be a scheme and $X\to T$ a semistable curve over $T$.
\begin{enumerate}[(i)]
\item
  A \emph{marking} on $X$ over $T$ of degree $n$ is a closed subscheme
  $S\subset X$ contained in the smooth locus of $X\to T$ such that $S\to T$
  is finite \'etale of degree $n$. The pair $(X/T,S)$ is called a
  \emph{marked semistable curve}. A marking $S\subset X$ of degree $n$ is
  called \emph{split} if it is the disjoint union of $n$ sections
  $x_1,\ldots,x_n:T\to X$.
\item
  A marked semistable curve $(X/T,S)$ is called \emph{stably marked} of type
  $(g,n)$ if the marking $S$ has degree $n$ and, for every geometric point
  $\bar{s}:\Spec\Omega\to T$, the fiber $X_{\bar{s}}$ with the points of
  $S_{\bar{s}}$ in any ordering is an $n$-pointed stable curve of genus $g$
  in the sense of \cite[Definition~1.1]{Knudsen83}.
  Explicitly, each geometric fiber is connected of arithmetic genus $g$,
  and every component $C$ of its normalization satisfies
  $2g(C)-2+s_C>0$, where $s_C$ counts the marked points and preimages of
  nodes on $C$.
  If $S$ is split, this is equivalent to saying that $(X/T,S)$, with any
  ordering of its sections, is an $n$-pointed stable curve.
\end{enumerate}
\end{defn}

\begin{rem}
  In particular, a split stably
  marked curve, together with such an ordering, gives an object of the
  moduli stack $\overline{\M}_{g,n}$, see \cite[Theorem~2.7]{Knudsen83}.
\end{rem}

Let us now fix a stably marked curve $(X,S)$ over $K$ of type $(g,n)$ and
assume that $X$ is smooth over $K$. A \emph{stably marked model} of $(X,S)$
is a stably marked curve $(\X,\Sc)$ over $\OO_K$, together with an
identification of its generic fiber with $(X,S)$. If such a model exists, we
say that $(X,S)$ has \emph{stable reduction} over $K$. The case $S=\emptyset$
is allowed; for $g\geq2$ this recovers the usual notion of the stable model
of $X$.

The Stable Reduction Theorem of Deligne and Mumford carries over to the
marked case. More precisely, the following holds.

\begin{thm}\label{thm:marked_stable_reduction}
  Let $(X,S)$ be a smooth stably marked curve over $K$.
\begin{enumerate}[(i)]
\item
  There exists a finite separable extension $L/K$ such that the base change
  $(X_L,S_L)$ has stable reduction over $L$.  
\item
  If $(X,S)$ has stable reduction over $L$ then the stably marked model
  $(\X,\Sc)$ of $(X_L,S_L)$ is unique, up to unique isomorphism restricting to the identity on the generic fiber.
\item
  Let $L/K^\nr$ be a finite Galois extension over which $(X,S)$ has stable reduction, and let $(\X,\Sc)$ denote the stably marked model of $(X_L,S_L)$. The natural action of $I:=\Gal(L/K^\nr)$ on $(X_L,S_L)$ extends to $(\X,\Sc)$. Let $H\subset I$ denote the kernel of the induced action on $\X_s$. Then $(X,S)$ has stable reduction over the subfield $L':=L^H$.
\end{enumerate}
\end{thm}

We call the action of $I$ on $\X_s$ the \emph{residual action}. See Remark \ref{rem:resaction} for a more general use of this terminology.

\begin{proof}
In the unmarked case, (i) and (ii) are proved in
\cite{DeligneMumford69}. The extension to the marked case follows from
\cite{Knudsen83}. Claim (iii) is probably well known, too, but for lack of an
adequate reference we sketch a proof.\footnote{In the unmarked case,
Claim (iii) is usually proved by combining
\cite[Corollary~2.7]{DeligneMumford69} with
\cite[Lemme~5.16]{Deschamps81}, see e.g.\
\cite[Proposition~2.2.2]{Raynaud3pt}. This proof does not immediately
generalize to the marked case.}

Assume the assumptions of (iii) hold. Since the residue field $k$ of $K^\nr$ is algebraically closed, the local ring $\OO_L$ is strictly henselian and so the marking $\Sc\subset\X$ is a finite disjoint union of sections $x_i:\Spec\OO_L\to\X$. After choosing an ordering we may therefore consider $(\X,\Sc)$ as an $n$-pointed stable curve, i.e.\ as an object of the moduli stack $\overline{\M}_{g,n}$, see \cite[Theorem~2.7]{Knudsen83}.

Put $(\Xb,\Sb):=(\X_s,\Sc_s)$. Choose an étale presentation
\[
    p \colon U \longrightarrow \overline{\mathcal M}_{g,n}
\]
and a geometric point \(u \colon \Spec k \to U\), together with an identification of
\(p(u)\) with the  $n$-pointed stable curve \((\overline X,\overline S)\). Let 
\[
    R:=\OO^{\rm sh}_{U,u}
\]
denote the strict henselian local ring of $U$ at $u$. The stably marked curve $(\X,\Sc)$ defines a morphism
\[
    g:\Spec\OO_L\longrightarrow \overline{\M}_{g,n}
\]
whose special fiber is identified with $p(u)$. Consider the $2$-fiber product
\[
    V:=\Spec\OO_L\times_{\overline{\M}_{g,n}}U.
\]
The chosen identification of the special fiber defines a $k$-point of $V$ above the
closed point of $\Spec\OO_L$. Since $V\to\Spec\OO_L$ is étale and $\OO_L$ is
strictly henselian, this point extends uniquely to a section; see
\cite[Tag~04GG]{stacks-project}. Equivalently, $(\X,\Sc)$ is induced, up to unique
isomorphism respecting the special fiber, by a unique local homomorphism
\[
    f:R\longrightarrow\OO_L.
\]
See \cite[Tag~04GU]{stacks-project}.
Similarly, for every $\sigma\in I$, we may consider the $n$-pointed stable curve
\[
   (\X^\sigma,\Sc^\sigma)
   :=(\X\times_{\sigma^*}\Spec\OO_L,
      \Sc\times_{\sigma^*}\Spec\OO_L).
\]
Since $\sigma\in I$ acts trivially on the residue field $k$, we have a natural identification of its special fiber with $(\Xb,\Sb)$. The curve $(\X^\sigma, \Sc^\sigma)$ therefore corresponds to the morphism
\[
    f_\sigma=\sigma\circ f:R\to\OO_L.
\]

By the uniqueness of the stably marked model, the natural action 
 of $I$ on $X_L$ extends to an action of $I$ on $(\X, \Sc)$. We write  $\phi_\sigma:\X^\sigma\iso\X$ for the $\OO_L$-linear isomorphism corresponding to $\sigma\in I$. If $\sigma$ lies in the subgroup $H$ then $\phi_\sigma$ restricts to the identity on the special fiber, by the definition of $H$. Since the marked sections have pairwise distinct specializations, $\phi_\sigma$ also respects their chosen ordering. It follows that $f_\sigma=\sigma\circ f=f$ for all $\sigma\in H$. In other words, $f$ factors through a local ring homomorphism
\[
    f':R\to\OO_{L'}=\OO_L^H,
\]
corresponding to an $n$-pointed stable curve $(\X',\Sc')$ over $\OO_{L'}$, together with an identification of its special fiber with $(\Xb,\Sb)$. By construction, we have a unique isomorphism of stably marked curves
\[
    (\X',\Sc')\otimes_{\OO_{L'}}\OO_L \cong(\X,\Sc)
\]
that restricts to the identity on the special fiber $(\Xb,\Sb)$. Uniqueness implies that this isomorphism is $H$-equivariant. It follows that the restriction to the generic fiber descends to an isomorphism
\[
   (\X',\Sc')\otimes_{\OO_{L'}} L' \cong (X_L,S_L)/H \cong (X_{L'},S_{L'}).
\]
So $(\X',\Sc')$ is a stably marked model of $(X_{L'},S_{L'})$; in
particular, $(X_{L'},S_{L'})$ admits a stably marked model. This completes
the proof of the theorem. 
\end{proof}

\begin{cor}\label{cor:minimal_stable_extension}
  Let $(X,S)$ be a smooth stably marked curve over $K$. There exists a unique
  minimal finite separable extension $L/K^\nr$ over which $(X,S)$ has stable reduction.
  It is Galois over $K$, and the residual action of
  $I:=\Gal(L/K^\nr)$ on the special fiber of the stably marked model is
  faithful.
\end{cor}

\begin{proof}
  Choose a finite Galois extension $L_0/K^\nr$ over which $(X,S)$ has stable
  reduction. Let $H$ be the kernel of the residual action and put
  $L:=L_0^H$. Theorem~\ref{thm:marked_stable_reduction}\textup{(iii)} shows
  that $(X,S)$ has stable reduction over $L$, and the residual action of
  $\Gal(L/K^\nr)$ is faithful. 

  Let $L_1/K^\nr$ be any finite separable extension over which $(X,S)$ has stable
  reduction, and choose a finite Galois extension $M/K^\nr$ containing both
  $L$ and $L_1$. By uniqueness, the stable model over $\OO_M$ is the base
  change of the stable models over $\OO_L$ and $\OO_{L_1}$. Hence
  $\Gal(M/L_1)$ acts trivially on its special fiber. Since the residual
  action over $L$ is faithful, the kernel of the residual action of
  $\Gal(M/K^\nr)$ is $\Gal(M/L)$. It follows that
  $\Gal(M/L_1)\subset\Gal(M/L)$, and hence $L\subset L_1$. This proves
  minimality and uniqueness. Finally, every $K$-conjugate of $L$ has the same
  minimal property, so $L$ is Galois over $K$.
\end{proof}

\begin{rem}
  In the unmarked case, Proposition~1.3 of \cite{WeilRep} essentially asserts
  the same conclusions as Corollary~\ref{cor:minimal_stable_extension}.
  Unfortunately, its proof has a serious gap: it refers to
  \cite[Cor.~2.3.3]{Raynaud3pt}, which does not apply in the situation at
  hand. We believe that the basic strategy of the proof is nevertheless
  correct; it will be worked out and published elsewhere.  Since the statement of Proposition~1.3 of \cite{WeilRep} is a special case of Corollary~\ref{cor:minimal_stable_extension}, the results of \cite{WeilRep} are not affected by this mistake.
\end{rem}

\subsection{The residual action}\label{subsec:residual_action}

 We now fix a marking $S$ on $Y$ such that $(Y,S)$ is stably marked; if $g\geq 2$, $S$ may in fact be empty. Let $L/K^\nr$ be the minimal extension of Corollary~\ref{cor:minimal_stable_extension}, and let $(\Y,\Sc)$ denote the stably marked model of $(Y_L,S_L)$ over $\OO_L$. For the rest of this section we forget the marking $\Sc$ and retain only the underlying semistable model $\Y$, together with its residual action. Its special fiber $\Y_s$ is a reduced projective curve over $k$ with at most ordinary double points.

\begin{rem}\label{rem:resaction}
  The extension $L$ and the model $\Y$ may depend on the marking $S$, and $L$
  may be larger than the minimal extension over which $Y$ has semistable
  reduction. More generally, the monodromy description of
  Theorem~\ref{thm:weight-monodromy} and the conclusions of
  Corollaries~\ref{cor:weight-monodromy} and~\ref{cor:ell-independence}
  hold for any $\Gal(L/K)$-equivariant semistable model of $Y_L$ over a
  finite extension $L/K^\nr$ with $L/K$ Galois. Neither minimality of $L$
  nor faithfulness of the residual inertia action is required.
\end{rem}

Put
\[
  G:=\Gal(L/K),\qquad I:=\Gal(L/K^\nr).
\]
We have a short exact sequence
\[
  1\longrightarrow I\longrightarrow G
  \longrightarrow\Gamma_{\FF_K}\longrightarrow 1.
\]
By uniqueness of the stably marked model, the natural action of $G$ on
$(Y_L,S_L)$ extends to $(\Y,\Sc)$. After forgetting the marking, it induces a
$k$-semilinear residual action on $\Y_s$, whose restriction to $I$ is
$k$-linear. We write
\[
  \kappa:\Gamma_K\longrightarrow G
\]
for the quotient map. Its kernel is
\[
  I_L:=\Gal(\Kb/L)\subset I_K,
\]
and $I_K/I_L\simeq I$. Thus $I$ is a finite group, and it  acts
faithfully on $\Y_s$ by Corollary~\ref{cor:minimal_stable_extension}.

Let $\Yb$ be the normalization of $\Y_s$. We use the notation
\[
  V_{\ell,s}:=H^1_\et(\Y_s,\QQ_\ell),
  \qquad
  \overline V_\ell:=H^1_\et(\Yb,\QQ_\ell).
\]
The residual action makes both spaces $\ell$-adic representations of
$\Gamma_K$ through $\kappa$. Proper base change and the nearby-cycle map give
the natural cospecialization morphism
\begin{equation}\label{eq:cospecialization}
  V_{\ell,s}=H^1_\et(\Y_s,\QQ_\ell)
  \longrightarrow
  V_\ell=H^1_\et(Y_{\Kb},\QQ_\ell),
\end{equation}
which will be seen in \eqref{eq:ses1} to be injective. 

\subsection{The dual graph and the normalization sequence}\label{sec:dual_graph}

The graph and vanishing-cycle formalism used below appeared in an earlier
arXiv version \cite[\S\S~2.5--2.8]{superell_preprint} of \cite{superell}, but
was omitted from the published article. We include a streamlined account in
order to fix the conventions and make the proof of the Weil--Deligne
decomposition self-contained.

Let
\[
  \pi:\Yb\longrightarrow\Y_s
\]
be the normalization morphism. The dual graph $\Delta=(V,E)$ has one vertex
for each connected component of $\Yb$ and one edge for each node of $\Y_s$.
For $e\in E$, let $y_e$ be the corresponding node and choose an ordering
\[
  \pi^{-1}(y_e)=\{y'_e,y''_e\}.
\]
The vertices corresponding to the components containing $y'_e$ and $y''_e$
are denoted by $s(e)$ and $t(e)$, respectively. This choice orients every
edge, but the orientation need not be preserved by the residual action.

Let $\Lambda$ be a commutative ring. The graph chain complex is
concentrated in degrees $0$ and $1$, with $C_0(\Delta,\Lambda)$ freely
generated by $V$, $C_1(\Delta,\Lambda)$ freely generated by the chosen
oriented edges, and boundary map
\begin{equation}\label{eq:graph_boundary_map}
  \partial:C_1(\Delta,\Lambda)\longrightarrow C_0(\Delta,\Lambda),
  \qquad \partial(e)=t(e)-s(e).
\end{equation}
Its dual cochain complex has
\[
  C^0(\Delta,\Lambda)=\Lambda^V,
  \qquad C^1(\Delta,\Lambda)=\Lambda^E,
\]
and
\[
  d:C^0(\Delta,\Lambda)\longrightarrow C^1(\Delta,\Lambda),
  \qquad d\varphi(e)=\varphi(t(e))-\varphi(s(e)).
\]
Thus
\begin{equation}\label{eq:ker_graph_boundary_map}
  H_1(\Delta,\Lambda)=\ker(\partial),
  \qquad
  H^1(\Delta,\Lambda)=\operatorname{coker}(d).
\end{equation}
An automorphism of $\Delta$ sends an oriented edge to the chosen orientation
of its image with sign $+1$, and with sign $-1$ if it reverses that
orientation. Together with the usual action on vertices, this defines
equivariant chain and cochain complexes. The resulting actions on graph
homology and cohomology are independent of the auxiliary orientations. These
groups are finite free $\Lambda$-modules, and their formation commutes with
base change and inverse limits.

We now derive the first exact sequence. Put
$\Lambda_n:=\ZZ/\ell^n\ZZ$, and let
$i_e:\{y_e\}\hookrightarrow\Y_s$ be the inclusion. There is an exact
normalization sequence of sheaves on $(\Y_s)_\et$,
\begin{equation}\label{eq:normalization-sheaves}
  0\longrightarrow\underline{\Lambda_n}
  \longrightarrow\pi_*\underline{\Lambda_n}
  \longrightarrow\bigoplus_{e\in E}i_{e,*}\underline{\Lambda_n}
  \longrightarrow0.
\end{equation}
At $y_e$, the last map sends a locally constant function on the two branches
to its value at $y''_e$ minus its value at $y'_e$. It follows that the induced map on global sections is the coboundary map
\[
    d:\Lambda_n^V  =  H^0_\et(\Yb,\Lambda_n) = H^0(\Y_s,\pi_*\underline{\Lambda_n}) \longrightarrow \Lambda_n^E = \bigoplus_{e\in E} H^0_\et(i_{e,*}\underline{\Lambda_n})
\]
of $C^\bullet(\Delta,\Lambda_n)$. Since $\Y_s$ is connected the beginning of the associated
cohomology sequence is
\[
  0\longrightarrow\Lambda_n
  \longrightarrow\Lambda_n^V
  \xrightarrow{d}\Lambda_n^E
  \longrightarrow H^1_\et(\Y_s,\Lambda_n)
  \longrightarrow H^1_\et(\Yb,\Lambda_n)
  \longrightarrow0.
\]
We therefore
obtain the natural equivariant exact sequence
\begin{equation}\label{eq:normalization-finite}
  0\longrightarrow H^1(\Delta,\Lambda_n)
  \longrightarrow H^1_\et(\Y_s,\Lambda_n)
  \xrightarrow{\,\pi^*\,}H^1_\et(\Yb,\Lambda_n)
  \longrightarrow0.
\end{equation}
The transition maps are surjective, so passage to the inverse limit and then
to $\QQ_\ell$ preserves exactness. In particular,
\begin{equation}\label{eq:ses2}
  0\longrightarrow H^1(\Delta,\QQ_\ell)
  \longrightarrow V_{\ell,s}
  \xrightarrow{\,\pi^*\,}\overline V_\ell
  \longrightarrow0.
\end{equation}

\subsection{Vanishing cycles and monodromy}\label{sec:weightfilt}

The material in this section is essentially a translation of the results of \cite[Expos\'e~XIII, \S~2 and Expos\'e~XV, \S~2.2, especially 2.2.5]{SGA7II} to our situation. Let $R^q\Psi(\Lambda_n)$ denote the nearby-cycle sheaves on $\Y_s$. In relative dimension one, the nearby-cycle sheaves are given by
\[
  R^0\Psi(\Lambda_n)\simeq\Lambda_n,
  \qquad
  R^1\Psi(\Lambda_n)
  \simeq\bigoplus_{e\in E}i_{e,*}\Lambda_n(-1),
\]
and $R^q\Psi(\Lambda_n)=0$ for $q\neq0,1$. The vanishing-cycle exact sequence
\cite[Expos\'e~XIII, (2.1.8.9), p.~103]{SGA7II} consequently gives the
equivariant exact sequence
\begin{equation}\label{eq:nearby-cycle-long}
  0\longrightarrow H^1_\et(\Y_s,\Lambda_n)
  \longrightarrow H^1_\et(Y_{\Kb},\Lambda_n)
  \longrightarrow\bigoplus_{e\in E}\Lambda_n(-1)
  \longrightarrow H^2_\et(\Y_s,\Lambda_n).
\end{equation}
Interchanging the two branches at a node changes the sign of the chosen
local generator in the corresponding summand $\Lambda_n(-1)$.
The normalization sequence \eqref{eq:normalization-sheaves} gives the first
isomorphism below, and the fundamental classes of the components give the second:
\[
  H^2_\et(\Y_s,\Lambda_n)\simeq H^2_\et(\Yb,\Lambda_n)
  \simeq\bigoplus_{v\in V}\Lambda_n(-1).
\]

With the ordering of the branches through a node chosen in \S~\ref{sec:dual_graph}, the last map in
\eqref{eq:nearby-cycle-long} sends the generator indexed by $e$ to
$t(e)-s(e)$. It is therefore the graph boundary map $\partial$ from \eqref{eq:graph_boundary_map} with a Tate
twist, and its kernel is $H_1(\Delta,\Lambda_n)(-1)$ by \eqref{eq:ker_graph_boundary_map}. We obtain
\begin{equation}\label{eq:vanishing-finite}
  0\longrightarrow H^1_\et(\Y_s,\Lambda_n)
  \longrightarrow H^1_\et(Y_{\Kb},\Lambda_n)
  \longrightarrow H_1(\Delta,\Lambda_n)(-1)
  \longrightarrow0.
\end{equation}
Passing to $\QQ_\ell$-coefficients gives
\begin{equation}\label{eq:ses1}
  0\longrightarrow V_{\ell,s}
  \longrightarrow V_\ell
  \longrightarrow H_1(\Delta,\QQ_\ell)(-1)
  \longrightarrow0,
\end{equation}
where the first arrow is the cospecialization map
\eqref{eq:cospecialization}.

There is a natural perfect evaluation pairing
\[
  \langle\ ,\ \rangle_\Delta:
  H_1(\Delta,\QQ_\ell)\times H^1(\Delta,\QQ_\ell)
  \longrightarrow\QQ_\ell.
\]
For each chosen oriented edge $e$, let
$\delta_e\in H^1(\Delta,\ZZ)$ be the class of the cochain dual to $e$.
Under the injection in \eqref{eq:ses2}, the same symbol denotes its image in
$V_{\ell,s}$ and, by cospecialization, in $V_\ell$. This is the vanishing
cycle associated with $y_e$: locally it is the image of the oriented
generator of the local cohomology group at the node. This agrees with the
local nearby-cycle description in \cite[Expos\'e~XV, \S~2.2]{SGA7II}.
Reversing the orientation of $e$ replaces $\delta_e$ by $-\delta_e$.

To determine the coefficient of $\delta_e$, choose a
completed local equation at each node
\[
  \widehat{\mathcal O}_{\Y,y_e}
  \simeq
  \widehat{\OO}_L[[u,v]]/(uv-a_e),
  \qquad a_e\in\widehat{\mathfrak m}_L.
\]
Let $\pi_K$ be a uniformizer of $K$.
Extend the normalized valuation $v_K$ to $L$ without renormalizing it, and
define the $K$-normalized thickness as
\[
  \lambda_e:=\frac{v_K(a_e)}{v_K(\pi_K)}\in\QQ_{>0}.
\]
If $a_e=u_e\pi_L^{k_e}$ with
$u_e\in\widehat{\OO}_L^\times$, then
\begin{equation}\label{eq:normalized-thickness}
  \lambda_e=\frac{k_e}{e(L/K^\nr)}.
\end{equation}
 
Let
\[
  \epsilon_{L,n}:I_L\longrightarrow\Lambda_n(1)
\]
be the Kummer character defined using $\pi_L$. Write
$q_n:H^1_\et(Y_{\Kb},\Lambda_n)\to H_1(\Delta,\Lambda_n)(-1)$
for the quotient map in \eqref{eq:vanishing-finite}, and let $j_n$ and $c_n$
denote the injections in \eqref{eq:normalization-finite} and
\eqref{eq:vanishing-finite}, respectively. We normalize $q_n$ by
\[
  \langle q_n(a),\delta\rangle_\Delta
  =\operatorname{Tr}\bigl(a\cup c_nj_n(\delta)\bigr),
  \qquad \delta\in H^1(\Delta,\Lambda_n),
\]
where $\operatorname{Tr}:H^2_\et(Y_{\Kb},\Lambda_n)\to\Lambda_n(-1)$
is the trace map and the graph pairing is extended to the Tate-twisted first
argument. This is the vanishing-cycle coordinate convention in
\cite[Expos\'e~XV, Theorem~3.4(ii)]{SGA7II}.
Below we use the finite-coefficient images of $\delta_e$.
For $\sigma\in I_L$, the variation map is
\[
  \operatorname{Var}_{\sigma,n}:=\sigma-1:
  H^1_\et(Y_{\Kb},\Lambda_n)\longrightarrow H^1_\et(Y_{\Kb},\Lambda_n).
\]
The finite-coefficient \emph{Picard--Lefschetz formula} is the identity
\begin{equation}\label{eq:finite-PL}
  \operatorname{Var}_{\sigma,n}(a)
  =-\sum_{e\in E}k_e\,\epsilon_{L,n}(\sigma)
  \langle q_n(a),\delta_e\rangle_\Delta\,\delta_e;
\end{equation}
see \cite[Expos\'e~XV, 3.3.5 and Theorem~3.4]{SGA7II}. The product of
$\epsilon_{L,n}(\sigma)\in\Lambda_n(1)$ with the graph evaluation in
$\Lambda_n(-1)$ is a scalar. The minus sign is the one in the
Picard--Lefschetz formula in relative dimension one, with $a$ placed first
in the cup product. Each summand is independent of the
chosen orientation, since reversing it changes the signs of both occurrences
of $\delta_e$.

Let $\epsilon_L:I_L\to\ZZ_\ell(1)$ be the inverse limit of the characters
$\epsilon_{L,n}$. On a sufficiently small subgroup of $I_L$, the tame
character of Section~\ref{sec:ell-adic_representations} satisfies
\[
  t_\ell=e(L/K^\nr)\epsilon_L.
\]
After passage to $\QQ_\ell$-coefficients, \eqref{eq:normalized-thickness} gives
\[
  k_e\epsilon_L(\sigma)=\lambda_e t_\ell(\sigma)
\]
for $\sigma$ in this subgroup. Thus the coefficients relative to $t_\ell$
in the Picard--Lefschetz formula are the $\lambda_e$. The variation map
on $V_\ell$ is $\operatorname{Var}_\sigma:=\rho_\ell(\sigma)-1:V_\ell\to V_\ell$.

The exact sequences \eqref{eq:ses2} and \eqref{eq:ses1} define an increasing
filtration $M_\bullet$ on $V_\ell$ by
\begin{equation}\label{eq:filtration_by_ses}
  M_{-1}:=H^1(\Delta,\QQ_\ell)
  \subset M_0:=V_{\ell,s}
  \subset M_1:=V_\ell.
\end{equation}
Its graded pieces are
\begin{equation}\label{eq:graded_pieces}
  \Gr_{-1}^M=H^1(\Delta,\QQ_\ell),\qquad
  \Gr_0^M=\overline V_\ell=H^1_\et(\Yb,\QQ_\ell),\qquad
  \Gr_1^M=H_1(\Delta,\QQ_\ell)(-1).
\end{equation}

The node thicknesses $\lambda_e$ define a weighted graph map over $\QQ$,
\begin{equation}\label{eq:weighted-graph-map}
  \begin{split}
    \mu_\Y:H_1(\Delta,\QQ)&\longrightarrow H^1(\Delta,\QQ),\\
    a&\longmapsto
    -\sum_{e\in E}\lambda_e
    \langle a,\delta_e\rangle_\Delta\,\delta_e.
  \end{split}
\end{equation}
We write
\[
  \mu_{\Y,\ell}:=\mu_\Y\otimes_{\QQ}\QQ_\ell
\]
for its $\ell$-adic realization.
Let
\[
\begin{aligned}
  q_\ell &: V_\ell\longrightarrow H_1(\Delta,\QQ_\ell)(-1),\\
  j_\ell &: H^1(\Delta,\QQ_\ell)\longrightarrow V_{\ell,s},\\
  c_\ell &: V_{\ell,s}\longrightarrow V_\ell
\end{aligned}
\]
be the maps from \eqref{eq:ses1}, \eqref{eq:ses2}, and cospecialization,
respectively. We define
\[
  N_{\Y,\ell}:=c_\ell(-1)\circ j_\ell(-1)\circ\mu_{\Y,\ell}(-1)\circ q_\ell:
  V_\ell\longrightarrow V_\ell(-1).
\]

\begin{thm}\label{thm:weight-monodromy}
  The map $N_{\Y,\ell}$ equals the intrinsic monodromy operator
  $N_\ell:V_\ell\to V_\ell(-1)$, and $M_\bullet$ is its monodromy
  filtration. More precisely,
  \[
    M_{-1}
    =\operatorname{Im}\bigl(N_\ell(1):V_\ell(1)\longrightarrow V_\ell\bigr)
    =H^1(\Delta,\QQ_\ell)
  \]
  and
  \[
    M_0
    =\ker\bigl(N_\ell:V_\ell\longrightarrow V_\ell(-1)\bigr)
    =V_{\ell,s}.
  \]
  The induced map is an isomorphism
  \begin{equation}\label{eq:PL-isomorphism1}
    \overline N_\ell:
    \Gr_1^M(V_\ell)(1)=H_1(\Delta,\QQ_\ell)
    \xrightarrow{\ \sim\ }
    \Gr_{-1}^M(V_\ell)=H^1(\Delta,\QQ_\ell).
  \end{equation}
  Under these identifications it is the $\ell$-adic weighted graph map
  $\mu_{\Y,\ell}$ of \eqref{eq:weighted-graph-map}.
\end{thm}

\begin{proof}
  Since $q_\ell\circ c_\ell=0$, the map $N_{\Y,\ell}$ vanishes on
  $V_{\ell,s}$ and has image in $H^1(\Delta,\QQ_\ell)(-1)\subset V_{\ell,s}(-1)$.
  Hence
  \[
    N_{\Y,\ell}(-1)\circ N_{\Y,\ell}:V_\ell\longrightarrow V_\ell(-2)
    \quad\text{is zero}.
  \]
  Its induced map on the extreme graded pieces is $\mu_{\Y,\ell}$.

  For $\sigma$ in a sufficiently small subgroup of inertia, the
  Picard--Lefschetz formula \eqref{eq:finite-PL}, the comparison of tame
  characters, and passage to $\QQ_\ell$ give intrinsically
  \[
    \rho_\ell(\sigma)
    =1+t_\ell(\sigma)N_{\Y,\ell}
    =\exp\bigl(t_\ell(\sigma)N_{\Y,\ell}\bigr),
  \]
  where the Tate factors are contracted. By the uniqueness assertion in
  Theorem~\ref{thm:monodromy},
  $N_{\Y,\ell}=N_\ell$.

  To finish the proof, it suffices to prove that $\mu_\Y$ is an isomorphism. The map is defined over
  $\QQ$, and for $a\in H_1(\Delta,\QQ)$ one has
  \[
    -\langle a,\mu_\Y(a)\rangle_\Delta
    =\sum_{e\in E}\lambda_e
    \langle a,\delta_e\rangle_\Delta^2.
  \]
  The right-hand side is positive for every nonzero
  $a\in H_1(\Delta,\QQ)$: all $\lambda_e$ are positive, and the edge
  coefficients $\langle a,\delta_e\rangle_\Delta$ detect every nonzero chain. Thus the form is positive
  definite, hence its determinant is nonzero, so
  $\mu_{\Y,\ell}$ is an isomorphism. The asserted kernel and image of $N_\ell$
  now follow from the factorization above, proving that $M_\bullet$ is its
  monodromy filtration. 
\end{proof}

\subsection{\texorpdfstring{The Weil--Deligne representation of $Y$}{The Weil--Deligne representation of Y}}

For the chosen embedding $\iota:\QQ_\ell\hookrightarrow\CC$, let $H^1_W(\Yb)$ and $H^1_W(\Delta)$ denote the complex Weil representations obtained from the residual $\Gamma_K$-actions on $H^1_\et(\Yb,\QQ_\ell)$ and $H^1(\Delta,\QQ_\ell)$, respectively, by the construction of Section~\ref{sec:WDdef}. Both have finite inertia image, so their monodromy operators vanish and they are ordinary Weil representations.

The corresponding decomposition of the $\ell$-adic Galois representation
in terms of the graph and normalization is given by
Dokchitser--Dokchitser--Morgan
\cite[Corollary 1.6]{DokchitserDokchitserMorgan21}.

\begin{cor}\label{cor:weight-monodromy}
  The $\ell$-adic representation $V_\ell$ is Frobenius semisimple, and there
  is a canonical isomorphism of Weil--Deligne representations
  \[
    \WD(V_\ell)
    \simeq
    H^1_W(\Yb)
    \oplus
    \bigl(H^1_W(\Delta)\otimes{\rm sp}_2\bigr).
  \]
\end{cor}

\begin{proof}
  By \eqref{eq:graded_pieces}, the three graded pieces of the monodromy
  filtration on $V_\ell$  are
  \[
    H^1(\Delta,\QQ_\ell),\qquad H^1_\et(\Yb,\QQ_\ell),\qquad
    H_1(\Delta,\QQ_\ell)(-1).
  \]
  Their complex realizations are semisimple and pure of weights $0$, $1$,
  and $2$, respectively. For the first and last piece this follows because the
  residual action factors through the finite automorphism group of $\Delta$. For the
  middle piece, a suitable positive power of Frobenius stabilizes every
  component of $\Yb$. The first \'etale cohomology of each component is
  dual to the rational Tate module of its Jacobian, on which Frobenius
  acts semisimply by \cite[\S~2, p.~138]{TateFiniteFields}.
  Purity follows from the Weil conjectures.
  Semisimplicity of that power implies semisimplicity of Frobenius itself.
  Theorem~\ref{thm:weight-monodromy} identifies $M_\bullet$ as the monodromy
  filtration and gives $N_\ell^2=0$. The result now follows from
  Lemma~\ref{lem:WD-splitting}\textup{(ii)}.
\end{proof}

\begin{cor}\label{cor:ell-independence}
  The isomorphism class of $\WD(V_\ell)$ is independent of the auxiliary
  prime $\ell$ and of the embedding
  $\iota:\QQ_\ell\hookrightarrow\CC$.
\end{cor}

\begin{proof}
  The graph action is integral and combinatorial, so $H^1_W(\Delta)$ is
  independent of $\ell$ and $\iota$, while ${\rm sp}_2$ is fixed over
  $\CC$. For $H^1_W(\Yb)$, the trace-formula method of
  \cite[\S\S~1.4--1.5]{WeilRep} associates to each positive-degree Weil
  element a finite-field form of the relevant components of $\Yb$ and
  determines its trace by point counts. These traces, and hence the
  semisimple Weil representation, are independent of $\ell$ and $\iota$.
  The conclusion follows from Corollary~\ref{cor:weight-monodromy}.
\end{proof}

\begin{rem} \label{rem:thicknesses}
  The node thicknesses enter the intrinsic monodromy operator and can affect
  the isomorphism class of the integral $\ZZ_\ell$-Galois representation.
  After tensoring with $\QQ_\ell$, the isomorphism class is determined by the
  residual action alone, by Corollary~\ref{cor:weight-monodromy}, and no longer
  records the thicknesses.
\end{rem}


\section{Computing the Weil--Deligne representation} \label{sec:computing_WD_representation}

The preceding results reduce the computation of the Weil--Deligne representation of $Y$ -- in principle -- to the determination of its semistable reduction and the residual action. In this section we assume that we are given a normal model $\Y$ of $Y$ and a finite Galois extension $L/K$ such that its normalized base change $\Y_L$ is semistable. We call $\Y$ a \emph{potentially semistable model} and say that $L/K$ \emph{resolves} it (Definition \ref{def:potentially_semistable_model}). We explain how to compute the Weil--Deligne representation from this input. The question of how to obtain the model $\Y$ and the extension $L/K$ is delegated to Section \ref{sec:covers_of_projective_line}.

The model is specified computationally by its component valuations.
We also assume that the residual action on the dual graph
has no edge inversions and that the outgoing branches for a Galois
invariant orientation are supplied as input; see
Assumption~\ref{ass:strictly_semistable_no_edge_inversion} and
Remark~\ref{rem:computational_input}.

Our approach extends the results of \cite{WeilRep} beyond the compact-type case, where the monodromy operator vanishes. In that paper, the Weil representation is recovered from an explicit description of the residual action on the normalization of the special fiber. For the superelliptic curves considered there, this description makes the examples accessible to direct calculation. An algorithmic implementation covering more general classes of examples, however, requires a more systematic computational approach.

In contrast to \cite{WeilRep}, we do not try to describe the residual action on the stable reduction explicitly. Instead, we use and extend the method of Dokchitser--Dokchitser in \cite{DokchitserDokchitser25}. Their method reconstructs the Galois representation of a curve from the semistable reduction over a finite list of auxiliary extensions $M/K$ which are ``unramified twists'' of the given resolving extension $L/K$.
We first determine the inertia types and their multiplicities from reductions
over fixed fields of cyclic subgroups of inertia; these reductions need not
be semistable. This determines which Frobenius traces are needed in the
second step. It can reduce the number of such traces, at the cost of
additional reduction computations in the first step.

Throughout, we systematically use the correspondence between normal integral models of curves and finite sets of valuations on the function field, pioneered by Julian Rüth in his thesis (\cite{RuthModels}) and implemented in our Sage toolbox~\cite{MCLF}. This allows us to reduce the algorithmic computation of the Weil--Deligne representation of $Y$ to computations involving only valuations on local fields and function fields, and to point counting on curves over finite fields.

\subsection{Models and valuations} \label{subsec:models_and_valuations}

We retain the notation for the ground field $K$ and its extensions from Section~\ref{sec:stable_reduction}. The following constructions apply to any smooth, projective, absolutely irreducible curve $X/K$; for the computation of the Weil--Deligne representation considered there, we apply them to $X=Y$.

\begin{defn}
   A {\em model} of $X$ is a flat, proper and normal $\OO_K$-scheme $\X$, together with an identification of its generic fiber with $X$. 
\end{defn}

Given a model $\X$ of $X$, its special fiber $\X_s$ is a projective curve over $\FF_K$. Let $\X_s^{\red}$ denote its reduced closed subscheme. By a \emph{component} of $\X$ we mean an irreducible component $Z\subset\X_s^{\red}$. This is an integral projective curve over $\FF_K$, not necessarily absolutely irreducible. 

Since $\X$ is a normal integral scheme of pure dimension $2$, $Z\subset\X$ is a Weil divisor and thus corresponds to a discrete valuation $v_Z$ on the function field $F_X$. Since $Z$ is contained in the special fiber $\X_s$, the restriction of $v_Z$ to $K$ is equivalent to the standard valuation $v_K$. We normalize $v_Z$ such that $v_Z|_K=v_K$. We write $\kappa(v)$ for the residue field of a valuation $v$, and identify $\kappa(v_Z)$ with the function field $F_Z$ of $Z$. Let $V(\X)$ denote the set of all valuations $v_Z$ corresponding to components of $\X$. 

A discrete valuation $v$ on $F_X$ is called \emph{of type II} if $v|_K = v_K$ and if its residue field is a finitely generated extension of $\FF_K$ of transcendence degree $1$. It is shown in \cite[Theorem 2.1]{MCLFbook} that the map
\[
    \X \mapsto V(\X)
\]
is a bijection between the set of isomorphism classes of models of $X$ over $\OO_K$ and finite nonempty sets of valuations on $F_X$ of type II. Given the set $V=V(\X)$, it is not obvious how to describe the corresponding model $\X$. We can, however, immediately recover the normalization of its reduced special fiber
\[
    \overline{X}_K :=(\X_s^{\red})^{\sim};
\] 
this is just the disjoint union of the smooth projective models of the residue fields of the valuations $v\in V$.
We let $\overline{X}_{K,v}$ denote the component of $\overline{X}_K$ corresponding to $v\in V(\X)$.

\begin{defn} \label{def:branch}
  A closed point $x\in\overline{X}_K$ is called a {\em branch} of $\X$. We write $B(\X)$ for the set of all branches and
  \[
      c:B(\X) \to V(\X)
  \]
  for the natural map, so that $x\in\overline{X}_{K,c(x)}$, for $x\in B(\X)$.
\end{defn}

A branch $x\in B(\X)$ corresponds to a discrete valuation $\bar{v}=\bar{v}_x$ on the function field $\kappa(v)$, where $v=c(x)$, which is trivial on $\FF_K$. So the pair $\tilde{v}_x:=(v,\bar{v})$ determines the branch $x$.

\subsection{Potentially semistable models} \label{subsec:potentially_semistable_models}

Let us now fix a model $\X$ of $X$ (over $K$). For any finite extension $L/K$, we let 
\[
    \X_L := (\X\otimes_{\OO_K}\OO_L)^{\sim}
\]
denote the normalization of its base change to $\OO_L$. This is a model of $X_L$ over $L$. In fact, it is the unique model of $X_L$ such that the tautological map $X_L\to X$ extends to a finite morphism $\X_L\to\X$. Moreover, the corresponding set of valuations $V(\X_L)$ is the set of all extensions of the valuations $v\in V(\X)$ from $F_X$ to $F_{X_L}=F_XL$.

For any finite extension $M/K$, write
\[
    \overline X_M=(\X_{M,s}^{\red})^{\sim}, \qquad
    \pi_M:\overline X_M\longrightarrow\overline X_K,
\]
for the normalized reduced special fiber and the map induced by normalized base change. The morphism $\pi_M$ can be computed from $V(\X)$ and $M/K$ by
extending the component valuations to $F_{X_M}$ and computing the
induced inclusions of residue fields. These inclusions determine the
maps between the corresponding smooth projective curves. 

\begin{prop} \label{prop:normalized_base_change}
  Assume that $L/K$ is a Galois extension, and put $\bar G:=\Gal(L/K)$.
  \begin{enumerate}[(i)]
    \item The tautological action of $\bar G$ on $X_L$ extends to an action of $\bar G$ on $\X_L$, and we have
    \[
        \X = \X_L/\bar G.
    \]
  \item The induced morphism
    \[
        \X_{L,s}^{\red}/\bar G \to \X_s^{\red}
    \]  
    is radicial\footnote{See \cite[\href{https://stacks.math.columbia.edu/tag/01S2}{Section 01S2}]{stacks-project} for the definition and basic properties of radicial morphisms.} and a homeomorphism of the underlying topological spaces.
  \end{enumerate}
\end{prop}

\begin{proof}
The first claim in (i) follows directly from the definition of $\X_L$ and the universal property of normalization (\cite[Exercise II.3.8]{Hartshorne}). We obtain a finite morphism $\X_L/\bar G\to\X$. It is birational by Galois theory and hence an isomorphism because $\X$ is normal. This proves (i).

By \cite[Corollary A.7.2.2]{KatzMazur}, formation of the quotient by $\bar G$
commutes with base change up to a universal homeomorphism. The same holds
for passage to the reduced subscheme: in characteristic $p$, every invariant
section of the reduction locally has a sufficiently large $p$-power which
lifts to an invariant section. Applying these observations to base change
from $\OO_K$ to $\FF_K$, and noting that
\[
    (\X_L\otimes_{\OO_K}\FF_K)^{\red}
    = \X_{L,s}^{\red},
\]
proves (ii).
\end{proof}

\begin{cor} \label{cor:normalized_base_change}
   Let $H\subset \bar G$ be a subgroup and $M:=L^H$ the corresponding subextension. Then we have a natural bijection
   \[
       V(\X_L)/H \iso V(\X_M).
   \]    
\end{cor}

\begin{proof}
It is clear by definition that $\X_L=(\X_M)_L$ and so $\X_M=\X_L/H$ by Part (i) of the proposition. So the fibers of $\X_L\to\X_M$ are precisely the $H$-orbits of points on $\X_L$. Since elements of $V(\X_L)$ and $V(\X_M)$ correspond to the 
points of $\X_L$ and $\X_M$ of codimension one which lie over the special point of $\Spec\OO_K$,
the claim follows.     
\end{proof}

\begin{defn} \label{def:potentially_semistable_model}
  A model $\X$ of $X$ is called \emph{potentially semistable} if there exists a finite separable extension $L/K$ such that the model $\X_L$ is semistable. We say that $L/K$ \emph{resolves} the model $\X$.
\end{defn}

\begin{rem} \label{rem:potentially_semistable_model}
  A model $\X$ is called \emph{permanent} if
  $\X\otimes_{\OO_K}\OO_L$ is normal for every finite extension $L/K$.
  Thus ordinary and normalized base change agree for permanent models.
  Every model with reduced special fiber is permanent
  \cite[Proposition 3.9]{MCLFbook}; in particular, semistable models
  are permanent. Since semistability is preserved by base change,
  any finite extension of a resolving field again resolves $\X$.
  Consequently, a potentially semistable model admits a finite Galois
  resolving extension, obtained by taking the Galois closure of a finite
  separable resolving extension.
  In particular, if $L/K$ resolves $\X$, then $\X_L$ is permanent.
\end{rem}

\begin{rem} \label{rem:unramified_base_change}
  Let $L/K$ be finite, and put $L^\nr=LK^\nr$. For every finite unramified
  extension $L'/L$, the morphism $\Spec\OO_{L'}\to\Spec\OO_L$ is \'etale,
  so base change preserves normality by
  \cite[\href{https://stacks.math.columbia.edu/tag/033C}{Tag 033C}]{stacks-project}.
  Thus normalized base change from $L$ to $L'$ agrees with ordinary base
  change. Passing to the limit, the same holds over $L^\nr$, and we may write
  \[
      \X_{L^\nr}:=\X_L\otimes_{\OO_L}\OO_{L^\nr}.
  \]
  Its special fiber is
  \[
      \X_{L^\nr,s}=\X_{L,s}\otimes_{\FF_L}k.
  \]
\end{rem}

\subsection{Inertia types and Frobenius traces} \label{subsec:types}

We recall the representation-theoretic reconstruction of
Dokchitser--Dokchitser \cite{DokchitserDokchitser25} and formulate it in terms of {\em inertia types} for the computations below. 

Let $L/K$ be a finite Galois extension, $\bar{G}:=\Gal(L/K)$, $G:=\Gal(L^\nr/K)$ and $I:=\Gal(L^\nr/K^\nr)$.
We identify $I$ with its image in $\bar G$, the inertia subgroup of $L/K$.
Let $W_{L/K}\subset G$ be the image of the Weil group $W_K$ under the natural quotient map $\Gamma_K\to G$, endowed with the quotient topology from $W_K$.
This topology is discrete, since the inertia subgroup $I$ is finite and open.
We choose an arithmetic $\FF_K$-Frobenius element $\phi\in W_{L/K}$. Then $W_{L/K}=I\rtimes\langle\phi\rangle$ and $W_{L/K}/I\cong\ZZ$.

In the following, \emph{representations} are always finite-dimensional complex representations. If $\rho$ is such a representation, $V_\rho$ denotes its underlying vector space. The character of a representation $\rho$ is the function $g\mapsto\Tr\rho(g)$. As usual, we also call a one-dimensional representation a character. Every representation of $W_{L/K}$ is automatically continuous because $W_{L/K}$ is discrete; it thus pulls back to a Weil representation of $W_K$. 

Write $\Frob_L$ for the unique lift to $\Gal(L^\nr/L)$ of the
arithmetic Frobenius of $\FF_L$. For an unramified representation,
its value at $\Frob_K^r$ means its value at $\phi^r$.
Note that the natural map $W_{L/K}\to\bar{G}$ has kernel
\[
    \ker(W_{L/K}\to\bar{G})=\langle\Frob_L\rangle,
\]
and $\Frob_L$ is central in $W_{L/K}$.

\begin{lem} \label{lem:types1}
  Let $\rho$ be an irreducible representation of $W_{L/K}$. Then 
  \[
      \rho\cong \rho_0\otimes \psi,
  \]
  where $\rho_0$ is an irreducible representation of $\bar{G}$ and $\psi:W_{L/K}/I\to\CC^\times$ is an unramified character. 
\end{lem}

\begin{proof}
Since $\Frob_L$ is central and $\rho$ is irreducible, $\lambda:=\rho(\Frob_L)\in\CC^\times$ is a scalar. Let $\psi$ be the unramified character of $W_{L/K}$ determined by
\[
   \psi(\phi) :=\lambda^{1/f(L/K)},
\]
for some choice of $\lambda^{1/f(L/K)}$. Since $\Frob_L$ and $\phi^{f(L/K)}$ have the same image in $W_{L/K}/I$, we have $\psi(\Frob_L)=\lambda$, and so
\[
   \rho_0:=\rho\otimes\psi^{-1}
\]
factors through $\bar{G}$.
\end{proof}

\begin{defn} \label{def:types}
  An \emph{inertia type} is the Frobenius orbit of (the isomorphism class of) an irreducible representation $\theta$ of $I$,
  \[
      [\theta] := \{\theta,\theta^\phi,\ldots,\theta^{\phi^{m-1}}\}.
  \]
  Here $m:=\abs{[\theta]}$ is the \emph{length} of the inertia type. Since $\phi^{f(L/K)}$ acts on $I$ by an inner automorphism, $m$ divides $f(L/K)$. 

  A $W_{L/K}$-representation $\rho$ is called \emph{of inertia type $[\theta]$} if every irreducible constituent of $\rho|_I$ belongs to the Frobenius orbit $[\theta]$. 
\end{defn}

\begin{lem} \label{lem:types2}
  Let $\theta$ be an irreducible representation of $I$ and 
  \[
      H_\theta := \{ g\in W_{L/K} \mid \theta^g\cong \theta \}.
  \]
  \begin{enumerate}[(i)]
  \item There exists an irreducible representation $\tilde{\theta}$ of $H_\theta$ with $\tilde{\theta}|_I=\theta$.
  \item The $W_{L/K}$-representation
    \[
      \rho:= \Ind_{H_\theta}^{W_{L/K}}\tilde{\theta}
    \]
    is irreducible and of inertia type $[\theta]$. 
  \item If $\rho'$ is any irreducible $W_{L/K}$-representation of inertia type $[\theta]$, then there exists an unramified character $\psi$ such that
    \[
        \rho' \cong \rho\otimes\psi.
    \]
  \end{enumerate}
\end{lem}

\begin{proof}
By definition, $I\subset H_\theta \subset W_{L/K}$; by the orbit-stabilizer theorem, $W_{L/K}/H_\theta\cong\ZZ/m\ZZ$, where $m$ is the length of the inertia type $[\theta]$. It follows that $H_\theta=\langle I,\phi^m\rangle$. As $\theta^{\phi^m}\cong\theta$, there exists an element $A\in\GL(V_\theta)$ such that
\[
    \theta(\phi^m g \phi^{-m}) = A\cdot\theta(g)A^{-1},
\]    
for all $g\in I$. We define an extension $\tilde{\theta}$ of $\theta$ to $H_\theta$ by setting
\[
   \tilde{\theta}(g\phi^{km}) := \theta(g)\cdot A^k, 
\]
for $g\in I$ and $k\in\ZZ$. This proves (i).

Set $\rho=\Ind_{H_\theta}^{W_{L/K}}\tilde{\theta}$. By construction we have 
\[
    \rho|_I \cong \theta\oplus\theta^\phi\oplus \ldots\oplus \theta^{\phi^{m-1}},
\]
so $\rho$ is of inertia type $[\theta]$. Since $I$ is finite and these summands are pairwise nonisomorphic, every $I$-invariant subspace is a sum of some of them.
Frobenius permutes the summands transitively, so every nonzero $W_{L/K}$-invariant subspace is the whole space. Thus $\rho$ is irreducible, proving (ii).

Let $\rho'$ be an irreducible representation of inertia type $[\theta]$. The nonzero space
\[
    M := \Hom_I(V_{\tilde{\theta}},V_{\rho'})
\]
has a natural $H_\theta$-action given by
\[
    h\cdot f := \rho'(h)\circ f\circ\tilde{\theta}(h^{-1}).
\]
Since $I$ acts trivially on $M$, this action factors through $H_\theta/I\cong\langle\phi^m\rangle\cong\ZZ$. Thus $M$ contains a one-dimensional subrepresentation $\chi$. Choosing an $m$-th root of $\chi(\phi^m)$ as the value $\psi(\phi)$ extends $\chi$ to an unramified character $\psi$ of $W_{L/K}$. The corresponding subspace in $M$ gives a nonzero $H_\theta$-equivariant map
\[
    \tilde{\theta}\otimes\psi|_{H_\theta}\longrightarrow\rho'|_{H_\theta}.
\]
By Frobenius reciprocity, this yields a nonzero $W_{L/K}$-equivariant map
\[
    \rho\otimes\psi
    =\bigl(\Ind_{H_\theta}^{W_{L/K}}\tilde{\theta}\bigr)\otimes\psi
    \longrightarrow\rho'.
\]
Both representations are irreducible, so this map is an isomorphism. Hence $\rho'\cong\rho\otimes\psi$, proving (iii).
\end{proof}

\begin{prop} \label{prop:types}
\begin{enumerate}[(i)]
\item Every $W_{L/K}$-representation has a canonical decomposition
\[
   \rho = \bigoplus_{[\theta]}\; \rho_{[\theta]}
\]    
where each subrepresentation $\rho_{[\theta]}$ is of inertia type $[\theta]$. 
\item Let $\rho$ be semisimple and of inertia type $[\theta]$. Then 
\[
    \rho \cong \rho_0\otimes\Psi,
\] 
where $\rho_0$ is an irreducible representation of inertia type $[\theta]$ factoring through $\bar{G}$ and $\Psi$ is a semisimple unramified representation. 
\item 
  Let $\rho_0$ be an irreducible representation of $\bar{G}$ of inertia type $[\theta]$ and $\eta:\bar{G}/I\to\CC^\times$ an irreducible character. Let $m$ denote the length of $[\theta]$. Then 
  \[
    \rho_0\otimes\eta \cong\rho_0 \quad\Leftrightarrow\quad \eta^m=1.
  \]
  Moreover, there are exactly $m$ distinct characters $\eta$ with this property. 
\end{enumerate}    
\end{prop}

\begin{proof}
Let $\rho$ be a $W_{L/K}$-representation. Then we have a canonical $I$-equivariant decomposition 
\[
   \rho|_I = \bigoplus_{[\theta]}\; V_{[\theta]},
\]
where $V_{[\theta]}$ is the sum of all $\theta^{\phi^i}$-isotypical components, for $i=0,\ldots,m-1$. But this decomposition is also $\phi$-invariant, proving (i).

By combining Lemma \ref{lem:types2} (ii) with Lemma \ref{lem:types1} we see that there exists an irreducible representation $\rho_0$ of inertia type $[\theta]$ factoring through $\bar{G}$. Let $\rho$ be a semisimple representation of $W_{L/K}$ of inertia type $[\theta]$, with decomposition into irreducible representations,
\[
   \rho=\rho_1\oplus\ldots\oplus\rho_N.
\]
By Lemma \ref{lem:types2} (iii), there exist unramified characters $\psi_i$ such that $\rho_i\cong\rho_0\otimes\psi_i$, for $i=1,\ldots,N$. Then
\[
   \rho \cong\rho_0\otimes\underbrace{(\psi_1\oplus\ldots\oplus\psi_N)}_{=:\Psi},
\]
proving (ii).

Let $\Xi:=\widehat{(\bar{G}/I)}$ be the group of characters of $\bar{G}/I$. Then
\begin{equation} \label{eq:types_prop1}
    \Ind_I^{\bar{G}} (1_I) \cong \bigoplus_{\psi\in\Xi}\psi.
\end{equation}
The tensor identity applied to \eqref{eq:types_prop1} yields
\begin{equation} \label{eq:types_prop2}
  \bigoplus_{\psi\in\Xi} \rho_0\otimes\psi \cong 
    \rho_0\otimes\Ind_I^{\bar{G}}(1_I) \cong \Ind_I^{\bar{G}}(\rho_0|_I).
\end{equation}
Therefore, by Frobenius reciprocity, the order of the subgroup of $\Xi$ consisting of elements $\psi$ with $\rho_0\otimes\psi\cong\rho_0$ is equal to 
\[
  \sum_{\psi\in\Xi} \langle \rho_0\otimes\psi,\rho_0\rangle_{\bar{G}} 
   = \langle \Ind_I^{\bar{G}}(\rho_0|_I), \rho_0\rangle_{\bar{G}} 
   =\langle \rho_0|_I,\rho_0|_I\rangle_I = m.
\]
Since $\Xi$ is a finite cyclic group, (iii) follows. 
\end{proof}

By Proposition~\ref{prop:types}, every semisimple representation has an
\emph{inertia type decomposition}
\[
    \rho\cong\bigoplus_{i=1}^n\rho_i\otimes\Psi_i.
\]
Here $[\theta_1],\ldots,[\theta_n]$ are the distinct inertia types,
$\rho_i$ is an irreducible representation factoring through $\bar G$
of type $[\theta_i]$, of length $m_i$, and $\Psi_i$ is
semisimple and unramified. Put $N_i:=\dim\Psi_i$, allowing $N_i=0$. Then the following inversion formula from 
\cite[Theorem~1.1(ii)]{DokchitserDokchitser25} recovers the traces of the unramified factors at powers of $\phi^{m_i}$. Corollary \ref{cor:finite_trace_reconstruction} explains how finitely many traces $\Tr\rho(g)$, with $g\in W_{L/K}$, determine $\rho$ up to isomorphism.

\begin{lem} \label{lem:reconstruct_Psi}
  Let $\rho$ be a semisimple representation of $W_{L/K}$, with inertia type decomposition
  \[
     \rho \cong \bigoplus_j \rho_j\otimes\Psi_j.
  \]  
  Then for $i=1,\ldots,n$ and every multiple $r=dm_i$ of $m_i$ we have
  \[
    \Tr\Psi_i(\Frob_K^r)  = \frac{1}{m_i\abs{I}}\sum_{g\in\phi^r I} \overline{\Tr\rho_i(g)}\Tr\rho(g).
  \]
\end{lem}

\begin{proof}    
Fix $i\in\{1,\ldots,n\}$ and $r\in\ZZ$ and set
\[
    \Pi_{i,r}(\rho) := \frac{1}{m_i\abs{I}}\sum_{g\in\phi^rI} \overline{\Tr\rho_i(g)}\Tr\rho(g).
\]  
The claim of the lemma is that 
\begin{equation} \label{eq:inversion_formula1}
  \Pi_{i,r}(\rho) = \Tr\Psi_i(\Frob_K^r) \quad \text{if $m_i\mid r$.}
\end{equation}
But $\Pi_{i,r}$ is additive, so it suffices to prove \eqref{eq:inversion_formula1} for irreducible representations $\rho$. These are of the form $\rho=\rho_j\otimes\psi_j$ for some $j$ and where $\psi_j$ is an unramified character. In other words, we have to show that
\begin{equation} \label{eq:inversion_formula2}
  \Pi_{i,r}(\rho_j\otimes\psi_j) = \begin{cases}
     \psi_j(\Frob_K^r), & j=i,\,m_i\mid r, \\
     0, & j\neq i.
  \end{cases}
\end{equation}
By the definition of $\Pi_{i,r}$, the validity of \eqref{eq:inversion_formula2} is unchanged by twisting $\rho=\rho_j\otimes\psi_j$ by an unramified character. We may therefore assume that $\psi_j=1$. 

Let $\Xi$ denote the character group of $\bar{G}/I$.
Using the orthogonality relation for $\Xi$ and for $\bar{G}$ we see that
\begin{equation}
\begin{split}
   \Pi_{i,r}(\rho_j) & =  
   \frac{1}{m_i\abs{I}}\sum_{g\in\bar{G}} \frac{1}{\abs{\bar{G}/I}} \sum_{\eta\in\Xi} \overline{\eta(\phi^r)}\eta(g)\overline{\Tr\rho_i(g)}\Tr\rho_j(g) \\
   &=  \frac{1}{m_i\abs{\bar{G}}} \sum_{\eta\in\Xi} \overline{\eta(\phi^r)} \sum_{g\in\bar{G}}\overline{\Tr\rho_i(g)}\Tr(\rho_j\otimes\eta)(g) \\
   &= \frac{1}{m_i} \sum_{\rho_j\otimes\eta\cong\rho_i} \overline{\eta(\phi^r)}.
\end{split}
\end{equation}
If $j\neq i$ then the last sum is empty and hence $\Pi_{i,r}(\rho_j)=0$. We may therefore assume $i=j$ and $m_i\mid r$. By Proposition \ref{prop:types} (iii), $\rho_i\otimes\eta\cong\rho_i$ holds if and only if $\eta$ lies in the unique cyclic subgroup of $\Xi$ of order $m_i$; moreover, for $\eta$ in this subgroup we have $\eta(\phi^r)=1$ because $m_i\mid r$. This proves $\Pi_{i,r}(\rho_i)=1$ for $m_i\mid r$ and completes the proof of the lemma.  
\end{proof}

\begin{cor} \label{cor:finite_trace_reconstruction}
Let $\rho$ be semisimple, with the inertia type decomposition above.
Then $\rho$ is determined up to isomorphism by
\[
    \Tr\rho(h),\quad h\in I,
\]
and, for each occurring inertia type $[\theta_i]$, by
\[
    \Tr\rho(\phi^{dm_i}h),\quad h\in I,\quad 1\leq d\leq N_i.
\]
\end{cor}

\begin{proof}
The inertia character determines the occurring types and $N_i$, the
multiplicity of any representative of $[\theta_i]$ in $\rho|_I$.
Lemma~\ref{lem:reconstruct_Psi} gives the first $N_i$ power sums of
$\Psi_i(\phi^{m_i})$. Newton's identities recover its characteristic
polynomial and hence its eigenvalues with multiplicities. Choosing
$m_i$-th roots gives $\Psi_i(\phi)$; this choice is not canonical.
Different choices twist its one-dimensional constituents by unramified
characters of order dividing $m_i$. Since $m_i\mid f(L/K)$, these
characters factor through $\bar G/I$, and Proposition~\ref{prop:types}(iii)
shows that $\rho_i\otimes\Psi_i$, and hence $\rho$, is independent of
these choices up to isomorphism.
\end{proof}

\subsection{Computing the Weil representations}
\label{subsec:computing_Weil_representations}
\label{subsec:graph_action}\label{subsec:weight_one}

Let us now fix a smooth, projective and absolutely irreducible curve $Y$ over $K$, a potentially semistable model $\Y$ of $Y$ and a finite Galois extension $L/K$ which resolves $\Y$. Our goal is to compute, given the above input, the Weil--Deligne representation associated to $Y/K$.

For a semistable model $\X$, we write $\Delta(\X)$ for the dual graph
of the geometric special fiber $\X_s\otimes_{\FF_K}k$, as in Section \ref{sec:stable_reduction}. We use the notation $G=\Gal(L^\nr/K)$, $\bar G=\Gal(L/K)$, $I\lhd G$, and $W_{L/K}\subset G$
from \S\ref{subsec:types}, and put
\[
    \Yb:=\Yb_{L^\nr}=\Yb_L\otimes_{\FF_L}k,\qquad
    \Delta:=\Delta(\Y_L),\qquad
    W_0:=H^1_W(\Delta),\quad W_1:=H^1_W(\Yb).
\]
The residual semilinear action of $G$ on $\Delta$ and on $\Yb$ gives $W_0$ and $W_1$ the structure of Weil representations, see Section~\ref{sec:stable_reduction}. Both are semisimple by the proof of Corollary~\ref{cor:weight-monodromy}. Note that $W_0$ is an Artin representation. However, it may not factor through $\bar G$, because the geometric components and branches need not all be defined over $\FF_L$. 

By Corollary \ref{cor:weight-monodromy}, the Weil--Deligne representation of the curve $Y$ is determined by the two Weil representations $W_0,W_1$. In this section we show that we can compute $W_0,W_1$ and thus the Weil--Deligne representation from the semistable reduction of $Y$. 

The following assumption on $\Y$ and $L/K$ is made to simplify our algorithm. 

\begin{assumption} \label{ass:strictly_semistable_no_edge_inversion}
The residual action on $\Delta$ has no edge inversion, i.e.\ an element of $G$ fixing an edge also fixes its two branches.    
\end{assumption}

Note that this condition only depends on the model $\Y$ and not on the resolving extension $L/K$. We will see in Section \ref{sec:covers_of_projective_line} how we can guarantee this assumption to hold, for a large class of curves $Y$ and a suitable choice of $\Y$.

\bigskip
Assumption \ref{ass:strictly_semistable_no_edge_inversion} lets us choose a $G$-invariant orientation on $\Delta$. So if $V$ and $E$ are the vertices and edges of $\Delta$, the outgoing geometric branches $B^+\subset\Yb(k)$ give a $G$-equivariant bijection $E\iso B^+$. For any finite subextension $M/K$ of $L^\nr/K$ we let $B_M^+\subset B(\Y_M)$ be the image of $B^+$ under the map $\Yb(k)=B(\Y_{L^\nr})\to B(\Y_M)$ induced by the morphism $\Y_{L^\nr}\to\Y_M$. Note that $B_M^+$ is a finite set of closed points on the curve $\Yb_M$. Each of these points is represented by a pair $(v,\bar{v})$, where $v\in V(\Y_M)$ and $\bar{v}$ is a discrete valuation on $\kappa(v)$, the residue field of $v$. Note also that 
\[
    B_M^+ = \pi_M^{-1}(B_K^+).
\]

\begin{rem} \label{rem:computational_input}
  From a computational point of view, all we need to know about the curve $Y$ and the model $\Y$ is:
  \begin{itemize}
  \item the function field $F_Y$ of $Y$,
  \item the set $V(\Y)$ of valuations of type II associated to $\Y$ (see \S \ref{subsec:models_and_valuations}),
  \item the set $B_K^+\subset\Yb_K$.
  \end{itemize}
  Given any finite subextension $M/K$ of $L^\nr/K$ we can then compute the sets $V(\Y_M)$ and $B_M^+$ simply by computing extensions of discrete valuations to finite field extensions. Indeed, $V(\Y_M)$ is the set of extensions of each element $v\in V(\Y)$ to the field $F_{Y_M}=F_Y\cdot M$. Moreover, $B_M^+$ is the set of pairs $(w,\bar{w})$, where $(v,\bar{v})\in B_K^+$, $w\in V(\Y_M)$ is an extension of $v$ and $\bar{w}$ is an extension of $\bar{v}$ to the extension of residue fields $\kappa(w)/\kappa(v)$. 
\end{rem}

Our algorithm for computing the Weil--Deligne representation of $Y$ is based on the following proposition, and its proof.

\begin{prop} \label{prop:compute_Weil_representations}
  There is a finite set of finite subextensions $M/K$ of $L^\nr/K$ such that the Weil representations $W_0,W_1$ are determined by, and can be effectively computed from the morphisms of curves
  \[
     \pi_M:\Yb_M\to\Yb_K,
  \]   
  defined in \S \ref{subsec:potentially_semistable_models}, together with the subset $B_K^+\subset\Yb_K$.
  More precisely, it suffices to compute, for each extension $M/K$ in our list,
  \begin{itemize}
  \item the set $V(\Y_M)$ of type II valuations defining the model $\Y_M$, and
  \item the set $B_M^+=\pi_M^{-1}(B_K^+)$.
  \end{itemize}
  See Remark \ref{rem:computational_input}.
\end{prop}

The proof of Proposition \ref{prop:compute_Weil_representations} will occupy most of the rest of this section. We start with the setup that works for both $W_0$ and $W_1$.

Let $[\theta_1],\ldots,[\theta_n]$ be the distinct inertia types of $W_{L/K}$ (Definition \ref{def:types}). For each $i$, choose, once and for all, an irreducible representation $\rho_i$ of $\bar{G}$ of type $[\theta_i]$ (Lemmas \ref{lem:types2} (ii) and \ref{lem:types1}). Let $m_i:=\abs{[\theta_i]}$ be the length of the $i$th inertia type. Let $\rho$ denote one of the representations $W_0,W_1$. Then by Proposition \ref{prop:types}, $\rho$ has a decomposition of the form
\[
   \rho\cong \bigoplus_{i=1}^n \rho_i\otimes\Psi_i,
\]
where $\Psi_i$ is a semisimple and unramified representation of $W_{L/K}$.  Set $N_i:=\dim\Psi_i$. Our strategy for computing $\rho$ consists of two steps:
\begin{itemize}
\item compute the restriction $\rho|_I$ and hence the dimensions $N_1,\ldots,N_n$,
\item compute the representations $\Psi_1,\ldots,\Psi_n$, using Lemma \ref{lem:reconstruct_Psi}.
\end{itemize} 
By Corollary \ref{cor:finite_trace_reconstruction}, the first step requires the traces at elements of $I$, up to conjugation. Once the multiplicities $N_i$ are known, the second step requires only the traces at $\phi^{dm_i}h$, where $h\in I$ and $1\leq d\leq N_i$. We use the same construction of auxiliary fields for both representations; only the computations of the actual traces differ.

\bigskip
We first apply this strategy to the representation $W_0=H^1_W(\Delta)$. Let $V$ denote the vertices of $\Delta$ and $E$ its edges. These are finite sets with a continuous action of $G$. The next two lemmas show that we can compute the trace $\Tr(g|W_0)$ of an element $g\in G$ by counting the orbits of powers of $g$ on $V$ and $E$.

\begin{lem} \label{lem:graph_character}
  Under Assumption~\ref{ass:strictly_semistable_no_edge_inversion}, we have
  \begin{equation} \label{eq:graph_character2}
     \Tr(g|W_0) = \abs{E^g} -\abs{V^g} + 1,
  \end{equation}
  for all $g\in G$. 
\end{lem}

\begin{proof}
Since $\Delta$ is connected, its cochain complex gives an exact sequence
\begin{equation} \label{eq:graph_character3}
    0\longrightarrow\QQ\longrightarrow\QQ^V
    \xrightarrow{d}\QQ^E\longrightarrow H^1(\Delta,\QQ)
    \longrightarrow0,
\end{equation}
where $d f(e)=f(t(e))-f(s(e))$. It follows from Assumption \ref{ass:strictly_semistable_no_edge_inversion} that this sequence is $G$-equivariant. After extension of scalars to $\CC$, the last term realizes $W_0$. So \eqref{eq:graph_character3} gives the following identity of (virtual) characters:
\begin{equation} \label{eq:graph_character1}
      W_0 = [E]_G - [V]_G + 1_G.
  \end{equation}
Here $[V]_G:=\CC^V$ and $[E]_G:=\CC^E$ denote the induced permutation representations of $G$. \eqref{eq:graph_character2} follows immediately.
\end{proof}

The next lemma shows that we can replace the number of fixed points of an element $g\in G$ in \eqref{eq:graph_character2} by the number of orbits of the powers of $g$.  

\begin{lem} \label{lem:orbit_count}
  Let $A$ be a finite set with an action of a finite cyclic group $H=\langle g\rangle$ of order $n$. Then 
  \begin{equation}
     \abs{A^g} = \frac{1}{\varphi(n)} \sum_{d\mid n} \mu(n/d)\,d\,\abs{A/H_d}.
  \end{equation}     
  Here $\varphi$ and $\mu$ are Euler's totient function and the M\"obius function and $H_d=\langle g^{n/d}\rangle$ is the unique cyclic subgroup of $H$ of order $d$. 
\end{lem}

\begin{proof}
Combine Burnside's counting theorem with the M\"obius inversion formula.     
\end{proof}

Finally, we have to relate the orbits of an element $g\in G$ on $V$ and $E$ with the curve $\Yb_M$ associated to a finite extension $M/K$. Let $H\subset G$ be open, and put $M=(L^\nr)^H$, $J=H\cap I$, $r=f(M/K)>0$, and $q=\abs{\FF_K}$. Choose $g\in H\cap W_{L/K}$ inducing the arithmetic Frobenius on $\FF_M=\FF_{q^r}$; then $H=\overline{\langle J,g\rangle}$.

\begin{lem} \label{lem:branch_orbits}
 For any open subgroup $H\subset G$ and $M:=(L^\nr)^H$, there are natural bijections
\[
    V/H\iso V(\Y_M),\qquad
    E/H\iso B_M^+.
\]
Moreover, put $J:=H\cap I$. The geometric components of $\Yb_M$ and
the geometric points above $B_M^+$ are naturally identified with
\[
    V/J,\qquad E/J,
\]
respectively. These identifications are equivariant for the action of $H/J$.
\end{lem}

\begin{proof}
Choose a finite unramified extension $N/L$ inside $L^\nr$, Galois over
$K$, containing $M$, and over whose residue field all geometric
components and branches in $B^+$ are defined. Then $V=V(\Y_N)$
and $B^+=B_N^+$, and the $H$-actions factor through $\Gal(N/M)$.
Corollary~\ref{cor:normalized_base_change}, applied to $N/M$, gives
$V/H\cong V(\Y_M)$. Put $Q=\Gal(N/M)$. The curve $\Yb_N/Q$ is
normal and finite birational over $\Y_{N,s}^{\red}/Q$, hence is its
normalization. Proposition~\ref{prop:normalized_base_change} (ii) therefore
gives a finite map
\[
    \Yb_N/Q\longrightarrow\Yb_M
\]
which is bijective on components and induces purely inseparable extensions
of their function fields. Since both curves are normal, this map is a
universal homeomorphism. Thus the fibers of
$\Yb_N\to\Yb_M$ on closed points are precisely the $\Gal(N/M)$-orbits.
Restricting to $B_N^+$ and using $E\cong B^+$ gives $E/H\cong B_M^+$.

After geometric base change and normalization, the same quotient
construction gives an $H/J$-equivariant universal homeomorphism
\[
    \Yb/J\longrightarrow(\Yb_M)_k.
\]
This gives the asserted identifications of geometric components and branch
points.
\end{proof}

We can now complete the proof of Proposition \ref{prop:compute_Weil_representations}
for $W_0$, following the two steps described above. First, let $g$ run
through representatives of the conjugacy classes in $I$, and put
\[
    H=\overline{\langle g,\Frob_L\rangle},\qquad
    M=(L^\nr)^H=L^{\langle g\rangle}.
\]
Here $J=H\cap I=\langle g\rangle$. By Lemma~\ref{lem:branch_orbits},
the geometric components of $\Yb_M$ and the geometric points above
$B_M^+$ identify with $V/\langle g\rangle$ and $E/\langle g\rangle$,
respectively. Their numbers are the sums of the degrees over $\FF_M$
of the constant fields of the components and of the residue fields of the points in $B_M^+$. Thus these degrees give the orbit counts for $g$ and, as $g$ varies, for all its powers. Lemmas \ref{lem:orbit_count} and \ref{lem:graph_character} determine $\Tr(g|W_0)$, hence $W_0|_I$ and the dimensions $N_i$.

For the second step, Corollary \ref{cor:finite_trace_reconstruction}
requires only the traces at $g=\phi^{dm_i}h$, with $h\in I$ and
$1\leq d\leq N_i$. Put
\[
    H=\overline{\langle g\rangle},\qquad M=(L^\nr)^H.
\]
Put $r=dm_i$. The composite $\widehat\ZZ\to H\to G/I\cong\widehat\ZZ$
sending $1$ to $g$ is multiplication by $r$, hence injective. Thus
$H\cap I=1$, and $H$ is open since its image has index $r$ and $I$ is
finite. In particular, $g$ induces the arithmetic Frobenius of $\FF_M$.
Thus $M^\nr=L^\nr$. The auxiliary fields $M$ therefore give arithmetic
forms of the same geometric semistable reduction, with Frobenius action
prescribed by $g$. This is the ``unramified twisting'' underlying the
method of Dokchitser--Dokchitser. In our formulation, these arithmetic
reductions are computed by extending the valuations defining $\Y$ and
taking their residue fields.

Hence $\abs{V^g}$ is the number of components of $\Yb_M$ with constant field $\FF_M$, and $\abs{E^g}$ is the number of $\FF_M$-rational points in $B_M^+$. Lemma \ref{lem:graph_character} gives the required trace directly. Thus the second step needs at most $\abs{I}\sum_i N_i$ fields $M$, and Corollary \ref{cor:finite_trace_reconstruction} determines $W_0$.

\bigskip
Let us now consider the Weil representation $W_1$. For a smooth projective curve $C/\FF_q$ over a finite field $\FF_q$, not necessarily connected or geometrically connected, put
\[
    g(C):=\frac12\dim_{\QQ_\ell}H^1_\et(C_k,\QQ_\ell),\qquad
    c_a(C):=\abs{\pi_0(C_k)^{\Frob_q^a}}\quad(a\geq1).
\]
Thus $g(C)$ is the sum of the genera of the geometric connected components. Since $C_k$ is smooth, its connected and irreducible components coincide; $c_a(C)$ is equivalently the number of irreducible components of $C_{\FF_{q^a}}$ which are absolutely irreducible over $\FF_{q^a}$.  In our setting the function fields of the irreducible components of $C$ are explicitly given as residue fields of component valuations.  From these one can determine their constant fields and genera and perform point counts over finite extensions of $\FF_q$.  Hence the quantities $g(C)$, $c_a(C)$, and $\lvert C(\FF_{q^a})\rvert$ occurring below can be computed effectively.

\begin{lem} \label{lem:weight-one1}
For any open $H\subset G$, with $M=(L^\nr)^H$ and $J=H\cap I$,
\[
    \dim W_1^J=2g(\Yb_M).
\]
\end{lem}

\begin{proof}
The proof of Lemma~\ref{lem:branch_orbits} gives an $H/J$-equivariant
universal homeomorphism
$\Yb/J\to(\Yb_M)_k$. Invariance
of \'etale cohomology under universal homeomorphisms
\cite[\href{https://stacks.math.columbia.edu/tag/04DY}{Section 04DY}]{stacks-project}
gives, using quotient cohomology with rational coefficients
(\cite[Theorem~3.1(2),(3)]{DokchitserDokchitserQuotients18},
applied to the component stabilizers),
\[
    H^1_\et((\Yb_M)_k,\QQ_\ell)
    \cong H^1_\et(\Yb/J,\QQ_\ell)
    \cong H^1_\et(\Yb,\QQ_\ell)^J.
\]
These isomorphisms respect the $H/J$-action. Extension of coefficients
to $\CC$ and taking dimensions prove the assertion, without requiring
$J=1$ or semistability of $\Y_M$.
\end{proof}

\begin{lem} \label{lem:weight-one2}
Let $H\subset G$ be open, $M=(L^\nr)^H$, $J=H\cap I$, and
$r=f(M/K)$. Choose $g\in H\cap W_{L/K}$ inducing the arithmetic
Frobenius of $\FF_M$, so that $H=\overline{\langle J,g\rangle}$.
Then, for $a\geq1$,
\[
    \Tr(g^{-a}\mid W_1^J)
    =(1+q^{ra})c_a(\Yb_M)-|\Yb_M(\FF_{q^{ra}})|.
\]
Equivalently,
\[
    \Tr(g^a\mid W_1^J)
    =(1+q^{-ra})c_a(\Yb_M)-q^{-ra}|\Yb_M(\FF_{q^{ra}})|.
\]
\end{lem}

\begin{proof}
Under the equivariant comparison in the preceding proof, $g$ acts as
arithmetic Frobenius of $\FF_M$, so $g^{-1}$ acts as geometric Frobenius.
The Grothendieck--Lefschetz trace formula
\cite[Proposition 27.3]{MilneLEC} gives the first identity: the $H^0$
trace is $c_a(\Yb_M)$, and the $H^2$ trace is $q^{ra}c_a(\Yb_M)$.
By Poincar\'e duality on the smooth projective curve $(\Yb_M)_k$
(\cite[Theorem 24.1]{MilneLEC}),
\[
    \Tr(g^a\mid W_1^J)=q^{-ra}\Tr(g^{-a}\mid W_1^J),
\]
which proves the second identity.
\end{proof}

\begin{lem} \label{lem:rational_character}
  Let $W$ be a complex representation of a finite group $H$. Assume the character values $\Tr(g|W)$, $g\in H$, are rational numbers. Then for an element $g\in H$ of order $n$,
  \[
     \Tr(g|W) = \frac{1}{\varphi(n)}\sum_{d\mid n} \mu(n/d)d \dim W^{\langle g^{n/d} \rangle}.
  \]   
\end{lem}

\begin{proof}
For each element of order $d$ in the cyclic group $C:=\langle g\rangle$, its trace $t_d$ depends only on $d$: the trace values at generators of the subgroup of order $d$ are Galois conjugate and rational by assumption. Averaging gives
\[
    \dim W^C = \langle W, 1_C\rangle_C=\frac{1}{n} \sum_{d\mid n}\varphi(d)t_d.
\]
The claim follows now from the M\"obius inversion formula.
\end{proof}

We now complete the proof of Proposition \ref{prop:compute_Weil_representations}
for $W_1$. For the first step, use the same fields $M=L^{\langle g\rangle}$,
with $g\in I$ up to conjugation. Lemma \ref{lem:weight-one1} gives
$\dim W_1^{\langle g\rangle}=2g(\Yb_M)$, so genus computations replace
the orbit counts used for $W_0$. The inertia character of $W_1$ is
rational-valued, since inertia acts by geometric automorphisms on
$\Yb$ (\cite[Corollary V.2.8]{MilneEC}). Lemma
\ref{lem:rational_character} therefore recovers this character and
hence the dimensions $N_i$.

For the second step, take $g=\phi^{dm_i}h$ and
$M=(L^\nr)^{\overline{\langle g\rangle}}$ as before. Here $J=1$, and Lemma \ref{lem:weight-one2}, with $a=1$, computes the required arithmetic Frobenius trace from $c_1(\Yb_M)$ and $\abs{\Yb_M(\FF_M)}$. Corollary \ref{cor:finite_trace_reconstruction} now determines $W_1$, with the same bound $\abs{I}\sum_i N_i$ for the second step. As before, unramified extensions require only finite-field computations.

This completes the proof of Proposition \ref{prop:compute_Weil_representations} for both $W_0$ and $W_1$, and hence allows us to compute the Weil--Deligne
representation of $Y$ by Corollary \ref{cor:weight-monodromy}.\qed

\begin{rem} \label{rem:auxiliary_fields}
The extensions $M/K$ used in the second step, which need not be subfields of $L$, can nevertheless be constructed in finite unramified extensions of $L$. Let $g=\phi^{dm_i}h$, put $r=dm_i$ and $H=\overline{\langle g\rangle}$, and let $t$ be the order of $g|_L\in\bar G$. Then $f(L/K)\mid rt$ and $g^t=\Frob_L^{rt/f(L/K)}$. If $L'/L$ is unramified of degree $rt/f(L/K)$, then $L'/K$ is Galois and
\[
    M=(L^\nr)^H=(L')^{\langle g|_{L'}\rangle},
\]
since $\Gal(L^\nr/L')=\overline{\langle g^t\rangle}\subset H$.

In practice, we may need fewer extensions than the bound
$\abs{I}\sum_i N_i$ for the second step suggests. Different elements
$g$ may give the same or $K$-isomorphic fields, so their reductions need
only be computed once. Moreover, for the unramified extension
$M^{(s)}/M$ of degree $s$, Remark \ref{rem:unramified_base_change} gives
\[
    \Yb_{M^{(s)}}=\Yb_M\otimes_{\FF_M}\FF_{M^{(s)}}.
\]
Taking $s$ to be the least common multiple of the degrees over $\FF_M$
of the constant fields of the components and of the residue fields of
points in $B_M^+$ splits all these components and points. Thus no further
extension of local fields needs to be computed for this purpose. More
generally, the data for $M$ give the data for every $M^{(s)}$ by
finite-field computations alone, including the traces of higher
Frobenius powers.

We can also use information obtained in the first step. For an open
subgroup $H\subset G$, put $M=(L^\nr)^H$ and $J=H\cap I$, and choose
$g$ inducing arithmetic Frobenius on $\FF_M$, so that
$H=\overline{\langle J,g\rangle}$. The reduction over $M$ determines
not only $\dim W_1^J$, but also the traces of $g^a$ on $W_1^J$, by
Lemmas \ref{lem:weight-one1} and \ref{lem:weight-one2}. For $W_0$, the
same information follows from the graph character identity and the
action of Frobenius on the $J$-orbits of vertices and outgoing branches.
This may allow us to omit some of the extensions used in the second
step. 
\end{rem}


\section{Semistable reduction of covers of the projective line}
\label{sec:covers_of_projective_line}

 In this section we explain how to obtain the potentially semistable model and resolving extension required in Section~\ref{sec:computing_WD_representation}. We follow the \emph{cover method} described in \cite[\S2]{oberwolfach}. The starting point is a finite, generically \'etale morphism $\varphi:Y\to X:=\PP^1_K$. We first seek a model $\X$ of $X$ such that its normalization $\Y$ in the function field of $Y$ becomes semistable after normalized base change to a suitable finite extension $L/K$. We then determine such an extension and compute the component and outgoing branch data required in Section~\ref{sec:computing_WD_representation}. This separates the construction of a suitable model over $K$ from the determination of a resolving extension.

Throughout this section, and unlike in Section \ref{sec:computing_WD_representation}, when studying special fibers over a finite extension $L/K$ resolving a potentially semistable model, we may implicitly enlarge $L$ by a finite unramified extension so that all geometric components, nodes and their branches are defined over $\FF_L$. This convention simplifies the geometric arguments, but does not affect assertions that a specified extension, such as the splitting field of a marking, resolves a model. Indeed, semistability descends under finite unramified extensions.

\subsection{Models of the projective line} \label{subsec:projective_line}

The cover method relies on explicit constructions of models of the projective line. We recall two such constructions, in the form needed for our later arguments. We limit ourselves to their geometric properties; a description of the underlying algorithms would require a longer discussion of inductive valuations. Their use will be illustrated in Section~\ref{sec:examples}.

Let $X:=\PP^1_K$, with function field $F_X=K(x)$. 

\begin{defn} \label{def:stabilization}
Let $S\subset X$ be a marking and $\X$ a potentially semistable model of $X$. Choose a finite extension $L/K$ resolving $\X$ and let $\Sc_L\subset\X_L$ denote the Zariski closure of $S_L\subset X_L$. We say that $\X$ \emph{separates} $S$ if $\Sc_L$ is contained in the smooth locus of $\X_L/\OO_L$ and is finite \'etale over $\OO_L$. We say that $S$ \emph{stabilizes} $\X$ if $(\X_L,\Sc_L)$ is stably marked. 

Note that these conditions are independent of the chosen extension $L/K$.
\end{defn}

\begin{prop} \label{prop:marked_projective_line}
  Let $S$ be a marking of $X=\PP^1_K$ of degree at least three. 
  \begin{enumerate}[(i)]
  \item There is a unique potentially semistable model $\X$ over $K$ stabilized by $S$.
  \item Let $L/K$ denote the splitting field of $S$. Then $L/K$ resolves the potentially semistable model $\X$ from (i).
  \item The dual graph of the geometric special fiber of $\X_L$ is a tree, and its components are smooth of genus zero. 
  \end{enumerate}
\end{prop}

\begin{proof}  
By definition, the marking $S_L\subset X_L$ consists of finitely many $L$-rational points, $S_L=\{P_1,\ldots,P_n\}$. Under this condition, the construction of a stably marked model $(\X^{\rm stab},\Sc^{\rm stab})$ of $(X_L,S_L)$ is well known, and carried out explicitly e.g.\ in \cite[Proposition 4.2]{superell}.

As the stably marked model is unique, the tautological action of $\bar G:=\Gal(L/K)$ on $X_L$ extends to the model $\X^{\rm stab}$. The quotient scheme $\X:=\X^{\rm stab}/\bar G$ is the unique $\OO_K$-model of $X$ such that $\X_L=\X^{\rm stab}$, see \S \ref{subsec:potentially_semistable_models}. Therefore, $\X$ is the unique potentially semistable model of $X$ stabilized by $S$. Moreover, the splitting field $L/K$ of $S$ resolves $\X$. Now (i) and (ii) are proved. For (iii), see \cite[\S4.2]{superell}.
\end{proof}

\begin{rem} \label{rem:rooted_orientation}
Let $\X$ be a potentially semistable model of $X=\PP^1_K$, given by $V(\X)$. Let $L/K$ be a finite Galois extension which resolves the model $\X$, sufficiently large so that the components of $\X_{L,s}$ are absolutely irreducible and all geometric nodes are rational over $\FF_L$. The components and nodes then correspond to the vertices and edges of the geometric dual graph $\Delta(\X_L)$. Since $X=\PP^1_K$ has genus zero, $\Delta(\X_L)$ is a tree. We say that the potentially semistable model $\X$ is \emph{centered} if there exists a vertex of $\Delta(\X_L)$ which is fixed by $\Gal(L/K)$. This is independent of the chosen extension $L/K$. Moreover, this is equivalent to the condition that $\Delta(\X_L)$ has a Galois invariant orientation (see \cite[Chapter~I, \S2.2, Corollary to Proposition~10]{SerreTrees}).

Assume that $\X$ is centered. Then we can choose an element $v_0\in V(\X)$ which has a unique extension from $K(x)$ to $M(x)$ for every finite extension $M/K$. We call $v_0$ a {\em root}, and $(\X,v_0)$ a \emph{rooted potentially semistable model}. For every finite extension $M/K$, we also write $v_0\in V(\X_M)$ for the unique valuation lying above $v_0$.

Given a rooted potentially semistable model $(\X,v_0)$, we equip the tree $\Delta(\X_L)$ with the orientation away from $v_0$, which is then Galois invariant by construction. So the choice of $v_0$ defines the set $B^+_{X,K}$ of outgoing branches. These branches can be computed effectively using the methods of \cite{RuthModels}.
\end{rem}

The main theorem of this section, Theorem \ref{thm:finding_monodromy_extension}, requires the following definition.

\begin{defn} \label{def:rigidification}
  Let $\X$ be a potentially semistable model, $R\subset X$ a marking and $L/K$ a finite extension which resolves $\X$. Let $\R_L\subset\X_L$ denote the Zariski closure of $R_L\subset X_L$. We call $R$ a {\em rigidification} of $\X$ if $\R_L$ is supported in the smooth locus of $\X_L$ and, for every component $Z$ of $\X_{L,s}$, we have
  \[
      \deg((\R_L\cap Z)^\red) \geq \max\{1, 3-r_Z\}.
  \]
  Here $r_Z$ denotes the number of nodes of $\X_{L, s}$ lying on $Z$.

  Note that this condition is independent of the chosen resolving extension $L/K$.
\end{defn}

\begin{rem} \label{rem:rigidification}
\begin{enumerate}[(i)]    
\item Let $R\subset X$ be a rigidification of $\X$ and $L/K$ a finite extension resolving $\X$. Then the geometric special fiber of $\X_L$ has no nontrivial automorphism which fixes the specialization of $R$ pointwise, explaining the name \emph{rigidification}.
\item For (i) to hold, the inequality $\deg((\R_L\cap Z)^\red) \geq 3-r_Z$ instead of the stronger one in Definition \ref{def:rigidification} would suffice. The reason for imposing this stronger condition will become apparent in the proof of Theorem \ref{thm:finding_monodromy_extension} below.
\item If a rigidification $R$ of $\X$ is split, there exists a subset
$R_0\subset R$ which stabilizes $\X$ and remains a rigidification.
Indeed, on a resolved model choose
one point of $R$ for each distinct specialization of $R$ on the special
fiber. This preserves the specialization points of $R$. The closure of
the resulting $R_0$ is a split marking in the smooth
locus, and the stability condition follows from the definition of a
rigidification. Since $R_0$ is split over $K$,
Proposition~\ref{prop:marked_projective_line}~(ii) shows that $\X$ is already
semistable.
\end{enumerate}  
\end{rem}

\begin{prop} \label{prop:rigidification}
  Let $\X$ be a potentially semistable model of $X$ and $S\subset X$ a marking. Then there exists a rigidification $R\subset X$ of $\X$ such that the Zariski closures of $R$ and $S$ in $\X$ are disjoint. 
\end{prop}

\begin{proof}
Choose a finite Galois extension $L/K$ resolving $\X$. All components of $\X_{L,s}$ are isomorphic to $\PP^1_{\FF_L}$. Taking the residue field sufficiently large, we may choose, for each component $Z$, $\max\{1,3-r_Z\}$ $\FF_L$-rational points which are smooth points of $\X_{L,s}$ and do not lie on the Zariski closure of the marking $S$. By Hensel's Lemma we can lift these points to $L$-rational points on $X_L$. Let $R_L\subset X_L$ denote the orbit of these points under the action of $\bar G=\Gal(L/K)$. Now $R:=R_L/\bar G\subset X$ is a marking with the required properties.
\end{proof}

\begin{rem} \label{rem:stabilization_and_rigidification}
  For this project we need to be able to solve the following algorithmic problems:
  \begin{enumerate}[(a)]
  \item Given a marking $S\subset X=\PP^1_K$ of degree at least three, compute the set of type-II-valuations $V_S$ such that the model $\X$ of $X$ with $V(\X)=V_S$ is stabilized by $S$ (Proposition \ref{prop:marked_projective_line}).
  \item Let $V$ be a finite nonempty set of type-II-valuations on $F_X$, and let $\X$ be the model with $V(\X)=V$. Assume that $\X$ is potentially semistable. Let $S\subset X$ be a marking. Find a rigidification $R\subset X$ of $\X$ such that the Zariski closures of $R$ and $S$ in $\X$ are disjoint (Proposition \ref{prop:rigidification}).
  \item Given a rooted potentially semistable model $(\X,v_0)$, compute the set $B^+_{X,K}$ of outgoing branches, see Remark \ref{rem:rooted_orientation}.
  \end{enumerate}
  The first two tasks are implemented in the Sage package~\cite{MCLF}. The third can be carried out using the same methods, based on the theory of inductive valuations (\cite{RuthModels}). The module
  \href{https://github.com/swewers/weil-deligne-code/blob/main/wd_representations_of_curves/models_of_projective_line.py}{\texttt{models\_of\_projective\_line.py}}
  in our implementation~\cite{WDcurvesCode} provides constructions of models
  from markings and computations of outgoing branches in characteristic zero.
  Detailed accounts of these algorithms will be given elsewhere. We will see these methods in action in the examples in \S \ref{sec:examples}.
\end{rem}

\subsection{The cover method}

The cover method gives a common formulation of two known approaches to
computing semistable reduction. The first is \emph{admissible reduction},
which uses tame ramification and the theory of admissible covers
\cite{HarrisMumford82}; it underlies, for instance, the computation for
superelliptic curves with exponent prime to $p$ in \cite{superell}.
The second concerns cyclic covers of degree $p$. As recalled in
\cite[\S3]{oberwolfach}, Lehr and Matignon \cite{LehrMatignon} studied
covers with equidistant branch locus, and subsequent work
extended this approach beyond that case. For $p=2$, the reduction of
hyperelliptic curves has been studied by Gehrunger and Pink
\cite{GPHyperell} and by Fiore and Yelton \cite{FioreYelton}.
Ossen's work
\cite{OssenThesis} extends the construction of a suitable target model
to covers of degree $p$ which need not be Galois.
We give full details for the admissible case. For covers of degree $p$,
we illustrate the method through the second example in 
Section~\ref{sec:examples}.

Let $Y$ be a smooth, projective and absolutely irreducible curve over $K$, equipped with a finite, generically \'etale morphism
\[
    \varphi:Y\to X=\PP^1_K.
\] 
We consider the function field $F_Y$ of $Y$ as a finite extension of $F_X$ via this morphism. 

Given an $\OO_K$-model $\X$ of $X$, its normalization $\Y$ in the function field of $Y$ is the unique model of $Y$ with the property that $\varphi$ extends to a finite morphism $\Y\to \X$ (which we will also denote by $\varphi$). It is also characterized by the fact that $V(\Y)$ is precisely the set of extensions of the elements of $V(\X)$ to valuations on $F_Y$.

Let $B_\varphi\subset X$ and $R_\varphi\subset Y$ denote the branch and
ramification loci of $\varphi$, and $\B\subset\X$ and $\R\subset\Y$
their Zariski closures, respectively. A component $W\subset\Y_s^{\red}$, with image
$Z\subset\X_s^{\red}$, is called \emph{separable} if
$\FF_K(W)/\FF_K(Z)$ is separable, and \emph{inseparable} otherwise.

If all geometric ramification indices of $\varphi$ are invertible in $K$,
then $B_\varphi$ and $R_\varphi$, with their reduced structures, are
markings. Indeed, their residue fields are separable over $K$: this is
automatic in characteristic zero and follows from
\cite[Lemma~3.3]{LiuLorenzini99} in positive characteristic.
In particular, the branch locus splits over a finite separable extension
of $K$.

\begin{defn}
\begin{enumerate}[(i)]
\item A semistable model $\X$ of $X$ is called \emph{$\varphi$-semistable} if the induced model $\Y$ of $Y$ is also semistable. 
\item A model $\X$ of $X$ is called \emph{potentially $\varphi$-semistable} if there exists a finite separable extension $L/K$ such that the model $\X_L$ is $\varphi_L$-semistable.
\end{enumerate}
\end{defn}

The cover method proceeds in three stages, as in \cite[\S2]{oberwolfach}:
\begin{enumerate}[(1)]
\item Choose a suitable cover $\varphi:Y\to X=\PP^1_K$.
\item Construct a potentially $\varphi$-semistable model $\X$ of $X$.
\item Determine a resolving extension $L/K$, the resulting semistable
model $\Y_L$, and the component and outgoing branch data required in
Section~\ref{sec:computing_WD_representation}.
\end{enumerate}
The choice of cover is guided by the methods available for the second
stage. We discuss this stage below in the admissible case
(Theorem~\ref{thm:admissible_reduction}). Once a suitable target model
is known, the remaining subsections provide the geometric results
needed for the third stage, under Assumption~\ref{ass:phi}.
The distinction is useful computationally: the construction of $\X$
depends on the class of covers, while the subsequent computations
can use common routines for valuations, residue fields, and finite
extensions of $K$.

\begin{rem} \label{rem:separable_components}
Assume that the order of the Galois group of the Galois closure of
$F_Y/F_X$ is prime to $p$. Classical valuation theory then implies that
all components of $\Y_s$ are separable. Indeed, residual inseparability
would force $p$ to divide the order of this Galois group. If $\Y_s$ and
$\X_s$ are reduced, the corresponding component valuations also have
ramification index one, and hence are unramified over one another.
\end{rem}

\begin{lem} \label{lem:technical2}
 Assume that $\X$ is semistable and that $\Y_s$ is reduced. The finite morphism $\Y\to\X$ is \'etale on the complement of the union of the following closed subsets of $\Y$:
\begin{enumerate}
\item $\R\subset\Y$,
\item the inseparable components $W\subset\Y_s$,
\item the inverse image of the singular points of $\X_s$.
\end{enumerate}
It follows that the complement in $\Y$ of these sets is smooth over $\OO_K$.
\end{lem}

\begin{proof}
On the generic fiber the assertion follows from the definition of $\R$.
Let $w\in\Y_s$ lie outside these sets and put $z:=\varphi(w)$. The target is
smooth over $\OO_K$ at $z$, hence regular. At every horizontal
codimension-one point specializing to $w$, the morphism is unramified
because $w\notin\R$. At each vertical generic point specializing to
$w$, the ramification index is one, since both special fibers are reduced,
and the residue extension is separable. Thus the morphism is unramified
there as well. Since $\Y$ is normal and $\varphi$ is finite, purity
\cite[\href{https://stacks.math.columbia.edu/tag/0BMB}{Tag 0BMB}]{stacks-project}
shows that $\varphi$ is \'etale at $w$. The assertion on smoothness follows.
\end{proof}

The following theorem corresponds to \cite[Theorem 2.1]{oberwolfach}. It is essentially a reformulation of a well known result often called \emph{admissible reduction}. A special case was first used in \cite{HarrisMumford82}. Later references include \cite{superell} and \cite{HelminckNewtonPuiseux}. 

\begin{thm} \label{thm:admissible_reduction}
  Assume that the order of the geometric Galois group of $\varphi$ (i.e.\ of its Galois closure) is prime to $p$. Let $\X$ be a potentially semistable model of $X$ which separates $B_\varphi$. Then $\X$ is potentially $\varphi$-semistable. 
\end{thm}

\begin{proof}     
Let $L/K$ be a finite extension which resolves $\X$. We obtain a finite morphism
\[
   \varphi_L:\Y_L\to\X_L,
\]
of models of $Y_L$ and $X_L$, such that $\X_L$ is semistable. This property is preserved by any further extension of $L$.
First enlarge $L$ so that the branch locus splits and the Galois closure
of $F_{Y_L}/F_{X_L}$ introduces no extension of constants. Its Galois group
then has order prime to $p$, so the extensions of the component valuations
of $\X_L$ are tamely ramified. By Abhyankar's lemma, a further finite
totally ramified extension of $L$ whose ramification index is divisible
by all these ramification indices eliminates this ramification.
Since $\X_L$ is semistable, the induced model $\Y_L$ therefore has reduced
special fiber and is permanent. We claim that $\Y_L$ is actually semistable.

By Remark \ref{rem:separable_components}, all components of $\Y_{L,s}$ are separable and their valuations are unramified over the corresponding valuations of $\X_L$.

Let $\B_L\subset\X_L$ denote the Zariski closure of $B_{\varphi_L}$. By assumption, $\B_L$ is contained in the smooth locus of $\X_L/\OO_L$, and $\B_L\to\Spec\OO_L$ is finite \'etale. Lemma \ref{lem:technical2} shows that $\Y_L\to\X_L$ is \'etale over $\X_L^{\rm sm}\backslash\B_L$. Along $\B_L$, the ramification indices are prime to $p$. The local description of tame ramification along a smooth branch section therefore shows that the inverse image of $\X_L^{\rm sm}$ in $\Y_L$ is smooth, as in \cite[proof of Theorem~3.3]{superell_preprint}.

It remains to show that the inverse image of a node $z\in\X_{L,s}$ consists of nodes. Since no branch point specializes to $z$ and the component valuations are unramified, the induced extensions of completed local rings are \'etale in codimension one. A finite normal extension of a completed node with this property is again a completed node, by \cite[Lemma~3.19]{HelminckNewtonPuiseux}. This completes the proof of the theorem.
\end{proof}

Suppose that the geometric Galois group of $\varphi$ has order prime
to $p$ and that $\deg(B_\varphi)\geq3$. Proposition~\ref{prop:marked_projective_line}
gives the unique model $\X$ stabilized by $B_\varphi$, defined and
computable over $K$. It separates $B_\varphi$, so
Theorem~\ref{thm:admissible_reduction} makes it potentially
$\varphi$-semistable.

For covers of degree $p$, constructing a potentially $\varphi$-semistable
target is a different problem. Ossen's work \cite{OssenThesis} gives
such a construction; see \cite[\S3, Theorem~3.1]{oberwolfach}.
A fuller treatment is planned in the developing MCLF book
\cite{MCLFbook}. An example is given in Section~\ref{subsec:example2}. There we take the resulting potentially $\varphi$-semistable model as supplied input.

\subsection{A technical result} \label{subsec:technical}

Assuming we know a potentially $\varphi$-semistable model of $X$, we want to find a Galois extension $L/K$ which resolves the induced potentially semistable model of $Y$. We then want to use the methods from \S \ref{sec:computing_WD_representation} to compute the Weil--Deligne representation of $Y$. To be able to do this, we have to prove a few technical results concerning the semistable model $\Y_L$ induced by $\X$ and a resolving extension $L/K$. Firstly, in order to apply the methods from \S \ref{sec:computing_WD_representation} we have to verify that $\Y_L$ satisfies Assumption \ref{ass:strictly_semistable_no_edge_inversion}. Secondly, for Theorem \ref{thm:finding_monodromy_extension} below to work we have to show that the map $\varphi_s:\Y_s\to\X_s$ has no ``unexpected branch points''. Both results are known to hold in the case of admissible reduction, and are essentially contained in the proof of Theorem \ref{thm:admissible_reduction}. The goal of this subsection is to extend them to other scenarios, e.g.\ the case where $\deg(\varphi)=p$.

For the following lemmas and proposition we fix a $\varphi$-semistable model $\X$ of $X=\PP^1_K$ which separates the branch locus $B_\varphi$. We let $\Y$ denote the induced semistable model of $Y$. The geometric components of $\X_s$ are smooth, since $X$ has genus zero. After a finite extension of $K$ we may also assume that the Galois closure of $K(Y)/K(X)$ has no new constants. This means that $K$ is algebraically closed in the Galois closure, so its arithmetic and geometric Galois groups agree. We may also assume that the branch points are $K$-rational; for the special fibers we use our standing convention. 

\begin{lem} \label{lem:technical1}
  Let $w\in\Y_s$ be a closed point and $z:=\varphi(w)\in\X_s$. Assume that $z$ is a node. Then $w$ is a node as well, and its two branches lie on distinct components of $\Y_s$.
\end{lem}

\begin{proof}
Put $A:=\widehat{\OO}_{\X,z}$ and $B:=\widehat{\OO}_{\Y,w}$.
These are normal domains and $B$ is finite integral over $A$.
Going down \cite[\href{https://stacks.math.columbia.edu/tag/00H8}{Tag 00H8}]{stacks-project}
gives a vertical prime of $B$ above each of the two vertical
height-one primes of $A$. Thus $w$ has two branches, since $\Y$ is
semistable, and these map to the two different branches at $z$.
The latter belong to distinct components of $\X_s$, since its components
are smooth. Hence the branches at $w$ also belong to distinct components.
\end{proof}

For a closed point $w\in\Y_s$ above $z\in\X_s$, let
$d_w(\varphi)$ denote the rank of the finite completed local factor
$\widehat{\OO}_{\Y,w}$ over $\widehat{\OO}_{\X,z}$.
In particular, $d_w(\varphi)\leq\deg(\varphi)$.

The next lemma and the resolving-extension criterion in
Theorem~\ref{thm:finding_monodromy_extension} use the assumption that
$\varphi$ is geometrically tamely ramified: all ramification indices of
$\varphi_{\overline K}$ are invertible in $K$. This condition is automatic
if $\Char(K)=0$.

\begin{lem} \label{lem:technical3}
  Assume that $\varphi$ is geometrically tamely ramified. Let $w$ be a node of $\Y_s$ whose image $z:=\varphi_s(w)$ is a smooth point of $\X_s$. Then at least one of the two branches at $w$ lies on an inseparable component of $\Y_s$. Consequently, $d_w(\varphi)\geq p+1$.
\end{lem}

\begin{proof}
We argue by contradiction and assume that each of the two branches through
$w$ lies on a separable component. First consider the case that
$w\notin\R$, i.e.\ no ramification point of $\varphi$ specializes to $w$.
Then Lemma \ref{lem:technical2} implies that $\varphi$ is \'etale at $w$
and hence $w$ is a smooth point of $\Y_s$, a contradiction. We may
therefore assume that $w\in\R$. In particular, $z\in\B$. Since the
branch locus splits and is separated by the model $\X$, there exists a
unique branch point of $\varphi$ specializing to $z$, which is $K$-rational.

Set $B:=\widehat{\OO}_{\Y,w}$ and $A:=\widehat{\OO}_{\X,z}$. Then $B$ is a finite local $A$-algebra, and we can write
\[
   A =\OO_K[[x]],\quad B = \OO_K[[u,v]]/(uv-\pi^n),
\]
for some $n>0$. After adapting the formal parameter $x$ we may assume that the branch point specializing to $z$ is the point $x=0$. We consider the rational, formal section $\omega:=dx/x$ of the canonical sheaf of $\X/\OO_K$, and write
\[
   \varphi^*\omega = f\cdot \eta, \quad \eta:=\frac{du}{u}=-\frac{dv}{v},
\]
with $f\in\Frac{B}$. Let $P_1,\ldots,P_r\in Y$ denote the points above
the branch point $x=0$ specializing to $w$. Since $w\in\R$, at least
one ramification point specializes to $w$, so $r\geq1$.
Geometric tameness and the rationality of the branch point imply that
$\kappa(P_i)/K$ is separable and that the ramification index $e_i$ at
$P_i$ is invertible in $K$. Thus, for a uniformizer $t_i$ at $P_i$, the
differential $dt_i$ generates $\Omega^1_{Y/K}$ at $P_i$. Writing
$x=t_i^{e_i}a_i$ with $a_i$ a local unit gives
\[
  \varphi^*(dx/x)=e_i\,dt_i/t_i+da_i/a_i.
\]
Since $\eta$ is a generator on the generic fiber, it follows that
$\ord_{P_i}(f)=-1$ for $i=1,\ldots,r$. At all other points $P$ on $Y$
specializing to $w$, the map is \'etale and $x$ is a unit, so
$\ord_P(f)=0$. Let
\[
   \p_1:=(v,\pi), \quad \p_2:=(u,\pi)
\] 
be the two vertical height-one prime ideals of $B$. Our assumption is that
$B/A$ is unramified at $\p_1,\p_2$. It follows that
$\ord_{\p_1}(f)=\ord_{\p_2}(f)=0$. By
\cite[\href{https://stacks.math.columbia.edu/tag/031T}{Tag 031T(2)}]{stacks-project},
we conclude that $f^{-1}\in B$. Since $r\geq1$ and
$\ord_{P_1}(f^{-1})=1$, this element is not a unit.
Let $\bar{f}^{-1}\in B/\p_1=\FF_K[[u]]$ denote its image. Then $\ord_u(\bar{f}^{-1})>0$, otherwise $f^{-1}$ would be a unit. On the other hand, the definition of $f$ shows that
\[
    \bar f = \frac{u g'}{g}, 
\]
where $g\in B/\p_1=\FF_K[[u]]$ denotes the image of $x$, so $\ord_u(\bar f)\geq 0$. This gives the desired contradiction and proves the first claim of the lemma. The second claim, $d_w(\varphi)\geq p+1$, is an immediate consequence.  
\end{proof}

For the rest of this subsection we impose the following additional conditions on $\varphi$.

\begin{assumption} \label{ass:phi}
  We assume that one of the following holds.
  \begin{enumerate}[(a)]
  \item
    The order of the geometric Galois group of the Galois closure of $\varphi$ is prime to $p$.
  \item
    $\Char(K)=0$ and $\deg(\varphi)=p$.
  \item
    $\varphi$ is a geometrically tamely ramified Galois cover.
  \end{enumerate}
\end{assumption}

Note that Condition (a) is the hypothesis of Theorem
\ref{thm:admissible_reduction}. Each of the three alternatives implies
geometric tameness: in (a), the geometric ramification indices divide
the group order; in (b), tameness is automatic in characteristic zero;
and in (c), it is part of the hypothesis. Thus Lemma~\ref{lem:technical3}
applies in all three cases. Covers of degree less than $p$ are already
included in (a).

\begin{prop} \label{prop:technical}
  Under Assumption \ref{ass:phi}, the following holds.
  \begin{enumerate}[(i)]
  \item The map $\Y_s\to\X_s$ sends smooth points to smooth points and singular points to singular points.
  \item All components of $\Y_s$ are smooth.
  \item Let $W\subset\Y_s$ be an irreducible component and $Z\subset\X_s$ its image. Let $U\subset Z$ be the open subset of points which are smooth points of $\X_s$ and are not specializations of branch points of $\varphi$. Then the map $W\to Z$ factors as a composition of finite surjective morphisms
  \[
     W\to W'\to Z,
  \]
  where $W\to W'$ is a radicial homeo\-morphism and $W'\to Z$ is \'etale over $U$.
  \end{enumerate}
\end{prop}

\begin{proof}
It follows from Lemma \ref{lem:technical1} that $\varphi_s$ sends smooth points to smooth points. So let $w\in\Y_s$ be a node and $z:=\varphi_s(w)$ its image. By contradiction, assume that $z$ is smooth. Lemma \ref{lem:technical3} shows that one branch at $w$ is inseparable and that $d_w(\varphi)\geq p+1$. This excludes Case (a) and (b) of Assumption \ref{ass:phi}. Indeed, Case (a) is excluded by Remark \ref{rem:separable_components}, and Case (b) is excluded by
\[
   p+1\leq d_w(\varphi)\leq\deg(\varphi).
\]

We may therefore assume Case (c). Let $G$ be the Galois group,
$G_w\subset G$ the stabilizer of $w$, and $G_w^+\subset G_w$ the
subgroup preserving its two branches individually. By
\cite[Corollary~2.3.3(i),(ii)]{Raynaud3pt}, finite-group quotients are
semistable, smooth points have smooth images, and a node has smooth image
exactly when its inertia group exchanges the branches. These statements,
proved over an algebraically closed residue field, apply after completed
strict henselian base change and descend; quotients commute with this flat
base change by
\cite[\href{https://stacks.math.columbia.edu/tag/0BRH}{Tag 0BRH}]{stacks-project}.
Since $w$ is rational and $\X=\Y/G$, we obtain $[G_w:G_w^+]=2$.
Consider
\[
   \varphi':\Y':=\Y/G_w^+\longrightarrow\X.
\]
Its source is semistable and the image $w'$ of $w$ is a node by the result of Raynaud mentioned above. Its branch locus is contained in $B_\varphi$, so $\varphi'$ satisfies the same conditions we imposed on $\varphi$ at the beginning of this subsection. Moreover, its geometric ramification indices divide those of $\varphi$, so it is geometrically tamely ramified. Put $B:=\widehat{\OO}_{\Y,w}$ and $A:=\widehat{\OO}_{\X,z}$. Commutation of invariants with completion gives
\[
   A=B^{G_w},\qquad
   \widehat{\OO}_{\Y',w'}=B^{G_w^+},\qquad
   d_{w'}(\varphi')=[G_w:G_w^+]=2.
\]
This is the local degree; the global degree need not be two.
Lemma \ref{lem:technical3} applied to $\varphi'$ now gives
$p+1\leq d_{w'}(\varphi')=2$, a contradiction. This proves (i).

It follows from Part (i) and Lemma \ref{lem:technical1} that the two
branches through every node of $\Y_s$ lie on distinct components.
Thus no component has a self-node, and all components are smooth,
proving (ii).

For (iii), fix $W$, $Z$ and $U$ as in the statement. If $W$ is separable,
then every point of $W$ above $U$ is smooth in the entire special fiber
$\Y_s$ by (i). It therefore lies on no other component, in particular
on no inseparable component. Lemma \ref{lem:technical2} shows that
$W\to Z$ is \'etale over $U$, and we take $W'=W$.

We may therefore assume that $W$ is inseparable, which excludes Case (a)
by Remark \ref{rem:separable_components}.
In Case (b), its degree over $Z$ is exactly $p$, since it is divisible
by $p$ and at most $\deg(\varphi)$. Hence $W\to Z$ is purely
inseparable and, both curves being smooth, radicial. We take $W'=Z$.

It remains to treat Case (c). Let $I_W\subset G$ be the inertia group
at the generic point of $W$, and consider
\[
    \varphi':\Y':=\Y/I_W\longrightarrow\X.
\]
By \cite[Corollary~2.3.3(i)]{Raynaud3pt}, $\Y'$ is semistable.
Let $W'$ be the image of $W$. The quotient by inertia is \'etale over
$\X$ at the generic point of $W'$
\cite[\href{https://stacks.math.columbia.edu/tag/0BST}{Tag 0BST}]{stacks-project},
so $W'\to Z$ is generically separable. Since $I_W$ acts identically
on $W$ and geometric quotient fibers are group orbits
\cite[\href{https://stacks.math.columbia.edu/tag/0BRH}{Tags 0BRH},
\href{https://stacks.math.columbia.edu/tag/0BRI}{0BRI}]{stacks-project},
the finite surjective map $W\to W'$ is radicial, hence a universal
homeomorphism.

By (i), all points of $\Y_s$ above $U$ are smooth. Their images in
$\Y'_s$ are smooth by \cite[Corollary~2.3.3(ii)]{Raynaud3pt}.
Thus a point of $W'$ above $U$ lies on no other component of $\Y'_s$.
The branch locus of $\varphi'$ is contained in $B_\varphi$, so its
normalization model $\Y'$ satisfies the opening setup. Applying
Lemma \ref{lem:technical2} to $\varphi'$ shows that $W'\to Z$ is
\'etale over $U$. This proves (iii).
\end{proof}

\begin{cor} \label{cor:cover_graph}
Assume that $\varphi$ satisfies Assumption~\ref{ass:phi}. Let $\X$ be a
potentially $\varphi$-semistable model separating $B_\varphi$, and let $\Y$
be its normalization in $F_Y$. Choose a finite Galois extension $L/K$
such that $\X_L$ is $\varphi_L$-semistable, and put
$\bar G:=\Gal(L/K)$, $\Delta_\X:=\Delta(\X_L)$ and
$\Delta_\Y:=\Delta(\Y_L)$.
Suppose that $\Delta_\X$ has a $\bar G$-invariant orientation. Then:
\begin{enumerate}[(i)]
\item Every geometric component of $\Y_{L,s}$ is smooth.
\item The orientation of $\Delta_\X$ induces a $\bar G$-invariant
orientation of $\Delta_\Y$. In particular, the residual action on
$\Delta_\Y$ has no edge inversions.
\item Let $B^+_{X,K}\subset\overline X_K$ and
$B^+_{Y,K}\subset\overline Y_K$ denote the images of the outgoing
geometric branches for the two orientations. Then
\[
    B^+_{Y,K}=\overline\varphi_K^{-1}(B^+_{X,K}),
\]
where $\overline\varphi_K:\overline Y_K\to\overline X_K$ is the
morphism induced by $\varphi$, and the inverse image is taken as
a set of closed points.
\end{enumerate}
\end{cor}

\begin{proof}
Part (i) follows from Proposition~\ref{prop:technical}~(ii).

By Proposition~\ref{prop:technical}~(i) and
Lemma~\ref{lem:technical1}, every node of $\Y_{L,s}$ maps to a node
of $\X_{L,s}$, and its two branches map to the two distinct branches
of that node. Thus the orientation of $\Delta_\X$ induces an
orientation of $\Delta_\Y$, which is $\bar G$-invariant.
By our standing convention, this orientation is also invariant under
$G=\Gal(L^\nr/K)$. This proves (ii).

Moreover, every point above a node of $\X_{L,s}$ is a node of
$\Y_{L,s}$, by Lemma~\ref{lem:technical1}. Hence the outgoing
geometric branches of $\Y_{L,s}$ are precisely the inverse images
of the outgoing geometric branches of $\X_{L,s}$. The fibers of the
maps to the normalized reduced special fibers over $K$ are Galois
orbits, as in the proof of Lemma~\ref{lem:branch_orbits}. Since the sets
of outgoing branches are Galois invariant, passing to these orbits
preserves the inverse-image equality and proves (iii).
\end{proof}

\subsection{Finding a resolving extension}

Finally, we describe a method for finding a suitable Galois extension $L/K$ which resolves a given potentially $\varphi$-semistable model. We continue with the notation and assumptions of the previous subsection.

\begin{thm} \label{thm:finding_monodromy_extension}
  We assume that the cover $\varphi:Y\to X$ satisfies Assumption \ref{ass:phi}, and let $\X$ be a potentially $\varphi$-semistable model of $X$ which separates the branch locus $B_\varphi$. Let $S\subset X$ be a rigidification of $\X$ (Definition \ref{def:rigidification}), and assume, moreover, that the Zariski closures of $S$ and $B_\varphi$ in $\X$ are disjoint.
  Put $T:=\varphi^{-1}(S)$. Then the splitting
  field $L:=K(T)$ of $T$ resolves the induced model $\Y$ of $Y$.
\end{thm}

We will need the following lemma.

\begin{lem} \label{lem:equalizer}
  Let $W,Z$ be integral curves over $k$ and $f:W\to Z$ a finite cover. Let $\gamma\in\Aut_k(W)$ be a $k$-linear automorphism commuting with $f$, $f\circ\gamma=f$. Assume that $\gamma$ fixes a smooth closed point $w\in W$. Assume moreover that $f$ is unramified at $w$. Then $\gamma=\Id_W$ is the identity.
\end{lem}

\begin{proof}
The automorphism $\gamma$ induces an automorphism of the finite extension of function fields $F_W/F_Z$ and is hence of finite order, say $n$. Since $\gamma$ fixes $w$, the Galois extension $F_W/F_W^{\langle \gamma\rangle}$ is totally ramified of order $n$ at the valuation $v_w$ of $F_W$ corresponding to $w$. On the other hand, our assumption says that $v_w$ is unramified in the extension $F_W/F_Z$. Using the multiplicativity of ramification indices in towers of finite field extensions, we conclude that $n=1$, i.e.\ $\gamma=\Id_W$. 
\end{proof}

\begin{proof}[Proof of Theorem \ref{thm:finding_monodromy_extension}]
Since $S$ is a marking disjoint from the branch locus and $\varphi$ is
finite \'etale over $S$, the inverse image $T=\varphi^{-1}(S)$ is finite
\'etale over $K$. Thus its splitting field $K(T)/K$ is finite Galois.
Put $K_0:=K(T)$. Since semistability descends under finite unramified
extensions, it suffices to prove the assertion after replacing $K_0$ by
a sufficiently large finite unramified extension. For this proof, denote
this field again by $K$ and replace the models by their normalized base
changes. We may assume that $T$, hence also $S$, is split and that all
relevant geometric components, nodes, and their branches are rational
over the residue field.
By Remark~\ref{rem:rigidification}~(iii), there is a subset $S_0\subset S$
which stabilizes $\X$ and remains a rigidification, and $\X$ is already
semistable. To prove the theorem
it suffices to show that $\Y$ is semistable, too.

Choose a finite Galois extension $M/K$ such that $\Y_M$ is semistable.
After a further finite unramified enlargement of $K$, replacing $M$ by
the corresponding compositum, we may assume that $M/K$ is totally
ramified. Thus $\bar G:=\Gal(M/K)$ acts trivially on the residue field.
Let $\T_M\subset\Y_M$ (resp.\ $\Sc_M\subset\X_M$) be the Zariski closure of $T_M\subset Y_M$ (resp.\ of $S_M\subset X_M$). Since $S$ is a rigidification, $\Sc_M$ is supported in the smooth locus and meets every component of $\X_{M,s}$. By assumption, it is disjoint from the Zariski closure of the branch locus of $\varphi$. Moreover, on underlying sets we have
\[
    \lvert\T_M\rvert=\varphi_M^{-1}(\lvert\Sc_M\rvert).
\]
Indeed, since $\varphi_M$ is finite dominant and $\X_M$ is normal,
going down \cite[\href{https://stacks.math.columbia.edu/tag/00H8}{Tag 00H8}]{stacks-project}
shows that every point above $\Sc_M$ is a specialization of a point of
$T_M$. It follows from Proposition~\ref{prop:technical}~(i) that $\T_M$
is contained in the smooth locus of $\Y_M$. Every component
$W\subset\Y_{M,s}$ maps surjectively onto its image component
$Z\subset\X_{M,s}$. Thus every point of $\Sc_M\cap Z$ has a preimage
on $W$ lying in $\T_M$. In particular, $\T_M$ intersects every component
of $\Y_{M,s}$ in a smooth point which is not the specialization of a
ramification point.

By the same argument as in Remark~\ref{rem:rigidification}~(iii), choose one point of $T$ for each distinct specialization on $\Y_{M,s}$. This gives a subset $T'\subset T$ such that its Zariski closure $\T_M'\subset\Y_M$ intersects $\Y_{M,s}$ in exactly the same points as $\T_M$ and such that $\T_M'\to\Spec\OO_M$ is \'etale.
Since $S_0$ stabilizes $\X$, each component $Z$ has at least three
distinct nodes or marked points. For every component $W$ above $Z$,
marked points lift to marked points on $W$ by the preceding argument,
and nodes lift to nodes on $W$ by Lemma~\ref{lem:technical1}.
Distinct points on $Z$ have distinct preimages on $W$, so $W$ also has
at least three nodes or marked points. Thus $(\Y_M,\T_M')$ is stably
marked. Moreover, $\T_M'$ meets every component of $\Y_{M,s}$.

We claim that the residual action of $\bar G=\Gal(M/K)$ on $\Y_{M,s}$ is trivial. To prove this, we first note that the action of $\bar G$ on $\X_{M,s}$ is trivial, because $\X_M$ is the base change of the already semistable model $\X$ from $\OO_K$ to $\OO_M$. Let $W\subset\Y_{M,s}$ be a component with image $Z\subset\X_{M,s}$. Then $\T_M$ intersects $W$ in a point $w$ which is not a node and $\Sc_M$ intersects $Z$ in the image $z$ of $w$, which is also not a node. Since $\bar G$ fixes $T_M'$ pointwise, it also fixes $w$ and hence preserves $W$ setwise. The disjointness of the closures of $S$ and $B_\varphi$ shows that $z$ is not the specialization of a branch point.

We now show that the action of $\bar G$ on $W$ is trivial. By Proposition~\ref{prop:technical} (iii), the map $W\to Z$ factors as $W\to W'\to Z$, with the first map purely inseparable and the second separable and \'etale over the complement $U\subset Z$ of the nodes and the specializations of branch points. We have $\FF_K(W')=\FF_K(W)^{p^n}$ for some $n\geq 0$, which shows that the action of $\bar G$ on $W$ descends to $W'$. This action fixes the image point $w'\in W'$ of $w$. We have seen above that its image $z\in Z$ lies in the open subset $U\subset Z$ over which the map $W'\to Z$ is \'etale. Therefore, Lemma \ref{lem:equalizer}, applied after base change to $k$, shows that $\bar G$ acts trivially on $W'$ and therefore also trivially on $W$. We have shown that $\bar G$ acts trivially on $\Y_{M,s}$, proving the claim.

After passage to $K^\nr$, the descent argument in the proof of
Theorem~\ref{thm:marked_stable_reduction}~(iii), applied to $MK^\nr/K^\nr$,
shows that $(Y,T')$ has stable reduction over $K^\nr$, since its residual
inertia action is trivial. The descended underlying model is the
normalized base change of $\Y$, by the quotient description in
Proposition~\ref{prop:normalized_base_change}. By finite presentation,
this gives semistability after a finite unramified extension of $K$;
unramified descent then shows that $\Y$ is semistable over $K$, and hence
that the original model is resolved over $K_0$.
\end{proof}

\begin{rem}\label{rem:cover_method_input}
We summarize the computational tasks once the cover $\varphi$ and a
potentially $\varphi$-semistable model $\X$, given by $V(\X)$, are
known. We retain the hypotheses of
Theorem~\ref{thm:finding_monodromy_extension}, including separation of
the branch locus, and the graph hypotheses of
Corollary~\ref{cor:cover_graph}.
For the cover method, the input consists of the cover
$\varphi:Y\to X=\PP^1_K$, the set $V(\X)$, a root $v_0\in V(\X)$
satisfying the condition in Remark~\ref{rem:rooted_orientation}, and
a finite Galois extension $L/K$ resolving $\X$ and its normalization $\Y$.
We take the Gauss valuation as root when it belongs to $V(\X)$;
otherwise, such a root must be chosen explicitly.
Unlike in Remark~\ref{rem:computational_input} for a general curve,
the outgoing branches are computed from this input.
\begin{enumerate}[(a)]
\item Choose such an extension $L/K$. One way is to find a
rigidification $S$ of $\X$ whose closure is disjoint from that of
$B_\varphi$, as in Remark~\ref{rem:stabilization_and_rigidification},
and take the splitting field of $\varphi^{-1}(S)$, using
Theorem~\ref{thm:finding_monodromy_extension}. For the following
computations we use $L$ subject to our standing convention.
\item Compute $B^+_{X,K}$ from $(V(\X),v_0)$ as in
Remark~\ref{rem:stabilization_and_rigidification}~(c).
\item Compute the component valuations $V(\Y)$ by extending the
valuations in $V(\X)$ to $F_Y$, and compute their residue fields.
\item Compute $B^+_{Y,K}$ by Corollary~\ref{cor:cover_graph}~(iii). Together with
$V(\Y)$, these are the input for
Proposition~\ref{prop:compute_Weil_representations}, which computes the
Weil representations by extending valuations to auxiliary fields and
working with their residue fields.
\end{enumerate}
These are the tasks required of an implementation. The stabilization
and rigidification constructions are available in the Sage package~\cite{MCLF},
as noted in Remark~\ref{rem:stabilization_and_rigidification}.
The account in \cite[\S\S2--3]{oberwolfach} also reports an
implementation for cyclic covers of degree $p$ and a partial general
implementation of the third stage. This does not amount to an
automatic implementation of all the tasks above for every cover
considered here. The examples in Section~\ref{sec:examples} illustrate
how these computations are carried out in particular cases.
\end{rem}


\newcommand{\Stab}{\operatorname{Stab}}
\newcommand{\id}{\operatorname{id}}

\section{Examples and implementation}\label{sec:examples}

We illustrate our method on two curves and check the results against our implementation~\cite{WDcurvesCode}. Companion notebooks in the public repository~\cite{WDcurvesCode} allow these computations to be reproduced and give further details on the internal workings of the algorithm.

The first example is a superelliptic curve of genus $4$ and degree $3$ over $K=\QQ_5$. Computing its semistable reduction is relatively easy and can be done with the methods described in \cite{superell}. Analyzing its Weil--Deligne representation is then straightforward and illustrates the method proposed in \S \ref{sec:computing_WD_representation}.

The second example is a hyperelliptic curve of genus $2$ over $K=\QQ_2$. Its stable reduction cannot be analysed using the classical method of admissible reduction, but requires newer methods, such as those implemented in \cite{MCLF} or developed in \cite{GPHyperell,FioreYelton}. It thus provides a simple but insightful illustration of the arguments detailed in \S \ref{sec:covers_of_projective_line}.

\subsection{A superelliptic curve of degree prime to p} \label{subsec:example1}

We consider the superelliptic curve $Y$ of genus $4$ over $K:=\QQ_5$ given generically by the equation
\begin{equation*}
  Y: \quad y^{3} = f(x) = x^{6} + 15 x^{4} + 75 x^{2} + 62625 .
\end{equation*}
As the exponent $n=3$ is prime to $p=5$, we can use the methods from \cite[\S 4]{superell} to compute the semistable reduction of $Y$. Equivalently, we can use Theorem \ref{thm:admissible_reduction}.

We consider $Y$ as a cover of the projective line via the map $\varphi:Y\to X:=\PP^1_K$ given by the $x$-coordinate. The geometric Galois group of $\varphi$ is obviously cyclic of order $3$, and in particular of order prime to $p=5$. The branch locus $B_\varphi\subset X$ is defined by the equation $f(x)=0$. Let $\X$ be the model of $X$ stabilized by $B_\varphi\cup\{\infty\}$ (Proposition \ref{prop:marked_projective_line}). Then by Theorem \ref{thm:admissible_reduction}, $\X$ is a potentially $\varphi$-semistable model of $X$. The reason for including $\infty$ in the marking defining the model $\X$ will be explained below. 

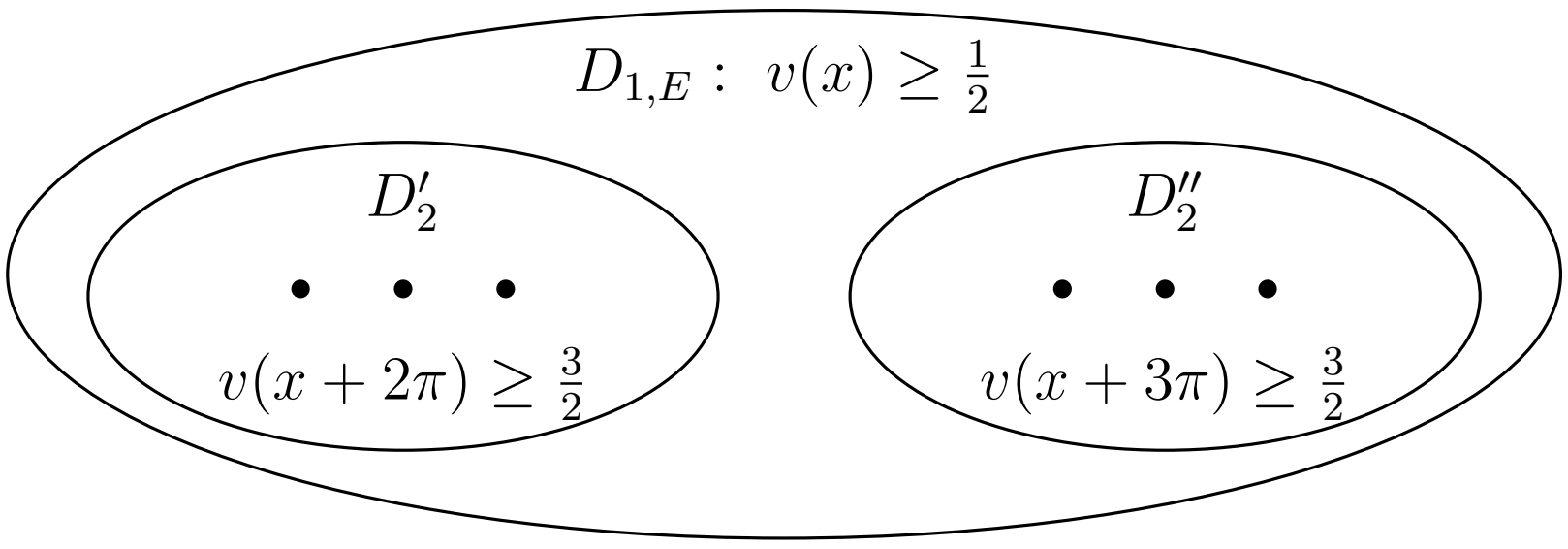
\begin{figure}[ht]
  \centering

\begin{tikzpicture}[line width=0.6pt]
  \draw (0,0) ellipse [x radius=5.3cm,y radius=1.8cm];
  \node at (0,1.35) {$D_{1,E}:\ v(x)\geq\frac12$};
  \draw (-2.6,-0.15) ellipse [x radius=2.15cm,y radius=1.05cm];
  \draw (2.6,-0.15) ellipse [x radius=2.15cm,y radius=1.05cm];
  \node at (-2.6,0.5) {$D_2'$};
  \node at (2.6,0.5) {$D_2''$};
  \node at (-2.6,-0.75) {$v(x+2\pi)\geq\frac32$};
  \node at (2.6,-0.75) {$v(x+3\pi)\geq\frac32$};
  \foreach \x in {-3.3,-2.6,-1.9,1.9,2.6,3.3}
    \fill (\x,-0.1) circle [radius=1.8pt];
\end{tikzpicture}
  \caption{Cluster picture of $f$ over $E$. The dots represent its six roots.}
  \label{fig:cluster_picture1}
\end{figure}

We claim that the set $V(\X)$ of type-II-valuations on $F_X=K(x)$ consists of two valuations $v_1,v_2$, whose restrictions to $K[x]$ are the following {\em inductive valuations}:
\begin{equation}
  v_1=[v_0, v_1(x)=1/2],\qquad
  v_2=[v_0,v_1(x)=1/2,v_2(x^2+5)=2],
\end{equation}
where $v_0$ is the Gauss valuation on $K[x]$
(see \cite[\S 4.1.1]{RuthModels} for the notation). To see this, write $f(x)=(x^2+5)^3+4\cdot 5^6$. One checks that its splitting field is
\[
   E=K(\pi,\zeta_3),\qquad \pi^2=5,
\]
where $\zeta_3$ is a primitive cube root of unity, and that $e(E/K)=f(E/K)=2$. We have
\[
   \Gal(E/K)=\langle\sigma,\tau\rangle\simeq C_2\times C_2,
\]
where $\sigma(\pi)=-\pi$, $\sigma(\zeta_3)=\zeta_3$,
$\tau(\pi)=\pi$, and $\tau(\zeta_3)=\zeta_3^2$.
It is also easy to check that $f$ has precisely three roots $\alpha_1,\alpha_2,\alpha_3\in E$ such that $v_E(\alpha_i+2\pi)\geq 3/2$, and three roots $\alpha_4,\alpha_5,\alpha_6\in E$ such that $v_E(\alpha_i+3\pi)\geq 3/2$. Moreover, for $i\neq j$ we have $v_E(\alpha_i-\alpha_j)=3/2$ if $i,j\in\{1,2,3\}$ or $i,j\in\{4,5,6\}$, and $v_E(\alpha_i-\alpha_j)=1/2$ otherwise. In other words, the \emph{clusters of roots} are represented by the three disks
\[
\begin{gathered}
   D_{1,E} = \{x\mid v(x)\geq 1/2\},\\
   D_2' = \{x\mid v(x+2\pi)\geq 3/2\},\qquad
   D_2'' = \{x\mid v(x+3\pi)\geq 3/2\}.
\end{gathered}
\]
See Figure \ref{fig:cluster_picture1}.

Over $K$, this picture is described by the two {\em discoids}
\[
   D_1:=\{x\mid v(x)\geq 1/2\},\qquad
   D_2:=\{x\mid v(x^2+5)\geq 2\}.
\]
After base change to $E$, $D_1$ becomes $D_{1,E}$, while $D_2$ splits
into $D_2'\sqcup D_2''$. Under the correspondence between discoids and
inductive valuations, $D_1,D_2$ correspond to $v_1,v_2$; their extensions
to $E(x)$ correspond to the three disks above
(\cite[Lemma 4.49 and Theorem 4.56]{RuthModels}).

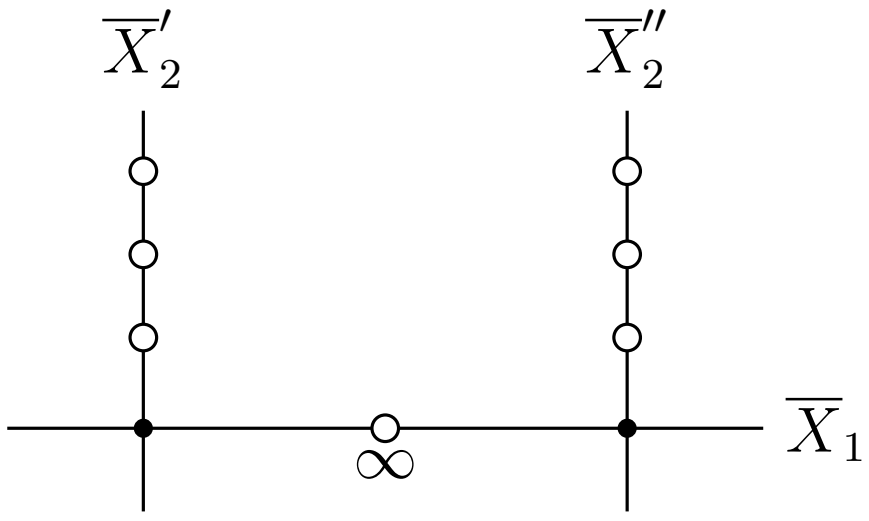
\begin{figure}[ht]
  \centering

\begin{tikzpicture}[line width=0.6pt]
  \draw (-1.6,-0.55) -- (-1.6,2.1) node[above] {$\Xb_2'$};
  \draw (1.6,-0.55) -- (1.6,2.1) node[above] {$\Xb_2''$};
  \draw (-2.5,0) -- (2.5,0) node[right] {$\Xb_1$};
  \fill (-1.6,0) circle[radius=1.8pt];
  \fill (1.6,0) circle[radius=1.8pt];
  \foreach \x in {-1.6,1.6}
    \foreach \y in {0.6,1.15,1.7}
      \draw[fill=white] (\x,\y) circle[radius=2.5pt];
  \draw[fill=white] (0,0) circle[radius=2.5pt] node[below] {$\infty$};
\end{tikzpicture}
  \caption{The special fiber $\X_{E,s}$. Open circles mark the
  specializations of the six roots of $f$ and of $\infty$; filled dots
  mark the nodes.}
  \label{fig:X_L}
\end{figure}

Thus the special fiber $\X_{E,s}$ of the normalized base change $\X_E$ has three components $\Xb_1,\Xb_2',\Xb_2''$, each isomorphic to $\PP^1_{\FF_E}$. The component $\Xb_1$ meets each of $\Xb_2',\Xb_2''$ in one node, and the three roots in each inner disk specialize to distinct smooth points on the corresponding component. The additional marked point $\infty$ specializes to a smooth point on $\Xb_1$, so every component has at least three nodes or marked points. This shows that $\X$ is indeed the model of $X$ stabilized by $B_\varphi\cup\{\infty\}$. See Figure \ref{fig:X_L}. 

The residual action of $\Gal(E/K)$ preserves $\Xb_1$ setwise. The generator $\tau$ preserves each of the disks $D_2',D_2''$, whereas $\sigma$ interchanges them, since $v_E(5\pi)=3/2$. Accordingly, $\sigma$ interchanges the components $\Xb_2'$ and $\Xb_2''$ and the two nodes, while $\tau$ preserves each component and each node. Orienting the two edges from $\Xb_1$ towards $\Xb_2',\Xb_2''$ therefore gives a Galois invariant orientation of the dual graph of $\X_E$. As we verify below, $E$ also resolves $\Y$. By Corollary~\ref{cor:cover_graph}~(ii), this induces a Galois invariant orientation of the dual graph of $\Y_E$, so the induced model $\Y$ satisfies Assumption~\ref{ass:strictly_semistable_no_edge_inversion}. We can now see why we have added the point $\infty$ to the marking defining $\X$. Without it, the component $\Xb_1$ would not be present in $\X_{E,s}$. The dual graph would consist of two vertices connected by one edge, on which the element $\sigma$ would act by inversion. Thus there would be no Galois invariant orientation.

With the orientation chosen as above, the set of outward directed branches $B_E^+\subset \Xb_E$ consists of the two closed points $z',z''\in \Xb_1$  where $\Xb_1$ intersects $\Xb_2',\Xb_2''$. As these two points are swapped by the action of $\Gal(E/K)$, $B_K^+\subset\Xb_K$ consists of the unique point $z$ corresponding to the orbit of $z',z''$.
Explicitly, let $\bar x_1$ be the reduction of $x^2/5$ with respect to
$v_1$; then $\kappa(v_1)=\FF_5(\bar x_1)$. The reduction of $(x^2+5)/5$
is $\bar x_1+1$, which vanishes at both $z'$ and $z''$. Hence
\[
   B_K^+=\{(v_1,\bar v_1)\},
\]
where $\bar v_1$ is the discrete valuation on $\kappa(v_1)$ given by
order of vanishing at $\bar x_1=-1$, normalized by
$\bar v_1(\bar x_1+1)=1$.

To complete the input for the cover method (Remark~\ref{rem:cover_method_input}), we have to choose a Galois extension $L/K$ which resolves $\X$ and the induced model $\Y$. We claim that the quadratic subextension $L:=K(\pi)\subset E$ is such an extension. To prove this claim it suffices to show that $E/K$ resolves $\X$ and $\Y$, as $E/L$ is unramified (Remark \ref{rem:unramified_base_change}). 

We have already seen that $E/K$ resolves $\X$. So by \cite[Proposition 4.5]{superell}, or alternatively the proof of Theorem \ref{thm:admissible_reduction}, any extension $E'/E$ with ramification index $3$ resolves $\Y$. We will show by a direct calculation that this last step is unnecessary and that $E/K$ also resolves $\Y$.  

Using the coordinates $t_1=x/\pi$ and $t_2=(x+2\pi)/\pi^3$ for $\Xb_1$ and $\Xb_2'$, respectively, we find
\begin{equation} \label{eq:example1.1}
\begin{aligned}
   \pi^{-6}f(\pi t_1)&\equiv (t_1^2+1)^3\pmod{\pi},\\
   \pi^{-12}f(-2\pi+\pi^3t_2)&\equiv (t_2+1)^3+4\pmod{\pi}.
\end{aligned}
\end{equation}
Both reductions are nonzero, and the calculation for $\Xb_2''$ follows by conjugation. Thus the orders of $f$ in powers of $\pi$ are $6,12,12$, all divisible by $3$. By \cite[Proposition 4.5 (1)]{superell}, $E/K$ resolves $\Y$, and hence $L/K$ resolves both models. To see this more explicitly, set 
\[
    y_1:= y/5, \quad y_2 := y/5^2.
\]
Substituting into \eqref{eq:example1.1} gives
\begin{equation}\label{eq:example1.2}
\begin{aligned}
   y_1^3 &\equiv (t_1^2+1)^3 \pmod{\pi},\\
   y_2^3 &\equiv t_2^3 + 3t_2^2 + 3 t_2 \pmod{\pi}.
\end{aligned}  
\end{equation}
The first equation is reducible and defines three components of $\Yb_E$ lying over $\Xb_1$, each isomorphic to $\Xb_1\cong\PP^1_{\FF_E}$:
\begin{equation} \label{eq:example1.3}
   \Yb_1':\; y_1=t_1^2+1, \quad \Yb_1'':\; y_1=\zeta_3(t_1^2+1), \quad \Yb_1''':\; y_1=\zeta_3^2(t_1^2+1).
\end{equation}
The second equation in \eqref{eq:example1.2} is irreducible and defines the unique component $\Yb_2'$ of $\Yb_E$ lying over $\Xb_2'$; the other component $\Yb_2''$ is its conjugate by the Galois automorphism $\sigma$. 

\begin{figure}[ht]
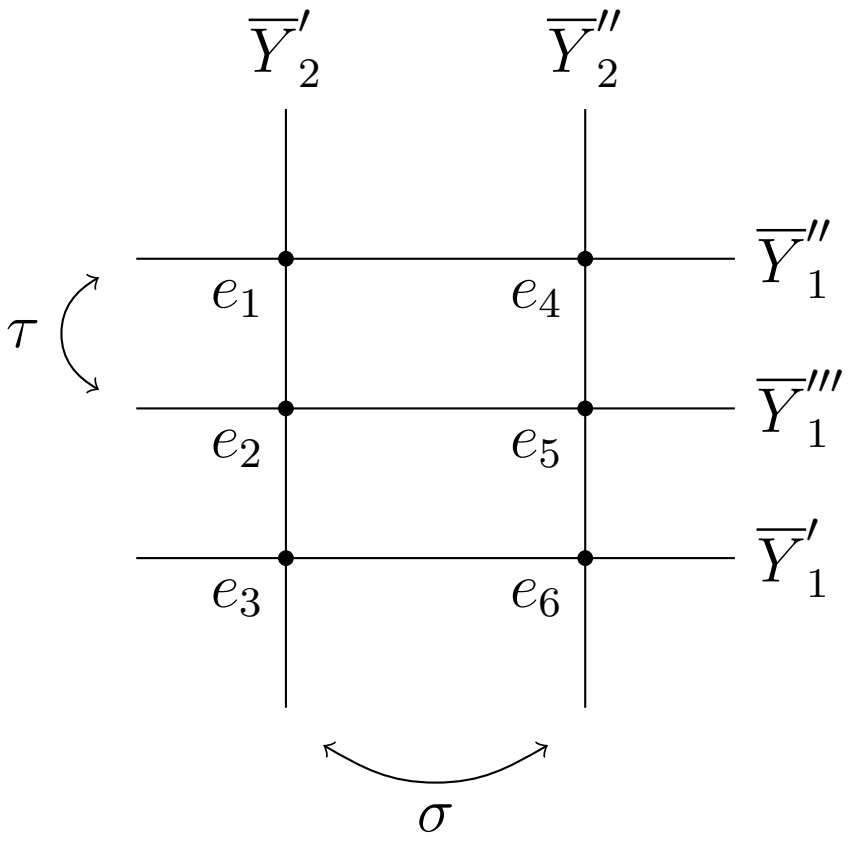

  \begin{minipage}[h]{0.4\textwidth}
    \GAeLPostYbar
  \end{minipage}
  \caption{The special fiber $\Y_{E,s}$ and its Galois action.}
  \label{fig:GAeLPostYbar}
\end{figure}

In $\Y_{E,s}$, each rational component meets each elliptic component
in precisely one node, the three nodes on each elliptic component being
its three points at infinity, indexed by $1,\zeta_3,\zeta_3^2$. There are
no other intersections, so the dual graph has five vertices and six edges. See Figure~\ref{fig:GAeLPostYbar}.

The residual action on $\Y_{E,s}$ is as follows:
\begin{itemize}
  \item $\sigma$ interchanges $\Yb_2'$ and $\Yb_2''$ and preserves
  each of $\Yb_1',\Yb_1'',\Yb_1'''$, on which it acts by
  $t_1\mapsto-t_1$, $y_1\mapsto y_1$;
  \item $\tau$ interchanges $\Yb_1''$ and $\Yb_1'''$ and preserves
  $\Yb_1',\Yb_2',\Yb_2''$. Its action is semilinear: it fixes
  $t_1,t_2,y_1,y_2$ and sends $a\mapsto a^5$ for $a\in\FF_E=\FF_{25}$.
\end{itemize}

We now determine the Weil representations $W_0$ and $W_1$ using the inertia types of Section~\ref{subsec:types}. Let $\chi_1$ be the trivial
character and $\chi_2$ the quadratic character of $L/K$, viewed as characters of $W_{L/K}$. Their restrictions to $I=\langle\sigma\rangle$ represent the two inertia types, both of length one. We choose the arithmetic Frobenius $\phi=\Frob_L$, whose restriction to $E$ is $\tau$; then $\chi_2(\phi)=1$. For $a\in\CC^\times$, let $\psi_a$ denote the unramified character with $\psi_a(\phi)=a$.

Recall that the representation $W_0$ is determined, via Lemma \ref{lem:graph_character}, by the number of vertices and edges of the dual graph $\Delta:=\Delta(\Y_L)$ fixed by the elements $g$ of $\Gal(E/K)$. In particular, the representation $W_0$ factors through $\Gal(E/K)$. From the description of the $\Gal(E/K)$-action on $\Delta$ above we get: 
\begin{equation} \label{eq:W0_traces_table}
\begin{array}{c|rrrr}
  g & 1 & \sigma & \tau & \sigma\tau \\
  \hline
  \text{fixed edges} & 6 & 0 & 2 & 0 \\
  \text{fixed vertices} & 5 & 3 & 3 & 1 \\
  \Tr(g\mid W_0) & 2 & -2 & 0 & 0
\end{array}
\end{equation}
Alternatively, the traces $\Tr(g\mid W_0)$ can be computed from the curves $\Yb_M$, for $M=E^{\langle g\rangle}$, using Lemma \ref{lem:orbit_count} and Lemma \ref{lem:branch_orbits}. 

The columns for $g=1$ and $g=\sigma$ show that the character of the restriction of $W_0$ to the inertia subgroup $I$ is equal to $2\cdot\chi_2|_I$. By Proposition \ref{prop:types} we have
\[
    W_0 \cong \chi_2\otimes\Psi,
\] 
where $\Psi$ is semisimple and unramified of dimension $2$. So $\Psi=\psi_a\oplus\psi_b$ for two complex numbers $a,b\in\CC$. Using Lemma \ref{lem:reconstruct_Psi} and \eqref{eq:W0_traces_table} we get
\[
   a + b = \Tr\Psi(\phi) = \frac{1}{2}\Big( \chi_2(\tau)\Tr(\tau|W_0) + \chi_2(\sigma\tau)\Tr(\sigma\tau|W_0)\Big) = 0
\]
and 
\[
   a^2 + b^2 = \Tr\Psi(\phi^2) = \frac{1}{2}\Big( \chi_2(1)\Tr(1|W_0) + \chi_2(\sigma)\Tr(\sigma|W_0)\Big) = 2.
\]
It follows that $\{a,b\}=\{1,-1\}$, and so 
\begin{equation} \label{eq:W0_result}
   W_0\cong\chi_2\otimes(\psi_1\oplus\psi_{-1}).
\end{equation}

Let us now compute $W_1$. As for $W_0$, we do not strictly follow the algorithm developed in \S \ref{sec:computing_WD_representation}, but rather use the explicit description of the action of $\Gal(E/K)$ on the curve $\Yb_E$. It is clear that only the components $\Yb_2'$ and $\Yb_2''$  of genus one can contribute to $W_1$; we can ignore the components $\Yb_1',\Yb_1'',\Yb_1'''$. 

Using the coordinates $t_2,y_2$ on $\Yb_2'$ and their $\sigma$-conjugates on $\Yb_2''$, both these components are obtained by base change to $\FF_E=\FF_{25}$ from the smooth plane cubic
\[
   C:\quad y_2^3=t_2^3+3t_2^2+3t_2
\]
over $\FF_K=\FF_5$; see \eqref{eq:example1.2}. Indeed, the computation leading to the second row of \eqref{eq:example1.2}, which takes place over the field $L=K(\pi)$, shows that $C$ is isomorphic to each of the two components of $\Yb_L$ of genus one (note that $\Yb_E=\Yb_L\otimes_{\FF_K}\FF_E$). Inertia interchanges these two copies of $C$, and so the curve $\Yb_K=\Yb_L/I$ has one copy of $C$ as its unique component of positive genus. The element $\phi$ preserves each of the two copies of $C$ and acts on each as arithmetic $\FF_K$-Frobenius. Hence, with $\Psi:=H^1_W(C\otimes_{\FF_5}k)$ viewed as an unramified Weil representation, we have
\begin{equation} \label{eq:W1_result1}
   W_1\cong(\chi_1\otimes\Psi)\oplus(\chi_2\otimes\Psi).
\end{equation}
Since cubing is bijective on $\FF_5$, the curve $C$ has five affine $\FF_5$-points and one point at infinity. Thus the characteristic polynomial of arithmetic Frobenius on $\Psi$ is $T^2+1/5$. Let $\alpha_1=-i/\sqrt{5}$ and $\alpha_2=i/\sqrt{5}$ be its roots. Then
\begin{equation} \label{eq:W1_result2}
   \Psi\cong\psi_{\alpha_1}\oplus\psi_{\alpha_2}.
\end{equation}

The formulas \eqref{eq:W0_result}, \eqref{eq:W1_result1}, \eqref{eq:W1_result2} give the inertia type decompositions of both Weil representations, with $\dim W_0=2$ and $\dim W_1=4$. By
Corollary~\ref{cor:weight-monodromy}, the Weil--Deligne representation is
\[
   \WD(V_\ell)\cong W_1\oplus\bigl(W_0\otimes{\rm sp}_2\bigr),
\]
of dimension $8$ and monodromy rank $2$. Its conductor exponent is $6$, its Swan conductor is $0$, and its local Euler polynomial is $1+5T^2$.

\bigskip
The computation can also be performed directly from the equation using our SageMath implementation~\cite{WDcurvesCode}. The high-level interface constructs the required model, outgoing branches and resolving extension automatically from the superelliptic equation. Here $\QQ$, equipped with its $5$-adic valuation, represents the local field $K=\QQ_5$. With the package installed and Magma available for the local Galois computations, we obtain the following Sage session:
\begin{verbatim}
sage: from wd_representations_of_curves import (
....:     weil_deligne_from_superelliptic)
sage: R.<x> = QQ[]
sage: f = x^6 + 15*x^4 + 75*x^2 + 62625
sage: WD, data = weil_deligne_from_superelliptic(
....:     QQ.valuation(5), f, 3)
sage: WD
Weil-Deligne representation of dimension 8
sage: WD.conductor_exponent()
6
sage: P.<T> = QQ[]
sage: P(WD.local_euler_polynomial())
5*T^2 + 1
sage: data['verification'], len(data['fields'])
('full', 5)
\end{verbatim}
The dictionary \texttt{data} contains additional information about the computation. For instance, the auxiliary fields $M/K$ are recorded in \texttt{data['fields']}, and the subgroup/field pairs $(H,M)$ in \texttt{data['queries']}. The entry \texttt{data['verification']} reports the verification status of the intermediate fields. Full verification certifies the identification of the auxiliary fields with the prescribed local fixed fields. This is necessary because their construction relies on finite-precision local arithmetic. For a more detailed output see the
\href{https://github.com/swewers/weil-deligne-code/blob/main/notebooks/01_section_5_1.ipynb}{companion notebook for this example}.

The implementation strictly follows the algorithm developed in \S \ref{sec:computing_WD_representation} and \S \ref{sec:covers_of_projective_line}. In particular, the splitting field $E/K$ is chosen as the resolving extension, whereas the computation above uses the smaller resolving extension $L/K$. Consequently, the implementation chooses its Artin representatives among the characters of $\Gal(E/K)\cong C_2\times C_2$, and hence the explicit representations of $W_0$ and $W_1$ obtained look different from ours. The details are explained in the notebook. 

To determine the inertia characters, the implementation uses the auxiliary fields $M=E$ and $M=E^I=K(\zeta_3)$, corresponding to the subgroups $1$ and $I=\langle\sigma\rangle$. The occurring inertia types have length $1$, and each nonzero unramified factor has dimension $2$. The implementation therefore requests traces at $\phi^r h$ for $r=1,2$ and $h=1,\sigma$, following Corollary~\ref{cor:finite_trace_reconstruction}. The corresponding fields are
\[
   M_{r,h}:=(E^\nr)^{\overline{\langle\phi^r h\rangle}}.
\]
These four fields used for the Frobenius traces are $L=K(\sqrt{5})$, $K(\sqrt{10})$, $E$, and $K(\sqrt[4]{50})$. Together with $K(\zeta_3)$ from the inertia computation, they give the five fields recorded in \texttt{data['fields']}.

By Remark~\ref{rem:auxiliary_fields}, the reduction over $E$ can be obtained from that over $L$, since $\Yb_E=\Yb_L\otimes_{\FF_K}\FF_E$. Likewise, $K(\zeta_3)/K$ is unramified, so its reduction is obtained from that over $K$ by extending the residue field. To understand why our own computation could also omit $K(\sqrt{10})$ and $K(\sqrt[4]{50})$, note that $\phi$ and $\sigma$ commute and so $(1+\sigma)/2$ is a Frobenius invariant projection from $W_j$ onto $W_j^I$, for $j=0,1$. Hence
\[
   \Tr(\phi^r\sigma\mid W_j)
   =2\Tr(\phi^r\mid W_j^I)-\Tr(\phi^r\mid W_j).
\]
The traces on the right can be obtained from the reductions over $K$ and $L$, respectively, using finite residue-field extensions for higher Frobenius powers. For $r=1,2$, the left-hand side gives precisely the traces for which the implementation uses $K(\sqrt{10})$ and $K(\sqrt[4]{50})$, respectively. The current implementation does not yet exploit these shortcuts when choosing its auxiliary fields.

\subsection{\texorpdfstring{A hyperelliptic curve over $\QQ_2$}{A hyperelliptic curve over Q2}}
\label{subsec:example2}

Let $K:=\QQ_2$ and consider the hyperelliptic curve of genus $2$,
\[
   Y:\quad y^2=f(x):=x^5-8x^4-22x^3-116x^2+41x-4,
\]
with the degree-two cover $\varphi:Y\to X:=\PP^1_K$ given by $x$. So we are in Cases (b) and (c) of Assumption \ref{ass:phi}. To compute the stable reduction of $Y$ and hence its Weil--Deligne representation, we have to find a potentially $\varphi$-semistable model $\X$ of $X$ such that $\Delta_\X$ has a Galois invariant orientation, and a finite Galois extension $L/K$ which resolves both $\X$ and the induced model $\Y$ of $Y$.

Here we will simply supply the model $\X$ without explaining how we found it. The subsequent calculations will show that $\X$ is indeed potentially $\varphi$-semistable.\footnote{The computation was done with the Sage package~\cite{MCLF}. Alternatively, we could have used the methods of \cite{GPHyperell} or \cite{FioreYelton}.}  Put $g=x^2+14x+11$. We define three inductive valuations $v_1,v_2,v_3$ as the boundary valuations of the discoids
\[
   D_1:=\{v\mid v(g)\geq3\},\quad
   D_2:=\{v\mid v(g)\geq7/2\},\quad
   D_3:=\{v\mid v(g)\geq11/2\},
\]
extended to $F_X=K(x)$. We define $\X$ as the model of $X$ with $V(\X)=\{v_1,v_2,v_3\}$, and $\Y$ as the induced model of $Y$. We also define a marking $S\subset X$ as the zero locus of the polynomial
\[
    h := x^2+6x+3.
\]
The marking $S$ plays the role of a ``partial rigidification'' and source of the resolving extension.
As we will see below, the model $\X$ separates the marking $S$, but it does not separate the branch locus $B_\varphi$ of $\varphi$ (which consists of the zero locus of $f$ and $\infty$), violating one of the assumptions of Corollary \ref{cor:cover_graph}. 

Let $T:=\varphi^{-1}(S)\subset Y$ be the inverse image of the marking $S$ defined by the polynomial $h$, and let $L/K$ be the splitting field of $T$. Explicitly, eliminating $x$ from the system of equations $y^2-f(x)=h(x)=0$ and then solving for $x$ yields the two equations 
\[
   y^4+12032y^2+704512=0, \quad x=(y^2-1280)/2432.
\]
This shows that $L/K$ is the splitting field of the first, quartic equation. This extension is totally ramified of degree $8$, with $\bar G:=\Gal(L/K)\cong D_4$. It contains the subfield $L_0:=K(\sqrt{6})$, which is the splitting field of $h$. Indeed, setting $s:=\sqrt6$, the two roots of $h$ are $\beta_1=-3+s$ and $\beta_2=-3-s$. We claim that $\X$ is potentially $\varphi$-semistable, and that $L/K$ resolves the models $\X$ and $\Y$.

\begin{figure}[ht]
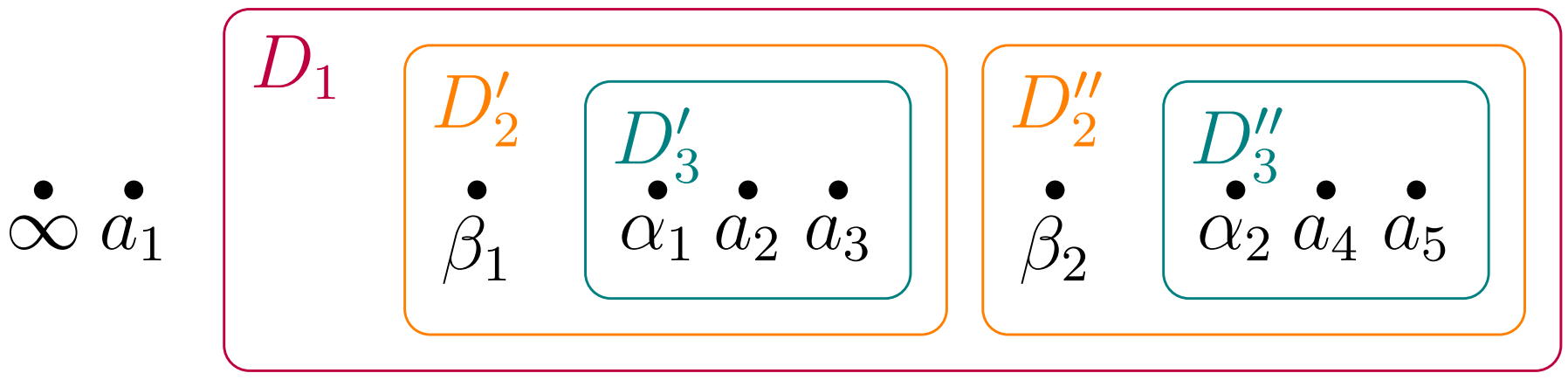

  \centering
  \begin{minipage}{0.8\textwidth}
    \CtenBranchLocusDiskoid
  \end{minipage}
  \caption{The discoids after geometric base change.}
  \label{fig:hyperelliptic_discoids}
\end{figure}

It is easy to see that $g\in K[x]$ splits over $L$, and its roots $\alpha_1,\alpha_2\in L$ have distance
\[
  v_{L}(\alpha_1-\alpha_2)=3/2.
\] 
It follows that the discoid $D_1$ remains a single disk of radius $3/2$ over $L$. On the other hand, $D_2$ and $D_3$ each split into two disks, of radius $2$ and $4$, respectively. Let $D_2'$ (resp.\ $D_3'$) be the component of $D_{2,L}$ (resp.\ $D_{3,L}$) containing $\alpha_1$, and $D_2'',D_3''$ the other components containing $\alpha_2$. After reordering, we may assume that
\[
   v_{L}(\alpha_1-\beta_1)=v_{L}(\alpha_2-\beta_2) = 2, \quad v_{L}(\alpha_1-\beta_2)=v_{L}(\alpha_2-\beta_1) = 3/2. 
\]
It follows that 
\[
     \beta_1\in D_2'\backslash D_3', \quad \beta_2\in D_2''\backslash D_3''. 
\]
Finally, the polynomial $f$ also splits over $L$. After  reordering, one root $a_1$ lies outside of $D_2$, two roots $a_2,a_3$ lie in the disk $D_3'$ and two roots $a_4,a_5$ lie in $D_3''$. See Figure~\ref{fig:hyperelliptic_discoids}.

\begin{figure}[ht]
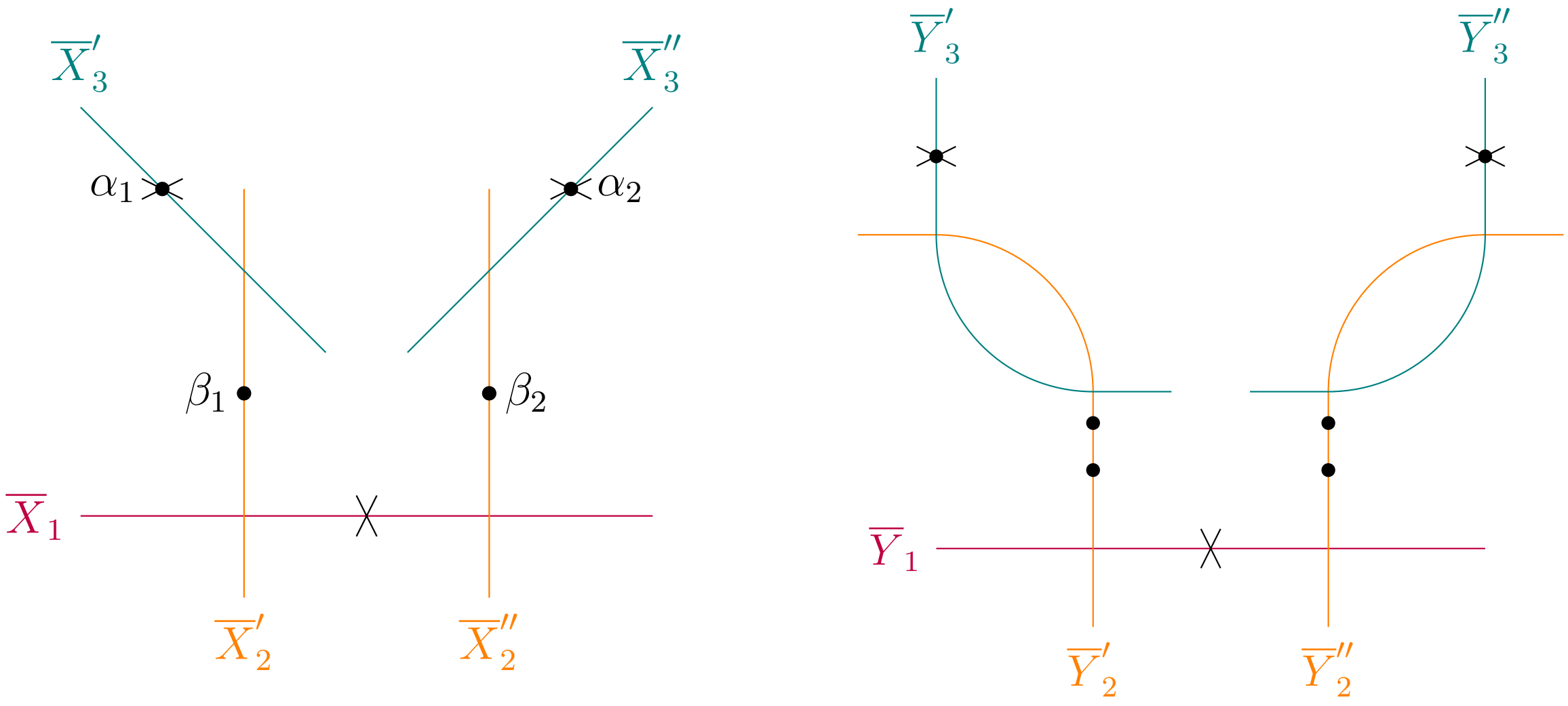

  \centering
  \begin{minipage}{0.47\textwidth}
    \CtenXbar
  \end{minipage}\hfill
  \begin{minipage}{0.47\textwidth}
    \CtenYbar
  \end{minipage}
  \caption{The geometric special fibers of $\X_L$ (left) and $\Y_L$ (right).
  Short strokes mark specializations
  of branch points.}
  \label{fig:hyperelliptic_fibres}
\end{figure}

The description above shows that the special fiber $\X_{L,s}$ is semistable and consists of $5$ components $\Xb_1,\Xb_2',\Xb_2'',\Xb_3',\Xb_3''$, each isomorphic to $\PP^1_{\FF_L}$, and connected to each other as indicated in Figure~\ref{fig:hyperelliptic_fibres}. We have also indicated the points to which the roots of $f,g,h$ specialize (the specializations of the branch points, i.e.\ the roots of $f$ and $\infty$, are indicated by small strokes instead of dots). We conclude that the model $\X$ is potentially semistable and resolved by $L/K$. 

\medskip
We now show directly that $\Y_L$ is semistable.

Let $v_1,v_2',v_2'',v_3',v_3''$ be the valuations on $F_{X_L}=L(x)$ corresponding to the disks $D_1$, $D_2'$,$D_2''$, $D_3'$, $D_3''$ (for simplicity, our notation does not reflect that these objects are the base change to $L$ of an object previously defined over a subfield). By an explicit computation, using the equation $y^2=f(x)$, one shows that each of these valuations has a unique extension to $F_{Y_L}$, which we denote by $w_1,w_2',w_2'',w_3',w_3''$. Moreover, each of these $5$ extensions of valuations $w/v$ is weakly unramified and its extension of residue fields has degree $2$. We indicate how to check this for $v_1$, $v_2'$ and $v_3'$. Set
\[
   t_1=\frac{x-\beta_1}{2s},\qquad t_2=\frac{x-\beta_1}{4}, \qquad t_3 = \frac{x-\alpha_1}{16}.
\]
These are parameters for the disks $D_1$, $D_2'$ and $D_3'$. Substitution into the equation $y^2=f(x)$, followed by translations and rescalings of $y$, gives the normalized residue equations
\begin{equation} \label{eq:example2.1}
   u_1^2=\bar t_1,\qquad u_2^2+u_2=\bar t_2,  \quad u_3^2+u_3=1+\bar t_3^{-1}.
\end{equation}
These define residue extensions of degree $2$ for the extensions $w_1/v_1$, $w_2'/v_2'$ and $w_3'/v_3'$. The other two cases follow by conjugation. Thus $\Y_{L,s}$ is reduced and $\Y_L$ is permanent (Remark~\ref{rem:potentially_semistable_model}).

Let $\Yb_1,\Yb_2',\Yb_2'',\Yb_3',\Yb_3''$ be the components corresponding to $w_1,w_2',w_2'',w_3',w_3''$. Their normalizations have genus $0$. The first residue map $\Yb_1\to\Xb_1$ is purely inseparable. The map over $\Xb_2'$ is branched only at
$\bar t_2=\infty$, the node meeting $\Xb_1$; the map over $\Xb_3'$ is branched only at
$\bar t_3=0$, the specialization of $\alpha_1$. The conjugate statements hold on the other arm.

To complete the proof that $\Y_L$ is semistable, we base change the special fibers to $k$ and compute the arithmetic genus via the normalization map
\[
    q:\Yb_L=(\Y_{L,s})^\sim \longrightarrow \Y_{L,s},
\]
as in \cite[Proposition~2.5(iii)]{ArzdorfWewers}. Since $\Yb_L$ consists of $5$ components which are smooth of genus $0$, we get
\begin{equation}
   \dim_k H^1(\Y_{L,s},\OO_{\Y_{L,s}}) = 1 - 5 + \delta = \delta - 4,
\end{equation}
where 
\[
   \delta = \dim_k H^0(q_*\OO_{\Yb_L}/\OO_{\Y_{L,s}})
\]
is the contribution coming from the singularities of $\Y_{L,s}$. The going-down argument in the proof of Lemma~\ref{lem:technical1} shows that every geometric point on $\Y_{L,s}$ lying over a node of $\X_{L,s}$ has at least two geometric branches, with branches on distinct components of $\Yb_L$. Since $\Y_{L,s}$ has arithmetic genus $2$, we have $\delta=6$. The residue maps give twelve branches above the nodes of $\X_{L,s}$; since every image has at least two branches and a point with $m$ branches contributes at least $m-1$ to $\delta$, these have exactly six images. Each therefore contributes exactly $1$ to $\delta$. We conclude from \cite[Proposition~2.5(i),(ii)]{ArzdorfWewers} that each geometric point on $\Y_{L,s}$ lying over a node of $\X_{L,s}$ is a node, and that there are no other singularities. Thus $\Y_L$ is semistable.

Orienting the dual graph of $\X_L$ away from $\Xb_1$ gives a Galois invariant
orientation. The description of the nodes above shows that this induces a
Galois invariant orientation of the dual graph of $\Y_L$, and that the
outgoing branches upstairs are precisely the inverse images of the outgoing
branches downstairs. In particular,
\[
   B^+_{Y,K}=\overline\varphi_K^{-1}(B^+_{X,K}).
\]

\medskip
We can now proceed to compute the two Weil representations $W_0$ and $W_1$. The second part is trivial: since all components of $\Yb_L$ have genus zero, we have
\[
   W_1=0. 
\]
To compute $W_0$ we follow the two-step method of \S\ref{subsec:computing_Weil_representations}. Consider the specialization $\bar T$ of the marking $T$. Its four points are distinct, with two on each of $\Yb_2'$ and $\Yb_2''$. Since $L=K(T)$, the action of $I=\bar G$ on $\bar T$ is faithful and identifies $I$ with the dihedral permutation group on these four points.

An element of the subgroup $\Gal(L/L_0)\subset\bar{G}:=\Gal(L/K)$ exchanging the two marked points on one component, say $\Yb_2'$, induces the nontrivial automorphism of the separable double cover $\Yb_2'\to\Xb_2'$. It therefore also exchanges the two nodes joining $\Yb_2'$ to $\Yb_3'$, reversing the associated cycle of $\Delta$. On the other hand, an element of $\bar{G}$ which induces the nontrivial automorphism of $L_0/K$ permutes the two roots $\beta_1,\beta_2$ of $h$ and thus also the two components $\Yb_2'$ and $\Yb_2''$. The dihedral action on $\bar T$ thus gives independent reversals of the two cycles, together with their interchange. Consequently, $H^1(\Delta)$ is the irreducible two-dimensional representation of $I$. This determines its inertia type (Definition~\ref{def:types}). Hence (Lemma~\ref{lem:types1})
\[
   W_0\cong\rho\otimes\psi,
\]
where $\rho$ is the irreducible two-dimensional representation of $\bar G$,
inflated to the Weil group $W_{L/K}$ (\S\ref{subsec:types}), and $\psi$ is unramified.

To determine $\psi$, let $\phi_L$ be arithmetic Frobenius over $L$ (denoted $\Frob_L$ in \S\ref{subsec:types}). The two nodes on each outer arm have residue equation $u^2+u+1=0$, so $\phi_L$ exchanges them and reverses both cycles. Thus $\phi_L$ acts as $-1$ on $W_0$, whereas $\rho(\phi_L)=1$. Since $L/K$ is totally ramified, $\phi_L$ has Frobenius degree one. Therefore $\psi=\psi_{-1}$, and
\[
   W_0\cong\rho\otimes\psi_{-1}.
\]
This completes the computation of the Weil--Deligne representation
\[
   \WD(Y/K) = W_0\otimes{\rm sp}_2.
\]
The lower ramification groups of $L/K$ are
\[
   \bar G_0=\bar G_1=\bar G,\quad
   \bar G_2=\bar G_3\cong C_2^2,\quad
   \bar G_4=\bar G_5=Z(\bar G),\quad \bar G_6=1.
\]
The local Euler polynomial is $1$, the conductor exponent is $14$ and the Swan conductor is $10$.

\bigskip
We can check this calculation with the implementation. Unlike in \S\ref{subsec:example1}, we supply the extension $F_Y/F_X$, the model $\X$ and the resolving extension $L/K$ before the start of the computation. Substituting $y=8T$ in the quartic defining $L$ gives the slightly simpler splitting polynomial $T^4+188T^2+172$.

\medskip
\begin{verbatim}
sage: from wd_representations_of_curves.covers import (
....:     weil_deligne_representation_of_cover)
sage: from wd_representations_of_curves.models_of_projective_line \
....:     import ModelOfProjectiveLine
sage: from wd_representations_of_curves.galois_data import (
....:     LocalGaloisData)
sage: R.<x> = QQ[]
sage: f = x^5 - 8*x^4 - 22*x^3 - 116*x^2 + 41*x - 4
sage: g = x^2 + 14*x + 11
sage: v_K = QQ.valuation(2)
sage: v = GaussValuation(R, v_K).augmentation(x+1, 1/2)
sage: F_X = FunctionField(QQ, 'x')
sage: V = [F_X.valuation(v.augmentation(g, a))
....:      for a in (3, 7/2, 11/2)]
sage: model = ModelOfProjectiveLine(V)
sage: S.<y> = F_X[]
sage: F_Y = F_X.extension(y^2 - F_X(f), 'y')
sage: P.<T> = QQ[]
sage: q = T^4 + 188*T^2 + 172
sage: oracle = LocalGaloisData(2, q, precision=240)
sage: WD, data = weil_deligne_representation_of_cover(
....:     (QQ, v_K), F_Y.coerce_map_from(F_X), model, oracle,
....:     cover_hypothesis='degree_at_most_p', geometry='supplied',
....:     separates_branch_locus=False, verification='full')
sage: WD
Weil-Deligne representation of dimension 4
sage: WD.conductor_exponent(), WD.swan_conductor()
(14, 10)
sage: P(WD.local_euler_polynomial())
1
sage: data['verification'], len(data['fields'])
('full', 12)
\end{verbatim}

\medskip
The returned representations $W_1=0$ and
$W_0\cong\rho\otimes\psi_{-1}$ agree with the computation above. The general algorithm determines the inertia character from reductions over $L^J$, for representatives $J$ of the conjugacy classes of cyclic subgroups of $I$. It then determines the one-dimensional unramified factor from traces of $\phi h$ for $h\in I$, using the corresponding auxiliary fields as in
\S\ref{subsec:example1}. Our hand calculation obtains the same information from the action on $\bar T$ and the pairwise exchange of the outer nodes. The
\href{https://github.com/swewers/weil-deligne-code/blob/main/notebooks/02_section_5_2.ipynb}{companion notebook for this example}
gives the detailed output and checks this comparison.

On our test installation, the computation took just over six minutes, reflecting the cost of constructing and certifying the twelve auxiliary field extensions and computing the normalized components and outgoing branches over them. The implementation does not use the explicit action on residual curves, and thus cannot use some of the arguments which make our own calculation much shorter, a phenomenon we have already observed with the first example in \S \ref{subsec:example1}.

The current implementation is not yet optimized and can be slow.
The examples above illustrate opportunities to reduce the number of
computations over auxiliary fields; see Remark~\ref{rem:auxiliary_fields}.
We plan to improve performance and integrate the implementation more
closely with the Sage package~\cite{MCLF}, so that its reduction
algorithms can supply the geometric input automatically for the
classes of curves they cover.

\vspace{2ex}\noindent
{\bf Data and code availability statement:}
The SageMath implementation and companion notebooks for the computations in
Section~\ref{sec:examples} are available at
\url{https://github.com/swewers/weil-deligne-code}~\cite{WDcurvesCode}.
The notebooks contain the input data and commands needed to reproduce the
examples; installation and usage instructions are provided in the repository.

\vspace{2ex}\noindent
{\bf Conflict of interest statement:}
The authors declare that they have no conflict of interest.

\vspace{2ex}\noindent
{\bf Use of artificial intelligence:}
The authors used generative AI tools, including ChatGPT and Codex (OpenAI),
in various model versions, to improve the exposition,
proofread and critically review the manuscript, search the literature, and
explore mathematical ideas. The accompanying SageMath code was written almost
entirely by AI systems, based on this article and following detailed
instructions from the authors. AI tools were also used to debug the code.
The authors have checked all mathematical arguments, computational results
and references, reviewed the accompanying code, and take full responsibility
for the article and software.

\begingroup
\raggedright
\bibliographystyle{plain} \bibliography{references}

\begin{thebibliography}{10}

\bibitem{ArzdorfWewers}
Kai Arzdorf and Stefan Wewers.
\newblock Another proof of the semistable reduction theorem.
\newblock Preprint, arXiv:1211.4624, 2012.

\bibitem{WDcurvesCode}
Irene~I. Bouw, Giovanni Bruno, Stefan Wewers, and Xiaodong Zhang.
\newblock {Weil--Deligne} representations of curves: {SageMath} implementation.
\newblock \url{https://github.com/swewers/weil-deligne-code}, 2026.
\newblock Version of December 1, 2026, commit
  \href{https://github.com/swewers/weil-deligne-code/tree/5d28a978c8efc3ac64fd5237a16654c09d43e7bd}{\texttt{5d28a97}}.

\bibitem{WeilRep}
Irene~I. Bouw, Duc~Khoi Do, and Stefan Wewers.
\newblock Computing the {W}eil representation of a superelliptic curve.
\newblock {\em Indagationes Mathematicae}, 35(4):708--727, 2024.

\bibitem{superell_preprint}
Irene~I. Bouw and Stefan Wewers.
\newblock Computing {$L$}-functions and semistable reduction of superelliptic
  curves.
\newblock preprint version of \cite{superell}, arXiv:1211.4459v3.

\bibitem{superell}
Irene~I. Bouw and Stefan Wewers.
\newblock Computing {$L$}-functions and semistable reduction of superelliptic
  curves.
\newblock {\em Glasg. Math. J.}, 59(1):77--108, 2017.

\bibitem{BH}
Colin~J. Bushnell and Guy Henniart.
\newblock {\em The Local {L}anglands Conjecture for {$GL(2)$}}, volume 335 of
  {\em Grundlehren der mathematischen Wissenschaften}.
\newblock Springer-Verlag, 2006.

\bibitem{MagmaLocalGalois}
{Computational Algebra Group, University of Sydney}.
\newblock {Magma} handbook: Creating {Galois} representations.
\newblock \url{https://magma.maths.usyd.edu.au/magma/handbook/text/627}.
\newblock Accessed December 15, 2026.

\bibitem{Nirvana}
Nirvana Coppola.
\newblock Wild {G}alois representations: elliptic curves over a $2$-adic field
  with non-abelian inertia action.
\newblock {\em Int. J. Number Theory}, 16(6):1199--1208, 2020.

\bibitem{CoppolaWildCyclic26}
Nirvana Coppola.
\newblock Wild {Galois} representations: elliptic curves with wild cyclic
  reduction.
\newblock {\em Research in Number Theory}, 12, 2026.
\newblock Article 49.

\bibitem{SGA7II}
Pierre Deligne and Nicholas~M. Katz.
\newblock {\em Groupes de monodromie en g\'eom\'etrie alg\'ebrique. {II}},
  volume 340 of {\em Lecture Notes in Mathematics}.
\newblock Springer-Verlag, 1973.
\newblock S\'eminaire de G\'eom\'etrie Alg\'ebrique du Bois-Marie 1967--1969.

\bibitem{DeligneMumford69}
Pierre Deligne and David Mumford.
\newblock The irreducibility of the space of curves of given genus.
\newblock {\em Publ.\ Math.\ IHES}, 36:75--109, 1969.

\bibitem{Deschamps81}
Mireille Deschamps.
\newblock R\'eduction semi-stable.
\newblock In Lucien Szpiro, editor, {\em S\'eminaire sur les pinceaux de
  courbes de genre au moins deux}, number~86 in Ast\'erisque, pages 1--34.
  Soci\'et\'e math\'ematique de France, 1981.

\bibitem{DokchitserModels21}
Tim Dokchitser.
\newblock Models of curves over {DVRs}.
\newblock {\em Duke Math. J.}, 170(11):2519--2574, 2021.

\bibitem{DD}
Tim Dokchitser and Vladimir Dokchitser.
\newblock Euler factors determine local {W}eil representations.
\newblock {\em J. Reine Angew. Math.}, 717:35--46, 2016.

\bibitem{DokchitserDokchitserQuotients18}
Tim Dokchitser and Vladimir Dokchitser.
\newblock Quotients of hyperelliptic curves and {\'e}tale cohomology.
\newblock {\em Q. J. Math.}, 69(2):747--768, 2018.

\bibitem{DokchitserDokchitser25}
Tim Dokchitser and Vladimir Dokchitser.
\newblock Character formula for {W}eil representations in terms of {F}robenius
  traces.
\newblock In Dominik Bullach and Daniel~Mac\'{i}as Castillo, editors, {\em
  Arithmetic of {$L$}-Functions}, volume~20 of {\em EMS Series of Congress
  Reports}, pages 101--111. EMS Press, 2025.

\bibitem{DokchitserDokchitserMaistretMorgan23}
Tim Dokchitser, Vladimir Dokchitser, C{\'e}line Maistret, and Adam Morgan.
\newblock Arithmetic of hyperelliptic curves over local fields.
\newblock {\em Math. Ann.}, 385:1213--1322, 2023.

\bibitem{DokchitserDokchitserMorgan21}
Tim Dokchitser, Vladimir Dokchitser, and Adam Morgan.
\newblock Tate module and bad reduction.
\newblock {\em Proc. Amer. Math. Soc.}, 149(4):1361--1372, 2021.

\bibitem{FioreYelton}
Leonardo Fiore and Jeffrey Yelton.
\newblock Clusters and semistable models of hyperelliptic curves in the wild
  case.
\newblock Preprint,
  \href{https://arxiv.org/abs/2207.12490v4}{arXiv:2207.12490v4}, 2023.

\bibitem{GPHyperell}
Tim Gehrunger and Richard Pink.
\newblock Reduction of hyperelliptic curves in residue characteristic {$2$}.
\newblock {\em Journal of Number Theory}, 281:429--491, 2026.

\bibitem{HarrisMumford82}
Joe Harris and David Mumford.
\newblock On the {Kodaira} dimension of the moduli space of curves.
\newblock {\em Invent.\ Math.}, 67:23--86, 1982.

\bibitem{Hartshorne}
Robin Hartshorne.
\newblock {\em Algebraic Geometry}, volume~52 of {\em Graduate Texts in
  Mathematics}.
\newblock Springer-Verlag, New York, 1977.

\bibitem{HelminckNewtonPuiseux}
Paul~Alexander Helminck.
\newblock A generalization of the {Newton--Puiseux} algorithm for coverings of
  semistable models.
\newblock Preprint, \url{https://arxiv.org/abs/2007.09449v2}, 2021.

\bibitem{KatzMazur}
Nicholas~M. Katz and Barry Mazur.
\newblock {\em Arithmetic moduli of elliptic curves}.
\newblock Princeton Univ.\ Press, 1985.

\bibitem{Knudsen83}
Finn~F. Knudsen.
\newblock The projectivity of the moduli space of stable curves, {II}: The
  stacks {$M_{g,n}$}.
\newblock {\em Math.\ Scand.}, 52(2):161--199, 1983.

\bibitem{LamNoncommutativeRings}
T.~Y. Lam.
\newblock {\em A First Course in Noncommutative Rings}, volume 131 of {\em
  Graduate Texts in Mathematics}.
\newblock Springer-Verlag, New York, 2 edition, 2001.

\bibitem{LehrMatignon}
Claus Lehr and Michel Matignon.
\newblock Wild monodromy and automorphisms of curves.
\newblock {\em Duke Mathematical Journal}, 135(3):569--586, 2006.

\bibitem{LiuLorenzini99}
Qing Liu and Dino Lorenzini.
\newblock Models of curves and finite covers.
\newblock {\em Compositio Math.}, 118:61--102, 1999.

\bibitem{MilneEC}
James~S. Milne.
\newblock {\em \'Etale Cohomology}.
\newblock Princeton Univ.\ Press, 1980.

\bibitem{MilneLEC}
James~S. Milne.
\newblock Lectures on {\'e}tale cohomology.
\newblock \url{http://www.jmilne.org/math/CourseNotes/LEC.pdf}, 2008.

\bibitem{OssenThesis}
Ole Ossen.
\newblock {\em Semistable reduction of covers of degree {$p$}}.
\newblock PhD thesis, Ulm University, 2024.
\newblock \url{https://doi.org/10.18725/OPARU-53190}.

\bibitem{Raynaud3pt}
Michel Raynaud.
\newblock Sp\'{e}cialisation des rev\^{e}tements en caract\'{e}ristique
  {$p>0$}.
\newblock {\em Ann. Sci. \'{E}cole Norm. Sup. (4)}, 32(1):87--126, 1999.

\bibitem{Rohrlich}
David~E. Rohrlich.
\newblock Elliptic curves and the {W}eil-{D}eligne group.
\newblock In {\em Elliptic curves and related topics}, volume~4 of {\em CRM
  Proceedings Lecture Notes}, pages 125--157, 1994.

\bibitem{RuthModels}
Julian R{\"u}th.
\newblock {\em Models of Curves and Valuations}.
\newblock PhD thesis, Universit{\"a}t Ulm, 2014.
\newblock \url{https://doi.org/10.18725/OPARU-3275}.

\bibitem{SchwegeleSternWewers26}
Max Schwegele, Kletus Stern, and Stefan Wewers.
\newblock Semistable reduction of smooth quartics.
\newblock Preprint, \href{https://arxiv.org/abs/2606.13863}{arXiv:2606.13863},
  2026.

\bibitem{SerreTrees}
Jean-Pierre Serre.
\newblock {\em Trees}.
\newblock Springer-Verlag, Berlin--New York, 1980.
\newblock Translated from the French by John Stillwell.

\bibitem{stacks-project}
The {Stacks Project Authors}.
\newblock \textit{Stacks Project}.
\newblock \url{https://stacks.math.columbia.edu}, 2018.

\bibitem{TateFiniteFields}
John Tate.
\newblock Endomorphisms of abelian varieties over finite fields.
\newblock {\em Inventiones Mathematicae}, 2:134--144, 1966.

\bibitem{Tate}
John Tate.
\newblock Number theoretic background.
\newblock In {\em Automorphic forms, representations and {$L$}-functions
  ({P}roc. {S}ympos. {P}ure {M}ath., {O}regon {S}tate {U}niv., {C}orvallis,
  {O}re., 1977), {P}art 2}, Proc. Sympos. Pure Math., XXXIII, pages 3--26.
  Amer. Math. Soc., Providence, R.I., 1979.

\bibitem{oberwolfach}
Stefan Wewers.
\newblock Semistable reduction of covers of curves of degree {$p$}.
\newblock In Karim Belabas, Bjorn Poonen, and Fernando Rodr{\'i}guez~Villegas,
  editors, {\em Explicit Methods in Number Theory}, volume~21 of {\em
  Oberwolfach Reports}. EMS, 2024.
\newblock Extended abstract.

\bibitem{MCLFbook}
Stefan Wewers, editor.
\newblock {\em {MCLF}---the book: Models of curves over local fields}.
\newblock MCLF Project, 2026.
\newblock Version of August 5, 2026,
  \url{https://github.com/MCLF/mclf-book/tree/c1101c455a7b1265f140d1e48280dfc957bff0b0}.

\bibitem{MCLF}
Stefan Wewers and Julian R{\"u}th.
\newblock {MCLF}: A {Sage} toolbox for computing with models of curves over
  local fields.
\newblock \url{https://github.com/MCLF/mclf}.

\end{thebibliography}
\endgroup

\medskip
{\small
\noindent
\textit{Address (Irene I.~Bouw, Stefan Wewers, Xiaodong Zhang):}
Institute of Algebra and Number Theory,
Ulm University,
Helmholtz\-strasse 18,
89081 Ulm, Germany

\smallskip

\noindent
\textit{Corresponding author:} Stefan Wewers\\
\textit{Email:} \texttt{stefan.wewers@uni-ulm.de}
}

\end{document}